\documentclass[11pt]{amsart}
\usepackage[margin=1.2in]{geometry}
\usepackage[utf8]{inputenc}

\usepackage{amsmath}
\usepackage{bm}
\usepackage{mathtools}
\usepackage{amssymb}
\usepackage{enumitem}
\usepackage{mathabx}

\usepackage{xcolor}
\usepackage{graphicx}
\usepackage{float}
\usepackage[justification=centering]{caption}
\usepackage{subcaption}
\usepackage{pgf,tikz,pgfplots}
\usepackage{circuitikz}
\pgfplotsset{compat=1.15}
\usetikzlibrary{arrows}
\usepackage{tikz-cd}
\usetikzlibrary{calc, intersections, decorations.markings}
\usepackage{tabstackengine}
\usepackage{hyperref}

\definecolor{purple}{rgb}{.5, 0, .635}

\tikzset{
  gridh/.style={green!50!black!40,line width=0.5pt},
  gridv/.style={purple!80!black,line width=0.5pt},
  boundaryh/.style={green!50!black,line width=2pt},
  boundaryv/.style={purple!80!black,line width=2pt},
  endpoint/.style={circle,draw=black,fill=white,line width=1.3pt,inner sep=1.8pt}
}

\newcommand{\PicScale}{0.18}      
\newcommand{\GridStep}{1}        
\newcommand{\GridTolPt}{5}       
\def\RectList{}\def\XList{}\def\YList{}

\newcommand{\GridG}[8]{%
  \pgfmathsetmacro{\gRa}{#7}\pgfmathsetmacro{\gRb}{#6}%
  \pgfmathsetmacro{\gRc}{#3}\pgfmathsetmacro{\gRd}{#2}%
  \edef\RectList{\RectList\ifx\RectList\empty\else,\fi \gRa/\gRb/\gRc/\gRd}%
  \edef\XList{\XList\ifx\XList\empty\else,\fi \gRa,\gRc}%
  \edef\YList{\YList\ifx\YList\empty\else,\fi \gRb,\gRd}}

\newcommand{\DrawGrids}{%
  \pgfmathsetmacro{\gtol}{\GridTolPt/(28.4528*\PicScale)}%
  \foreach \xa/\ya/\xb/\yb in \RectList {%
    \pgfmathtruncatemacro{\imin}{ceil(\xa/\GridStep)}%
    \pgfmathtruncatemacro{\imax}{floor(\xb/\GridStep)}%
    \ifnum\imin>\imax\else
      \foreach \i in {\imin,...,\imax} {%
        \pgfmathsetmacro{\px}{\i*\GridStep}%
        \global\def\skipg{0}%
        \foreach \bb in \XList {%
          \pgfmathparse{abs(\px-\bb)<\gtol}%
          \ifdim\pgfmathresult pt>0.5pt \global\def\skipg{1}\fi}%
        \if\skipg0 \draw[gridv] (\px,\ya)--(\px,\yb);\fi}%
    \fi
    \pgfmathtruncatemacro{\jmin}{ceil(\ya/\GridStep)}%
    \pgfmathtruncatemacro{\jmax}{floor(\yb/\GridStep)}%
    \ifnum\jmin>\jmax\else
      \foreach \j in {\jmin,...,\jmax} {%
        \pgfmathsetmacro{\py}{\j*\GridStep}%
        \global\def\skipg{0}%
        \foreach \bb in \YList {%
          \pgfmathparse{abs(\py-\bb)<\gtol}%
          \ifdim\pgfmathresult pt>0.5pt \global\def\skipg{1}\fi}%
        \if\skipg0 \draw[gridh] (\xa,\py)--(\xb,\py);\fi}%
    \fi
    \foreach \bb in \XList {%
      \pgfmathparse{(\bb>=\xa-0.001)&&(\bb<=\xb+0.001)}%
      \ifdim\pgfmathresult pt>0.5pt \draw[gridv] (\bb,\ya)--(\bb,\yb);\fi}%
    \foreach \bb in \YList {%
      \pgfmathparse{(\bb>=\ya-0.001)&&(\bb<=\yb+0.001)}%
      \ifdim\pgfmathresult pt>0.5pt \draw[gridh] (\xa,\bb)--(\xb,\bb);\fi}%
  }%
  \foreach \xa/\ya/\xb/\yb in \RectList {%
    \draw[boundaryh] (\xa,\yb)--(\xb,\yb);
    \draw[boundaryh] (\xa,\ya)--(\xb,\ya);
    \draw[boundaryv] (\xa,\ya)--(\xa,\yb);
    \draw[boundaryv] (\xb,\ya)--(\xb,\yb);}}

\newcommand{\Edge}[3]{%
  \draw[white,line width=4pt,shorten <=6pt,shorten >=6pt] (#2)--(#3);
  \draw[#1,line width=1.6pt] (#2)--(#3);}

\newcommand{\Tet}[8]{%
\begin{scope}[shift={(#1,#2)}]
  \pgfmathsetmacro{\Wl}{#3}
  \pgfmathsetmacro{\Hl}{#4}
  \coordinate (Top)    at (#5,\Hl);
  \coordinate (Right)  at (\Wl,#6);
  \coordinate (Bottom) at (#7,0);
  \coordinate (Left)   at (0,#8);
  \pgfmathsetmacro{\dxTB}{#7-#5}
  \ifdim \dxTB pt>0pt \def\TBcolor{blue}\else \def\TBcolor{red}\fi
  \pgfmathsetmacro{\dyLR}{#6-#8}
  \ifdim \dyLR pt>0pt \def\LRcolor{red}\else \def\LRcolor{blue}\fi
  \Edge{red}{Left}{Top}
  \Edge{red}{Bottom}{Right}
  \Edge{blue}{Left}{Bottom}
  \Edge{blue}{Top}{Right}
  \Edge{\LRcolor}{Left}{Right}
  \Edge{\TBcolor}{Top}{Bottom}
  \node[endpoint] at (Top) {};
  \node[endpoint] at (Right) {};
  \node[endpoint] at (Bottom) {};
  \node[endpoint] at (Left) {};
\end{scope}}

\newcommand{\TetG}[8]{%
  \pgfmathsetmacro{\gaw}{#3-#7}\pgfmathsetmacro{\gah}{#2-#6}
  \pgfmathsetmacro{\gat}{#1-#7}\pgfmathsetmacro{\gar}{#4-#6}
  \pgfmathsetmacro{\gab}{#5-#7}\pgfmathsetmacro{\gal}{#8-#6}
  \Tet{#7}{#6}{\gaw}{\gah}{\gat}{\gar}{\gab}{\gal}}

\newcommand{\Puncture}[2]{\node[endpoint] at (#1,#2) {};}

\newcommand{\C}{\mathbb C}

\newcommand{\R}{\mathbb R}
\newcommand{\D}{\mathbb D}
\newcommand{\PP}{\mathbb P}
\newcommand{\Z}{\mathbb Z}

\newcommand{\F}{\mathcal F}
\newcommand{\B}{\mathcal B}
\newcommand{\rec}{\mathcal R}
\newcommand{\cone}{\mathcal C}

\newcommand{\Orb}{\mathcal{O}}

\DeclareMathOperator{\INT}{int}

\DeclareMathOperator{\Id}{Id}
\DeclareMathOperator{\st}{st}

\newtheorem{alphthm}{Theorem}

\theoremstyle{plain}
\newtheorem{thm}{Theorem}[section]
\newtheorem{lem}[thm]{Lemma}
\newtheorem{cor}[thm]{Corollary}
\newtheorem{claim}[thm]{Claim}
\newtheorem{prop}[thm]{Proposition}
\newtheorem{construct}[thm]{Construction}

\theoremstyle{definition}
\newtheorem{defn}[thm]{Definition}

\theoremstyle{remark}
\newtheorem{rem}{Remark}

\newtheorem{observation}[thm]{Observation}
\newtheorem{example}[thm]{Example}
\newtheorem{constructex}[thm]{Construction}

\title{An explicit leafwise branched covering for a transverse pseudo-Anosov flow}
\author{Frances Herr}
\date{\today}

\begin{document}

\begin{abstract}
    Let $M$ be a 3-manifold with a pseudo-Anosov flow $\varphi$ and a transverse codimension one foliation $\F$. We construct a branched submersion $M \to S^2$ which restricts to a branched covering on each leaf of $\F$. Moreover, its critical locus is a finite set of closed orbits of the flow, containing all the singular orbits. This construction depends only on the pseudo-Anosov flow and is done via an associated veering triangulation. We also develop framework for branched submersions, homotopies through branched immersions, and taut cone fields. In the last section, we demonstrate this construction for the figure eight knot complement.
\end{abstract}

\maketitle

\setcounter{tocdepth}{1}
\tableofcontents

\section{Introduction}
Let $M$ be a closed, oriented 3-manifold with a codimension one, oriented and co-oriented foliation $\F$. In \cite{Calegari2021}, Calegari proves that $\F$ is taut if and only if there is a continuous map $\psi : M \to S^2$ such that the restriction of $\psi$ to each leaf $\lambda \in \F$ is a branched covering. We call such a map a \textbf{leafwise branched covering}. 

In this paper we address the situation where a taut foliation $\F$ is transverse to a pseudo-Anosov flow $\varphi$. We construct an explicit leafwise branched covering for $\F$ such that the critical locus is a finite union of closed orbits of $\varphi$ containing all the singular orbits. 

Many leafwise branched coverings exist for a given foliation, but we would like to better understand the lowest complexity such map (e.g. a leafwise branched covering with minimal degree on compact leaves). To approach this question, we have a broader research goal of gathering more explicit examples of leafwise branched coverings, especially relating to other low-dimensional structures on the 3-manifold $M$. This paper contributes to that goal. 

We construct this explicit map when $M$ is either closed or a compact manifold with torus boundary. In the latter case, the leaves $\lambda$ of the foliation $\F$ will be surfaces with boundary and the restriction $\psi|_\lambda : \lambda \to S^2$ will satisfy the following local definition. A \textbf{branched map} $S \to T$ between surfaces is a map such that every point $p$ in $S$ has a neighborhood mapped homeomorphically onto its image ($p$ is a regular point) or the restricted map is a power map $z \mapsto z^k$ for $k \geq 2$ ($p$ is a critical point) and the set of critical points is discrete in $S$. When $S$ is a closed surface, a branched map is a branched covering for the usual definition. From this slight generalization, we refer to a \textbf{leafwise branched map} as a continuous map $\psi : M \to S^2$ for which the restriction to each leaf $\psi|_\lambda$ is a branched map.

\begin{alphthm}\label{thm:pA-leafwise-foliation}
     Let $M$ be a compact 3-manifold, possibly with torus boundary, with a taut foliation $\F$ and a transitive pseudo-Anosov flow $\varphi$ transverse to $\F$. Then there is a leafwise branched map $\psi : M \to S^2$ with its critical locus $X(\psi)$ a finite union of closed orbits of $\varphi$ containing all the singular orbits.
\end{alphthm}

\subsection*{Independence of the foliation}
Our construction of $\psi$ depends only on the pseudo-Anosov flow; if two foliations are transverse to the same pseudo-Anosov flow, then after an isotopy of the foliations, the same map $\psi : M \to S^2$ will be a leafwise branched covering for both. We then refer to $\psi$ as a \textbf{branched submersion} to emphasize its independence from any specific foliation. This map is a submersion outside of a \textbf{critical locus/singular set} $X(\psi)$ around which it is given by a continuous family of branched immersions. If a surface $\Sigma \hookrightarrow M$ is transverse to the fibers of $\psi$ and to $X(\psi)$, then up to a small isotopy, $\psi|_{\Sigma}$ is a branched immersion. From this perspective, we make a connection to cone fields defined using a Lorentzian metric. In Section \ref{sec:taut-cones}, we define \textbf{taut cone fields} and we use them to express this transversality condition.

\begin{rem}[Transitive flows]
    We state Theorem \ref{thm:pA-leafwise-foliation} for \textbf{transitive} pseudo-Anosov flows to be consistent with other sources and results that we cite. A transitive flow has a dense set of closed orbits. However, this is not much of a restriction: in \cite{Mosher1992}, Mosher proves that all pseudo-Anosov flows are transitive in atoroidal 3-manifolds. Landry--Minsky--Taylor also discuss how this applies to compact 3-manifolds with boundary \cite{LMT2026}.
\end{rem}

\begin{rem}[Regularity]\label{rem:regularity}
    Throughout, we assume the foliation $\F$ referenced in Theorem \ref{thm:pA-leafwise-foliation} is smooth in the leafwise direction and allow for continuity in the transverse direction. However, this does not lose any generality. In \cite{Calegari2001}, Calegari shows that any topological foliation can be isotoped to have smoothly immersed leaves. This isotopy can be done in sufficiently small neighborhoods (\emph{snakes}) to ensure that after isotopy $\F$ is still transverse to the pseudo-Anosov flow $\varphi$.
\end{rem}

\subsection*{Proof outline}
The key tool for the construction in Theorem \ref{thm:pA-leafwise-foliation} is a \emph{veering triangulation} $\tau$ associated to the flow $\varphi$. This was introduced by Agol--Gu\'eritaud (\cite{Agol2010} and \cite{Gueritaud2006}) and further explained in Agol--Tsang \cite{agol2024dynamics}, Schleimer--Segerman \cite{schleimer2024}, and Landry--Minsky--Taylor \cite{LMT2023-veering}. The 2-skeleton of the veering triangulation $\tau^{(2)}$ is a branched surface which carries surfaces transverse to $\varphi$. In \cite{Zung24}, Zung shows that any foliation $\F$ transverse to $\varphi$ splits open to a lamination carried by $\tau^{(2)}$. 

In light of this, we prove Theorem \ref{thm:pA-leafwise-foliation} by first constructing a branched submersion $\psi$ according to the combinatorics of $\tau$ such that $\psi|_{\tau^{(2)}}$ is a branched immersion on every sector and $X(\psi)$ is a union of closed orbits of $\varphi$, including all the singular orbits. This is stated in Theorem \ref{thm:pA-taut-map}. Then, by the work of Zung in \cite{Zung24}, $\psi$ will be a leafwise branched covering for every foliation transverse to $\varphi$. This second step is completed in Corollary \ref{cor:foliation-branched-submersion}. 

\subsection*{Many relevant examples}
The question of when both structures exist in the same manifold--- a pseudo-Anosov flow with a transverse foliation--- is a key research question in the study of 3-manifolds. It is widely conjectured that for every taut foliation, there is an \emph{almost} transverse pseudo-Anosov flow. This has been shown in the case of $\R$-covered foliations by Calegari \cite{Calegari2000} and Fenley \cite{Fenley2005} and for foliations with one-sided branching by Calegari \cite{calegari2003foliations}. The unpublished Gabai-Mosher construction \cite{Mosher1996}, (the first step is written up and strengthened by Landry-Tsang \cite{Landry2025}), constructs a pseudo-Anosov flow almost transverse to a \emph{finite-depth} taut foliation. From the other direction, Zung studies when there exists a taut foliation transverse to a pseudo-Anosov flow \cite{Zung24}. In \cite{baldwin2025}, Baldwin--Sivek--Zung construct pseudo-Anosov flows on manifolds which admit no taut foliations. Such a flow will still admit a branched submersion using the construction in this paper, but it will not be a leafwise branched cover for any foliation. All this to say, our construction does apply in many known situations.

\subsection{Goals}

Current research in the study of 3-manifolds often involves examining lower dimensional structures to reveal information about the relevant 3-manifold. We have already discussed (pseudo)-Anosov flows, foliations, and veering triangulations, but there is a menagerie of other structures: the Thurston norm ball, Heegaard splittings and Heegaard-Floer homology, universal circles, CaTherine wheels, and more. Many recent articles involve interactions between two or more of these or other structures (see \cite{calegari2026catherine}, \cite{Calegari2026quasimorphisms}, \cite{LMT2023-veering} for example). One goal of this paper is to introduce leafwise branched coverings as another player and start to build connections with this network of structures.

Another goal is to give explicit examples of homotopies through branched coverings to develop visual intuition and understand them better. In Sections \ref{subsec:homotopies-through-branched} and \ref{sec:belyi-maps}, we develop a set of local moves which can be composed. In Sections \ref{subsec:operations-b-homotopies} and \ref{subsect:singular set}, we discuss operations on these homotopies. And in Section \ref{sec:construction-of-psi},  we use all these tools to construct the branched submersion for the main theorem. We hope that these explicit constructions will prove useful for further study of leafwise branched coverings and branched submersions.

Finally, our construction of the map $\psi$ inspired the definition of \emph{taut cone fields} which come from a \emph{totally vicious} Lorentzian metric. This property is well-studied in Lorentzian causality theory (\cite{Minguzzi2019} and \cite{SANCHEZ2006}), but the connection with taut foliations has not been studied before, to the author's knowledge. We make the connection to introduce taut cone fields as another potential player in the study of 3-manifolds.

\subsection{3-manifolds fibering over $S^1$: a first example}

For an example of a leafwise branched covering, we start by considering the case of a 3-manifold fibering over the circle.

\begin{example}[3-manifold fibering over $S^1$]
    Suppose that $M$ fibers over $S^1$ with a genus $g$ surface fiber $\Sigma$. Then $M$ has the form of a mapping torus. Let $f : \Sigma \to \Sigma$ be the monodromy of this fibration so that
    \[M \cong \left(\Sigma \times [0,1]\right) /(x, 1) \sim (f(x), 0).\]
    Let $\F$ be the foliation by fibers on $M$ given by $\left\{\Sigma \times \{t\}\right\}$. Suppose that there is a finite order homeomorphism $h : \Sigma \to \Sigma$ such that $f \circ h = h \circ f$ and the quotient $\Sigma / \langle h \rangle$ is homeomorphic to $S^2$. Let $q_h : \Sigma \to S^2$ be the quotient map by $h$. Then $f$ descends to a map $\overline{f} : S^2 \to S^2$ of the sphere with marked points at critical values of $q_h$. We then have the commutative diagram below.

    \[\begin{tikzcd}
    	\Sigma & \Sigma \\
    	{S^2} & {S^2}
    	\arrow["f", from=1-1, to=1-2]
    	\arrow["{q_h}"', from=1-1, to=2-1]
    	\arrow["{q_h}", from=1-2, to=2-2]
    	\arrow["{\overline{f}}", from=2-1, to=2-2]
    \end{tikzcd}\]

    Note that $\overline{f}$ is isotopic to $\Id$ after forgetting the critical values of $q_h$ since all orientation-preserving homeomorphisms of $S^2$ are isotopic to $\Id$. Let $g_t : S^2 \to S^2$ be this isotopy so that $g_0 = \Id$ and $g_1 = \overline{f}$. Then, define $\tilde{\psi} : \Sigma \times \R \to S^2$ with $\tilde{\psi}_t := \tilde{\psi}|_{\Sigma \times \{t\}}$ so that $\tilde{\psi}_t = g_t \circ q_h$. Notice that 
    \[\tilde{\psi}_1 = g_1 \circ q_h = \overline{f} \circ q_h = q_h \circ f = \tilde{\psi}_0 \circ f.\]

    Since $\Sigma \times \R$ covers $M$, this condition implies that $\tilde{\psi}$ descends to a map $\psi : M \to S^2$. Thus, we have a leafwise branched covering on $M$. For example, $h$ could be the hyperelliptic involution and $f$ can be any symmetric homeomorphism (which commutes with $h$).
\end{example}

Berstein and Edmonds address a more general case of this example in Theorem 4.1 of \cite{Berstein1979}. They show that if $f : \Sigma \to \Sigma$ is any homeomorphism and $\psi_0 : \Sigma \to S^2$ is any branched covering of degree $\geq 3$, then there are homeomorphisms $g : \Sigma \to \Sigma$ and $\overline{g}: S^2 \to S^2$ with $g$ isotopic to $f$ such that $\overline{g} \circ \psi_0 = \psi_0 \circ g$. By isotoping $\overline{g}$ to $\Id$ and $g$ to $f$, we have a homotopy $\tilde{\psi_t}$ through branched coverings between $\psi_0$ and $\psi_0 \circ f$. Again, this descends to a leafwise branched covering $\psi : M_f \to S^2$ on the mapping torus $M_f$.

\subsection{Outline of paper}

In Section \ref{sec:veering} we describe how to pick out closed orbits of $\varphi$ which will form the critical locus of the map $\psi$. We start by summarizing the construction of a veering triangulation $\tau$ from a pseudo-Anosov flow. We then recall key combinatorial structures associated to $\tau$: the 2-skeleton $\tau^{(2)}$, the stable branched surface $\B^s$, the dual graph $\Gamma$, and the flow graph $\Phi$. Then we apply work of Landry--Minsky--Taylor \cite{LMT2023-veering} to resolve vertices of $\Gamma$ and split the graph into directed cycles that are all homotopic to closed orbits of the flow. These closed orbits, along with a set coming from $\Phi$ and the singular orbits of $\varphi$, will form the critical locus of $\psi$.

In Section \ref{sec:branched-coverings}, we introduce homotopies through branched maps as a way of constructing branched submersions. We define a handful of specific homotopies which are used in the construction for Theorem \ref{thm:pA-leafwise-foliation} and then consider a particularly useful class of branched maps, Belyi branched maps.

Section \ref{sec:construction-of-psi} gives the construction of the branched submersion for Theorem \ref{thm:pA-leafwise-foliation}. We use the tools from Sections \ref{sec:veering} and \ref{sec:branched-coverings} in this construction. Then we explain how the resulting map is a leafwise branched map for a transverse taut foliation and we see that the critical locus is a union of closed orbits of $\varphi$.

Inspired by necessary transversality properties in the main construction, in Section \ref{sec:taut-cones} we define taut cone fields. These cone fields come from a choice of a Lorentzian metric. We draw from ideas in Lorentzian causality theory including \textit{totally vicious metrics} and \textit{Lorentzian branched submersions} to adapt the definition of tautness.

Section \ref{sec:examples} applies the construction in Section \ref{sec:construction-of-psi} to give an explicit branched submersion on the figure 8 knot complement which is a leafwise branched map for the fibration with punctured torus fiber.

\subsection*{Acknowledgements}
I would like to thank Jonathan Zung for initially asking the motivating question for this paper and proposing the construction in Section \ref{sec:construction-of-psi}. I am grateful to Jeffrey Norton who introduced me to the work of Berstein and Edmonds which proved to be useful in formalizing Section \ref{sec:branched-coverings}. Audrey Rosevear, Chol\'e Postel-Vinay, and Dan Margalit gave helpful comments on an early draft. I would especially like to thank my advisor, Danny Calegari, for his encouragement and support throughout this project. His insights were useful for the details of many proofs, and his speculations led to the definition of taut cone fields.

\subsection*{Statement on tool usage}
AI was not used for any of the writing or mathematical content of this paper. It was used to make some of the TikZ figures and for minor proof-reading.

\section{Veering Triangulations}\label{sec:veering}

The goal of this section is to produce directed cycles of the dual graph and the flow graph for a veering triangulation which are homotopic to closed orbits of the relevant flow. This is done in Propositions \ref{prop:flow-graph-resolution} and \ref{prop:dual-graph-resolution}. These closed orbits will later form part of the critical locus for the branched submersion constructed in Section \ref{sec:construction-of-psi}. We start by introducing necessary background on pseudo-Anosov flows and veering triangulations.

\subsection{Features of pseudo-Anosov flows}\label{subsec:pA-preliminaries}

\begin{figure}
    \centering
    \includegraphics[width=0.5\linewidth]{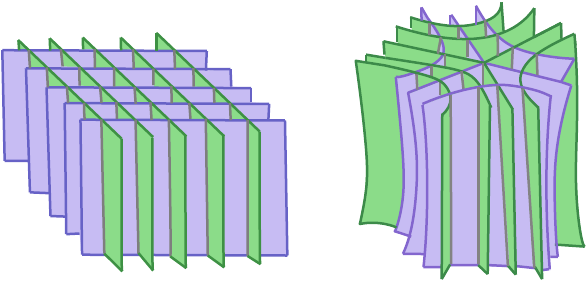}
    \caption{Orbits of a pseudo-Anosov flow are at intersections of the unstable and stable foliations. (left)  a neighborhood of a nonsingular orbit and (right) a neighborhood of a singular orbit.}
    \label{fig:pA-nbhds}
\end{figure}

For a thorough treatment of pseudo-Anosov flows, we refer the reader to Mosher \cite{Mosher1992}, Fenley--Mosher \cite{Fenley2001}, and Agol--Tsang \cite{agol2024dynamics}. Heuristically, a \textbf{pseudo-Anosov flow} $\varphi$ on $M$ is a flow with specific expanding and contracting dynamics. This is witnessed by two invariant transverse singular two-dimensional foliations of $M$ called the \textbf{unstable} and \textbf{stable foliations}. They intersect along flow lines of $\varphi$ and orbits in the same leaf of the stable foliation are exponentially contracted by $\varphi$ whereas orbits in the same unstable leaf are exponentially expanded by $\varphi$ (\cite{LMT2023-veering}, Section 4). Orbits of $\varphi$ can be \textbf{closed/periodic}. We typically work with \textbf{transitive flows}, so the set of closed orbits is dense in $M$. In \cite{Mosher1992}, Mosher proves that all pseudo-Anosov flows on an atoroidal 3-manifold are transitive, so this is not a major restriction. A \textbf{singular orbit} is a closed orbit at the intersection of singular leaves of the stable and unstable foliations. Figure \ref{fig:pA-nbhds} shows a foliated neighborhood of a singular and a nonsingular orbit. By definition, a pseudo-Anosov flow has only finitely many singular orbits.

Let $\tilde{\varphi}$ be the lifted flow on the universal cover $\tilde{M}$; the stable and unstable foliations also lift to $\tilde{M}$. Let $\mathcal{Q} := \tilde{M}/\tilde{\varphi}$ be the flow space of the lifted flow. In \cite{Fenley2001}, Fenley--Mosher show that $\mathcal{Q}$ is a plane and the lifted stable and unstable foliations project to two singular transverse one-dimensional foliations on $\mathcal{Q}$ which we will call $\F^{u}$ and $\F^s$. Note that $\pi_1(M)$ acts on $\tilde{M}$ by deck transformations. This also gives an action on the lifted stable and unstable foliations. Then the action descends to $\mathcal{Q}$ and $\F^{u/s}$.

Given a finite collection of closed orbits $X$ of the flow, we can perform a Fried blowup for each of them to obtain a \textbf{blown up flow} $\varphi^\#$ on the complement of a neighborhood of $X$. This process is described in Landry--Minsky--Taylor \cite{LMT2026}, Section 3. The new flow $\varphi^\#$ agrees with $\varphi|_{M \setminus X}$ on the interior of the manifold. For an orbit $\gamma \in X$, the corresponding torus boundary component has \textbf{stable and unstable prong curves} corresponding to the half leaves of the stable and unstable foliations containing $\gamma$. For a compact 3-manifold $M$ with toral boundary, we say that $\varphi$ is pseudo-Anosov if there is a Dehn filling of $M$ so that $\varphi$ is the blown up flow of a pseudo-Anosov flow on the filled manifold. 

For $X$ a finite collection of periodic orbits of $\varphi$, let $X_S$ be the union of $X$ with the singular orbits and let $\tilde{X}_S$ be the set of all lifts. Then we define $\Orb = \mathcal{Q} \setminus \tilde{X}_S$. A \textbf{rectangle} in $\Orb$ is a map $R : (0,1)^2 \to \Orb$ which is a homeomorphism onto its image so that the horizontal and vertical product foliations are mapped into $\F^s$ and $\F^u$ respectively. We say that $X$ \emph{kills the perfect fits of $\varphi$} if every rectangle in $\Orb$ is contained in a unique \textbf{maximal rectangle} (see \cite{LMT2023-veering} page 22). Such a maximal rectangle will have a drilled (or removed) orbit on each of its four edges. See Figure \ref{fig:maximal-rectangles}. As described in \cite{LMT2026} there is a minimum finite collection $\kappa$ of periodic orbits of $\varphi$ which \emph{kills the perfect fits of $\varphi$}.

\subsection{A veering triangulation from a pseudo-Anosov flow}\label{sec:veering-triangulation-for-pA-flow}

We now summarize the Agol--Gu\'eritaud construction of a veering triangulation for a pseudo-Anosov flow and important features of the tetrahedra within this triangulation. For a full explanation of this construction, see \cite{LMT2023-veering}. Let $\kappa$ be a collection of closed orbits which kill the perfect fits for $\varphi$, let $\kappa_S$ be the union of $\kappa$ with the singular orbits of $\varphi$, and define $\mathring{M} := M \setminus \kappa_S$. A \textbf{veering triangulation} $\tau$ is a cellulation of $\mathring{M}$ by ideal tetrahedra satisfying extra combinatorial properties. A tetrahedron $\Delta \in \tau$ is called a \textbf{veering tetrahedron}. These properties are also summarized in \cite{LMT2026}.

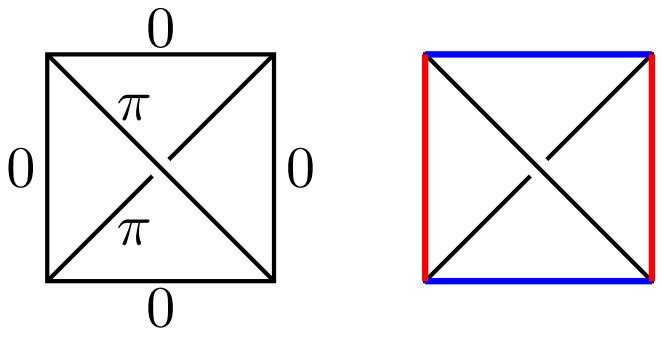
\begin{figure}
    \centering
    \begin{tikzpicture}[scale=0.5]
        
        \draw[thick] (0,0) rectangle (3,3);
        
        \draw[thick] (0,0) -- (3,3);
        \draw[fill=white, draw=white] (1.5, 1.5) circle (4pt);
        \draw[thick] (0,3) -- (3,0);
        
        \node at (1.5,3.35) {$0$};
        \node at (-0.35,1.5) {$0$};
        \node at (3.35,1.5) {$0$};
        \node at (1.5,-0.35) {$0$};
        
        \node at (1.15,2.3) {$\pi$};
        \node at (1.15,0.65) {$\pi$};

        \draw[thick] (5,0) rectangle (8,3);
        
        \draw[thick] (5,0) -- (8,3);
        \draw[fill=white, draw=white] (6.5, 1.5) circle (4pt);
        \draw[thick] (5,3) -- (8,0);
        
        \draw[very thick, blue] (5,3) -- (8,3);
        \draw[very thick, blue] (5,0) -- (8,0);
        
        \draw[very thick, red] (5,0) -- (5,3);
        \draw[very thick, red] (8,0) -- (8,3);
        
    \end{tikzpicture}
    \caption{The local model of a veering tetrahedron.}
    \label{fig:local-model}
\end{figure}

\begin{itemize}
    \item Each tetrahedron $\Delta$ has two faces cooriented outward, called the \textbf{top faces}, and two faces cooriented inward called the \textbf{bottom faces}.
    \item The edge between the top faces is assigned an angle of $\pi$, along with the edge between the bottom faces. These are called the \textbf{top edge} and the \textbf{bottom edge}, respectively.
    \item The other edges of $\Delta$ are called the equatorial edges and are all assigned an angle of $0$.
    \item Each edge of the triangulation is assigned a \textbf{color} or \textbf{veer}-- \textbf{R}ed/\textbf{R}ight or b\textbf{L}ue/\textbf{L}eft so that every $\Delta$ is locally modeled by Figure \ref{fig:local-model}.
    \item A tetrahedron is \textbf{toggle} if its top and bottom edge have opposite veers and it is \textbf{fan} if they have the same veer.
\end{itemize}

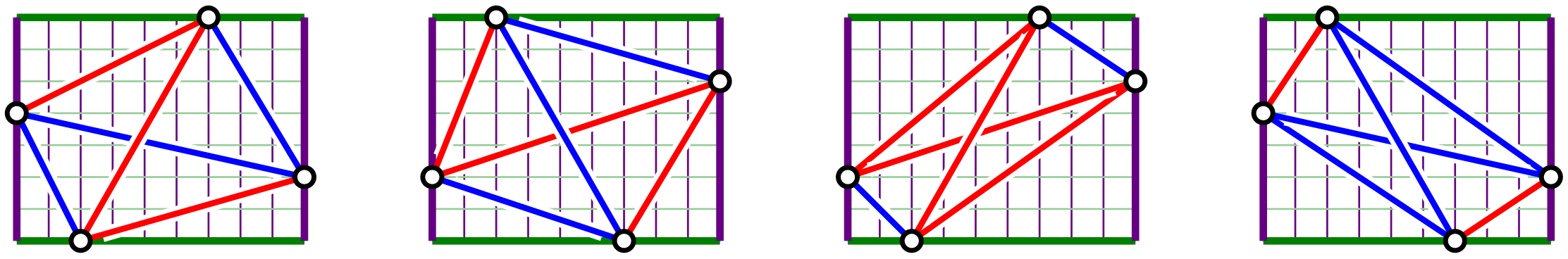
\begin{figure}
    \centering
    {\renewcommand{\PicScale}{0.3}
    \begin{tikzpicture}[scale=\PicScale]
      \GridG{6}{7}{9}{2}{2}{0}{0}{4}          
      \GridG{15}{7}{22}{5}{19}{0}{13}{2}      
      \GridG{32}{7}{35}{5}{28}{0}{26}{2}      
      \GridG{41}{7}{48}{2}{45}{0}{39}{4}      
      \DrawGrids
      \TetG{6}{7}{9}{2}{2}{0}{0}{4}
      \TetG{15}{7}{22}{5}{19}{0}{13}{2}
      \TetG{32}{7}{35}{5}{28}{0}{26}{2}
      \TetG{41}{7}{48}{2}{45}{0}{39}{4}
    \end{tikzpicture}
    }
        
    \caption{A maximal rectangle in $\Orb$ looks like one of these four options. The open circles represent drilled orbits in $\tilde{X}$. The two rectangles on the left are toggle rectangles and the two on the right are fan rectangles. The edges of the corresponding veering tetrahedra are drawn connecting the drilled orbits at their vertices.}
    \label{fig:maximal-rectangles}
\end{figure}

Agol and Gu\'eritaud proceed by building an ideal triangulation $\tilde{\tau}$ of $\tilde{M} \setminus \tilde{\kappa}_S$ with a veering tetrahedron for each maximal rectangle in $\Orb$. Figure \ref{fig:maximal-rectangles} depicts the four combinatorial types of maximal rectangles and the projection of the corresponding tetrahedron $\Delta$ to $\Orb$. The vertices of $\Delta$ lie at drilled orbits and the edges of $\Delta$ are diagonals of the rectangle connecting the drilled orbits. Edges with positive slope are colored red while those with negative slope are colored blue. The coorientation of faces is given by the flow direction. Note that the top edge of $\Delta$ connects the two horizontal boundaries of the rectangle and the bottom edge connects two vertical boundaries.

After building $\tilde{\tau}$ from the maximal rectangles, Agol--Gu\'eritaud show there are finitely many orbits of maximal rectangles under the action of $\pi_1(M)$. This defines a finite triangulation $\tau := \tilde{\tau}/\pi_1(M)$ of $\mathring{M}$.

\begin{thm}[Agol--Gu\'eritaud, Landry--Minsky--Taylor \cite{LMT2026}]\label{thm:veering-triangulation}
    There is a veering triangulation $\tau$ of $M \setminus \kappa_S$ such that $\tau^{(2)}$ is a smooth co-oriented branched surface positively transverse to the flow lines of $\varphi$.
\end{thm}

\subsection{Dual graph and flow graph}
Veering triangulations have proved extremely useful for studying pseudo-Anosov flows because they encode the dynamics of the associated flow combinatorially. We now introduce a handful of structures--- the stable branched surface, dual graph, and flow graph--- to see this in action. In what follows, let $\tau$ be a veering triangulation on $\mathring{M} = M \setminus \kappa_S$ for a killing set $\kappa$ for the pseudo-Anosov flow $\varphi$.

\subsubsection*{Partial order on rectangles}
Note that $\tilde{M}$ has a coorientation given by the flow direction. We imagine that some tetrahedra in $\tilde{\tau}$ lie above others. To formalize this notion, we define a partial order on rectangles in $\Orb$ which is compatible with this coorientation, following the convention in \cite{LMT2023-veering}.

If the interiors of two rectangles $R_1$ and $R_2$ intersect, we say that they are ordered. For two ordered rectangles, $R_1 < R_2$ if $R_2$ is at least as tall as $R_1$ and $R_1$ is at least as wide as $R_2$, and $R_1 \neq R_2$. If this holds, then we say $R_2$ \textbf{lies above} $R_1$. Heuristically, rectangles get skinnier and taller as we move in the forward direction according to the flow.

This partial order is compatible with the flow direction on $\tilde{M}$ in the following sense. Suppose that $g \in \pi_1(M)$ fixes a flow line $p \in \Orb$ and translates in the positive direction. Then for any maximal rectangle $R$ containing $p$, $g(R)$ lies above $R$ (\cite{LMT2023-veering}, Lemma 4.2).

\subsubsection*{Dual graph}

Consider now the tetrahedron $\Delta$ for a maximal rectangle $R$. Each face of $\Delta$ corresponds to a rectangle with 3 drilled orbits on its boundary for the three vertices of the face. Each face rectangle is contained in a unique maximal rectangle. The maximal rectangles for the top faces will lie above $R$, and those for the bottom faces will lie below $R$.

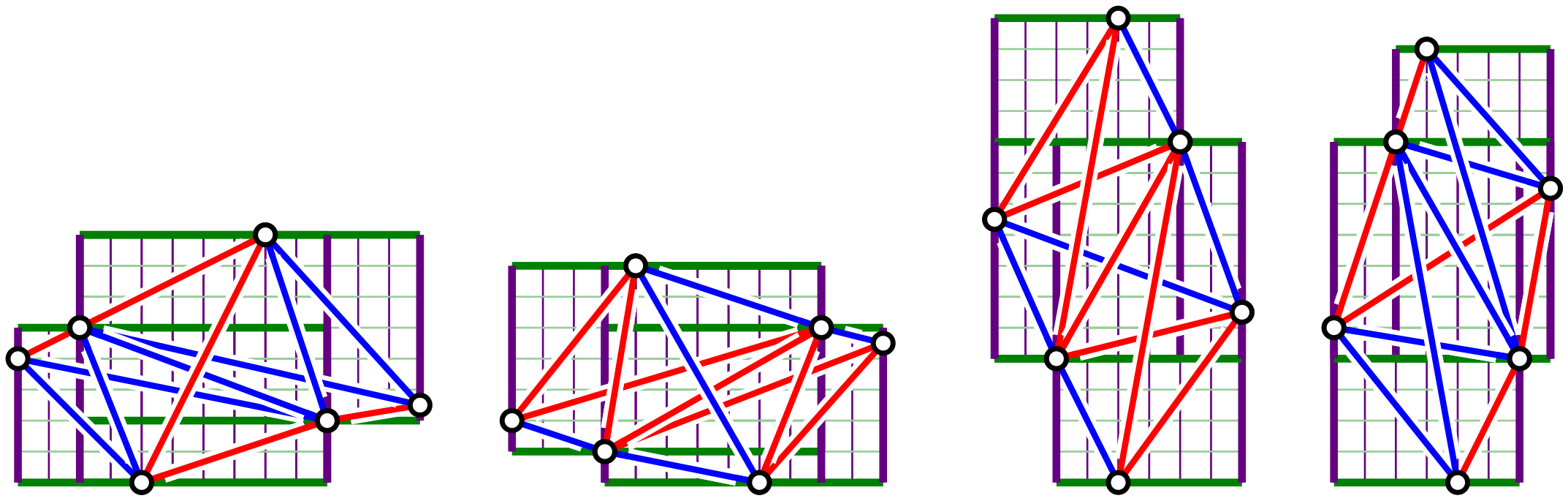
\begin{figure}
    \centering
    { \renewcommand{\PicScale}{0.28}
    \begin{tikzpicture}[scale=\PicScale]
      \GridG{2}{5}{10}{2}{4}{0}{0}{4}      
      \GridG{8}{8}{13}{2.5}{10}{2}{2}{5}   
      \GridG{8}{8}{10}{2}{4}{0}{2}{5}      
      \DrawGrids
      \TetG{2}{5}{10}{2}{4}{0}{0}{4}       
      \TetG{8}{8}{13}{2.5}{10}{2}{2}{5}    
      \TetG{8}{8}{10}{2}{4}{0}{2}{5}       
    \end{tikzpicture}
    \hspace{10pt}
    \begin{tikzpicture}[scale=\PicScale]
      \GridG{4}{7}{10}{5}{3}{1}{0}{2}
      \GridG{10}{5}{12}{4.5}{8}{0}{3}{1}
      \GridG{4}{7}{10}{5}{8}{0}{3}{1}
      \DrawGrids
      \TetG{4}{7}{10}{5}{3}{1}{0}{2}
      \TetG{10}{5}{12}{4.5}{8}{0}{3}{1}
      \TetG{4}{7}{10}{5}{8}{0}{3}{1}       
    \end{tikzpicture}
    \hspace{15pt}
    \begin{tikzpicture}[scale=\PicScale]
      \GridG{4}{15}{6}{11}{2}{4}{0}{8.5}
      \GridG{6}{11}{8}{5.5}{4}{0}{2}{4}
      \GridG{6}{11}{8}{5.5}{2}{4}{0}{8.5}
      \DrawGrids
      \TetG{6}{11}{8}{5.5}{2}{4}{0}{8.5}   
      \TetG{4}{15}{6}{11}{2}{4}{0}{8.5}    
      \TetG{6}{11}{8}{5.5}{4}{0}{2}{4}     
    \end{tikzpicture}
    \hspace{10pt}
    \begin{tikzpicture}[scale=\PicScale]
      \GridG{3}{14}{7}{9.5}{6}{4}{2}{11}
      \GridG{2}{11}{6}{4}{4}{0}{0}{5}
      \GridG{2}{11}{7}{9.5}{6}{4}{0}{5}
      \DrawGrids
      \TetG{2}{11}{7}{9.5}{6}{4}{0}{5}     
      \TetG{3}{14}{7}{9.5}{6}{4}{2}{11}
      \TetG{2}{11}{6}{4}{4}{0}{0}{5}
    \end{tikzpicture}
    }
    \caption{The tetrahedra glued to the top faces of a tetrahedron $\Delta$ spiral clockwise if the top edge is red and counterclockwise if the top edge is blue (left). The tetrahedra glued below $\Delta$ spiral opposite directions depending on the veer of the bottom edge (right).}
    \label{fig:tetrahedra-above}
\end{figure}

We observe that if $\Delta$ has a red top edge, the tetrahedra glued to its top faces spiral clockwise in the flow direction. If $\Delta$ has a blue top edge, the tetrahedra glued above spiral counterclockwise in the flow direction. This is shown in Figure \ref{fig:tetrahedra-above}. In the same way, the veer of the bottom edge of $\Delta$ determines the spiral direction for the tetrahedra glued to the bottom faces.

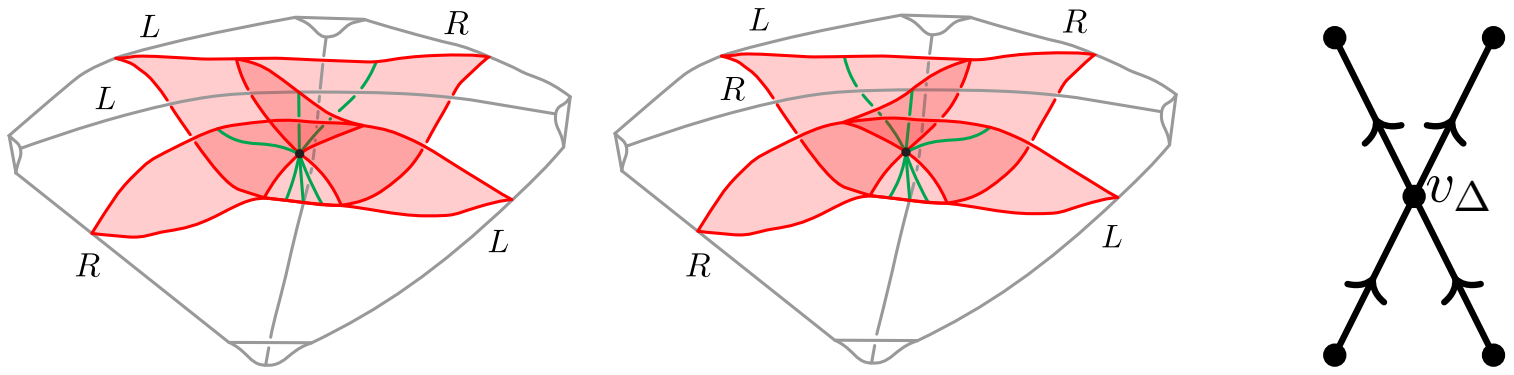
\begin{figure}[H]
    \centering
    \includegraphics[width=0.5\linewidth]{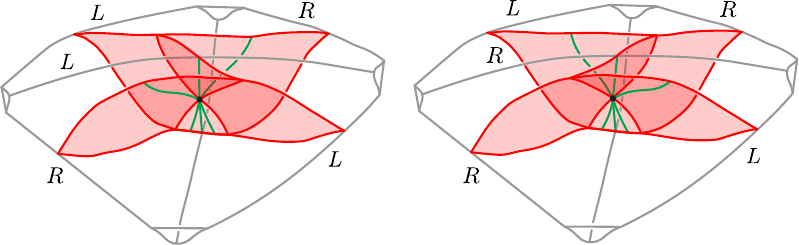}
    \hspace{20pt}
    \begin{tikzpicture}[scale=0.7]
        \begin{scope}[very thick,decoration={
        markings,
        mark=at position 0.5 with {\arrow{>}}}
        ] 
         \node at (0,0) [circ, scale=1, label={[shift={(0.3,-0.3)}]$v_{\Delta}$}] {};
        \node at (-0.75,1.5) [circ, scale=1] {};
        \node at (0.75,1.5) [circ, scale=1] {};
        \node at (-0.75,-1.5) [circ, scale=1] {};
        \node at (0.75,-1.5) [circ, scale=1] {};
         
        \draw[postaction={decorate}] (0,0) -- (-0.75,1.5);
        \draw[postaction={decorate}] (0,0) -- (0.75,1.5);
        \draw[postaction={decorate}] (-0.75,-1.5) -- (0,0);
        \draw[postaction={decorate}] (0.75,-1.5) -- (0,0);
    \end{scope}
     \end{tikzpicture}
    
    \caption{The smoothing of $\B^s$ inside tetrahedra with left veering top edge and right veering top edge. $\B^s$ is in red, edges of $\Gamma$ are bolded red lines, and edges of $\iota(\Phi)$ are green. A piece of the dual graph $\Gamma$ is shown on the right.}
    \label{fig:branch-smoothing}
\end{figure}

\begin{defn}
    The \emph{stable branched surface} $\B^s$ is the dual 2-complex to $\tau$ with a local smoothing condition. Inside a tetrahedron $\Delta$ of $\tau$, $\B^s$ is smoothed according to Figure \ref{fig:branch-smoothing}\footnote{Thanks to Landry--Minsky--Taylor \cite{LMT2023-veering} for the picture of the stable branched surface in Figure \ref{fig:branch-smoothing}.} depending on the veer/color of the top edge of $\Delta$. 

    The \emph{dual graph} $\Gamma$ is the branch locus (1-skeleton) of $\B^s$. It is a 4-valent directed graph. The vertices represent tetrahedra in $\tau$ and are connected by a directed edge if they share a face with the edge oriented by the flow direction. From the earlier discussion, each vertex has two incoming edges and two outgoing edges. For a tetrahedron $\Delta$, we use $v_\Delta$ to denote the vertex of $\Gamma$ representing $\Delta$.
\end{defn}

At a vertex $v_\Delta$ of the dual graph $\Gamma$, there are two ways to pair the incoming edges with outgoing edges (or the bottom faces of $\Delta$ with the top faces of $\Delta$). We call such a choice a \emph{resolution} of $\Gamma$ at $v_\Delta$. One choice follows the smoothly embedded branch locus of $\B^s$, and the other choice has corners with respect to this smoothing. A directed path in $\Gamma$ of length 2 has one turn: this is called a \emph{branch turn} if it is smoothly embedded in the branch locus and an \emph{anti-branching} (AB) turn if not. A directed path/ray/cycle in $\Gamma$ is \emph{branching} if it consists of only branch turns and \emph{anti-branching} (AB) if it consists of only AB turns. 

\subsubsection*{Flow graph}
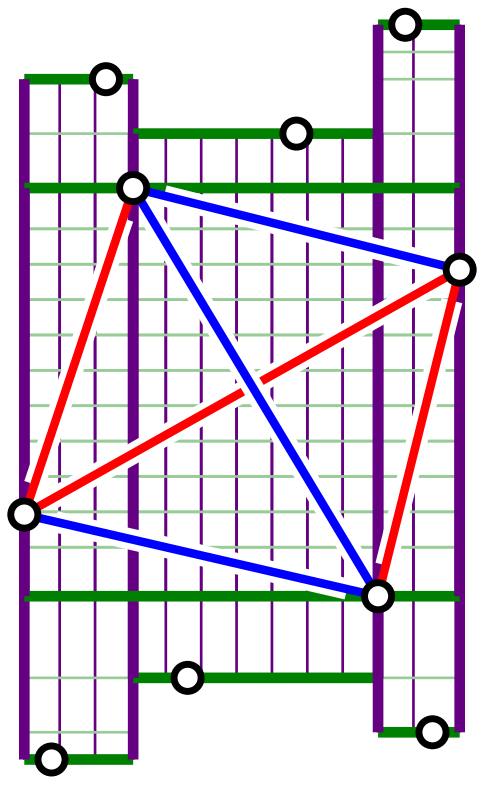
\begin{figure}
    \centering
    \begin{tikzpicture}[scale=\PicScale]
        \renewcommand{\GridStep}{1.3}
      \GridG{3}{25}{4}{21}{1}{0}{0}{9}        
      \GridG{10}{23}{13}{6}{6}{3}{4}{21}      
      \GridG{14}{27}{16}{18}{15}{1}{13}{6}    
      \GridG{4}{21}{16}{18}{13}{6}{0}{9}      
      \DrawGrids
      \TetG{4}{21}{16}{18}{13}{6}{0}{9}
      \Puncture{3}{25} \Puncture{1}{0}
      \Puncture{10}{23} \Puncture{6}{3}
      \Puncture{14}{27} \Puncture{15}{1}
    \end{tikzpicture}
    \caption{Three maximal rectangles containing an edge of $\Delta$ lie above $\Delta$.}
    \label{fig:flow-graph-rects}
\end{figure}

Now consider the tetrahedra above $\Delta$ which share an edge with $\Delta$. There are three such tetrahedra and their corresponding maximal rectangles are shown in Figure \ref{fig:flow-graph-rects}. Note that they include the top edge and the two side edges with opposite veer as the top edge. The flow graph will encode the relationship between these tetrahedra.

\begin{defn}
    The \emph{flow graph} $\Phi$ has vertices representing edges in $\tau$. For each tetrahedron, there is a directed edge in $\Phi$ from the bottom edge to the top edge, and from the bottom edge to the two side edges with opposite veer as the top edge.

    For each edge $e$ in $\tau$, there is a unique tetrahedron in $\tau$ with $e$ as the bottom edge; we call this tetrahedron $\Delta(e)$. Let $\iota : \Phi \to \B^s$ be an embedding of the flow graph which sends a vertex $e$ to the vertex $v_{\Delta(e)}$ of $\Gamma$. 
\end{defn}

Figure \ref{fig:branch-smoothing} demonstrates the interaction of $\B^s$, $\Gamma$, and $\iota(\Phi)$ inside the manifold. In \cite{LMT2023-veering}, Landry--Minsky--Taylor show that directed cycles of the dual graph and flow graph encode closed orbits of the flow $\varphi$. They also describe exactly when this encoding is unique, although we will not need uniqueness for our purposes.

In Proposition 3.15, they show that all directed cycles of $\Gamma$ are homotopic to a flow cycle or an odd length AB-cycle. During the proof, they conclude that if $\gamma$ is homotopic to an odd AB-cycle, then it is homotopic to the core of an embedded M\"obius band in a leaf of the stable foliation on $M$. This core curve is homotopic to a closed orbit of the flow. Then, in Theorem 6.1, the authors show that every closed directed cycle of $\Phi$ is homotopic to a closed orbit of the flow or an unstable prong curve of $\varphi^\#$. Landry--Minsky--Taylor also investigate when this homotopy can be made always transverse to $\tau^{(2)}$ in Proposition 6.7. We summarize these results in the following theorem.

\begin{thm}[From Proposition 3.15, Theorem 6.1, and Proposition 6.7 in \cite{LMT2023-veering}]\label{lem:closed-cycles}
    Every closed directed cycle in the dual graph $\Gamma$ or the flow graph $\Phi$ of $\tau$ is homotopic to a closed orbit of the flow $\varphi$ or an unstable prong curve. Further, for a closed directed cycle of $\Phi$ and a non-branch curve of $\Gamma$, the homotopy can be made always transverse to $\tau^{(2)}$.
\end{thm}

The idea of the proof is that a directed cycle in $\Phi$ (or $\Gamma$) lifts to a bi-infinite path in the universal cover $\tilde{\Phi}$ (or $\tilde{\Gamma}$) in $\tilde{M}$. The corresponding sequence of maximal rectangles in $\Orb$ get taller and skinnier in the forward flow direction, whereas they get shorter and wider in the backward flow direction. Then, applying the contracting map theorem in both horizontal and vertical directions picks out a single point in the infinite intersection. This point in $\Orb$ will be a flow line invariant under the action of some element in $\pi_1(M)$, and this a closed orbit of the flow.

\subsection{Resolving into directed cycles}\label{subsec:resolving-graphs}
The goal of this section is to pick out a collection of directed cycles of $\Gamma$ and $\Phi$ which are homotopic to genuine closed orbits of $\varphi$, and not unstable prong curves. For $\Gamma$, we do this by finding an appropriate resolution. In this section, we will use $\Delta$ to refer to both a tetrahedron in $\tilde{\tau}$ and a maximal rectangle in $\Orb$.

\subsubsection*{Local directions for a tetrahedron}

Fix a maximal rectangle $\Delta$ in $\Orb$ and identify it with $(0,1) \times (0,1)$ so that the horizontal foliation is along stable leaves and the vertical foliation is along unstable leaves. Such an identification assigns directions to $\Delta$: up, down, left, and right. There are two orientation-preserving choices for this identification which differ by a 180$^\circ$ rotation. We will use these local directions to label edges in a piece of $\tilde{\Gamma}$.

If $\Delta'$ is any maximal rectangle comparable with $\Delta$ in the partial order, then $\Delta'$ is given directions consistent with those on $\Delta$. There are two rectangles above $\Delta$ which share a face with $\Delta$, we will call them $L_{\Gamma}(\Delta)$ and $R_{\Gamma}(\Delta)$ for one is to the left and one is to the right. Below $\Delta$, there are also two rectangles which share a face with $\Delta$; these will be called $U_{\Gamma}(\Delta)$ and $D_\Gamma(\Delta)$ since one is ``up'' and one is ``down''. 

\begin{observation}\label{obs:labelL-R}
    Fix directions on $\Delta$ and let $\Delta'$ be any vertex in $\tilde{\Gamma}$ comparable to $\Delta$ in the partial order. Then the outgoing edges from $\Delta'$ are of the form
    \[\Delta' \to R_\Gamma(\Delta') \hspace{10pt} \text{and} \hspace{10pt} \Delta' \to L_\Gamma(\Delta').\]
    The incoming edges to $\Delta'$ are of the form
    \[U_\Gamma(\Delta') \to \Delta' \hspace{10pt} \text{and} \hspace{10pt} D_\Gamma(\Delta') \to \Delta'.\]
    So for every edge in $\tilde{\Gamma}$ with endpoints comparable to $\Delta$, we can label it with one of $R$ or $L$ and one of $U$ or $D$. The $R$/$L$ indicate which form the edge takes in the forward direction, and the $U$/$D$ indicates which form it takes in the backward direction.
\end{observation}

\begin{observation}
    A turn in $\tilde{\Gamma}$ (a path of length 2) with $\Delta$ as a middle vertex will have a labeling in the forward direction by $R$/$L$ and a labeling in the backward direction by $U$/$D$ as described in Observation \ref{obs:labelL-R}. Each of these labelings has four possible forms:
    \[\text{forward labeling: } \hspace{10pt} L \rightsquigarrow L, \hspace{15pt} L \rightsquigarrow R, \hspace{15pt} R \rightsquigarrow  L, \hspace{15pt} R \rightsquigarrow  R.\]
    \[\text{backward labeling: } \hspace{10pt}U \leftsquigarrow U, \hspace{15pt} U \leftsquigarrow D, \hspace{15pt} D \leftsquigarrow  U, \hspace{15pt} D \leftsquigarrow  D.\]
\end{observation}

A resolution of the vertex $v_\Delta$ in $\Gamma$ will result in two directed 2-paths. There are two possible cases for the forward direction labeling of these turns: either (i) $R\rightsquigarrow R$ and $L\rightsquigarrow L$, or (ii) $R\rightsquigarrow L$ and $L \rightsquigarrow R$. We have analogous possibilities for their backward direction.

\begin{lem}\label{lem:branching-resolution}
    Suppose that the branching resolution of $v_\Delta$ is made. In the backward direction, the resulting turns will be labeled
    \[U \leftsquigarrow U \hspace{20pt} \text{and} \hspace{20pt} D \leftsquigarrow D.\]    
    If $v_\Delta$ is a fan tetrahedron, in the forward direction, the resulting turns will follow situation (i). If $v_\Delta$ is a toggle tetrahedron, the result is situation (ii).
\end{lem}

\begin{proof}
    Let the faces of $\Delta$ be labeled as in Figure \ref{fig:label}. From studying the picture of $\B^s$ in Figure \ref{fig:branch-smoothing}, we determine that if the top edge of $\Delta$ is red, the branching resolution pairs faces $1 \leftrightarrow 3$ and $2 \leftrightarrow 4$. If the top edge is blue, the pairing is opposite: $1 \leftrightarrow 4$ and $2 \leftrightarrow 3$. 

    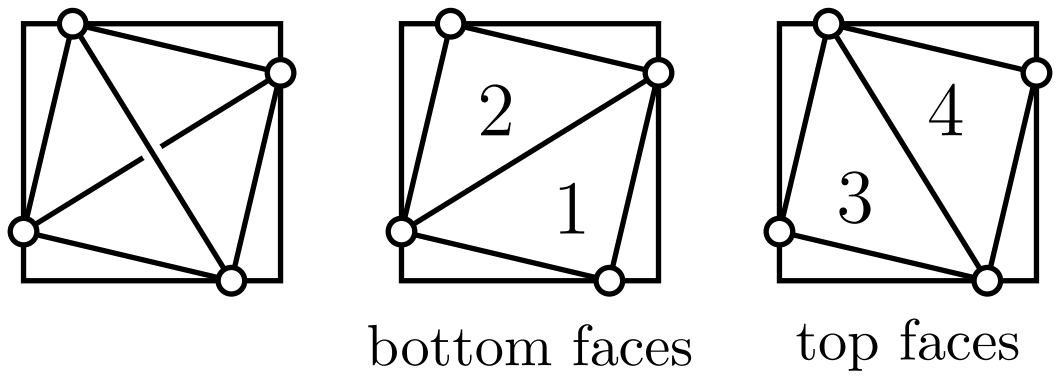
\begin{figure}
        \centering
        \begin{tikzpicture}[
            scale=0.5,
            line width=1pt,
            vertex/.style={
                circle,
                draw,
                fill=white,
                line width=1pt,
                minimum size=5pt,
                inner sep=0pt
            }
        ]
        
        \def\d{0.65}
        
        
        \draw (0,0) -- (0,3.4) -- (3.4,3.4) -- (3.4,0) -- cycle;
        
        \coordinate (A1) at (\d,3.4);
        \coordinate (B1) at (3.4,3.4-\d);
        \coordinate (C1) at (3.4-\d,0);
        \coordinate (D1) at (0,\d);
        
        \draw (B1) -- (D1);
        \fill[color=white] (1.7,1.7) circle (4pt);
        \draw (A1) -- (B1);
        \draw (A1) -- (C1);
        \draw (A1) -- (D1);
        \draw (B1) -- (C1);
        \draw (C1) -- (D1);
        
        \node[vertex] at (A1) {};
        \node[vertex] at (B1) {};
        \node[vertex] at (C1) {};
        \node[vertex] at (D1) {};

        
        \draw (5,0) -- (5,3.4) -- (8.4,3.4) -- (8.4,0) -- cycle;
        
        \coordinate (A2) at (5+\d,3.4);
        \coordinate (B2) at (8.4,3.4-\d);
        \coordinate (C2) at (8.4-\d,0);
        \coordinate (D2) at (5,\d);
        
        \draw (A2) -- (B2);
        \draw (B2) -- (C2);
        \draw (C2) -- (D2);
        \draw (D2) -- (A2);
        
        \draw (B2) -- (D2);
        
        \node[vertex] at (A2) {};
        \node[vertex] at (B2) {};
        \node[vertex] at (C2) {};
        \node[vertex] at (D2) {};
        
        \node at (6.25,2.25) {\Large{$2$}};
        \node at (7.25,0.95) {\Large{$1$}};
        
        \node at (6.7,-0.85) {bottom faces};

        
        \draw (10,0) -- (10,3.4) -- (13.4,3.4) -- (13.4,0) -- cycle;
        
        \coordinate (A3) at (10+\d,3.4);
        \coordinate (B3) at (13.4,3.4-\d);
        \coordinate (C3) at (13.4-\d,0);
        \coordinate (D3) at (10,\d);
        
        \draw (A3) -- (B3);
        \draw (B3) -- (C3);
        \draw (C3) -- (D3);
        \draw (D3) -- (A3);
        
        \draw (A3) -- (C3);
        
        \node[vertex] at (A3) {};
        \node[vertex] at (B3) {};
        \node[vertex] at (C3) {};
        \node[vertex] at (D3) {};
        
        \node at (11,1.1) {\Large{$3$}};
        \node at (12.2,2.25) {\Large{$4$}};
        
        \node at (11.7,-0.85) {top faces};
        
        \end{tikzpicture}
        \caption{Label the faces of $\Delta$ with 1, 2, 3, 4.}
        \label{fig:label}
    \end{figure}
    
    Figure \ref{fig:tetrahedra-above} shows tetrahedra glued along faces of a toggle tetrahedron. From the face pairing for the branching resolution, we determine that the resulting 2-paths will be labeled $U \leftsquigarrow U$ and $D \leftsquigarrow D$ in the backward direction and $R \rightsquigarrow L$ and $L \rightsquigarrow R$ in the forward direction.

    Then we examine Figure \ref{fig:fan-tets-faces} for the case of a fan tetrahedron. Again, we consider the face pairing from the branching resolution and determine that the resulting 2-paths will be labeled $U \leftsquigarrow U$ and $D \leftsquigarrow D$ in the backward direction and $L \rightsquigarrow L$ and $R \rightsquigarrow R$ in the forward direction.
    
    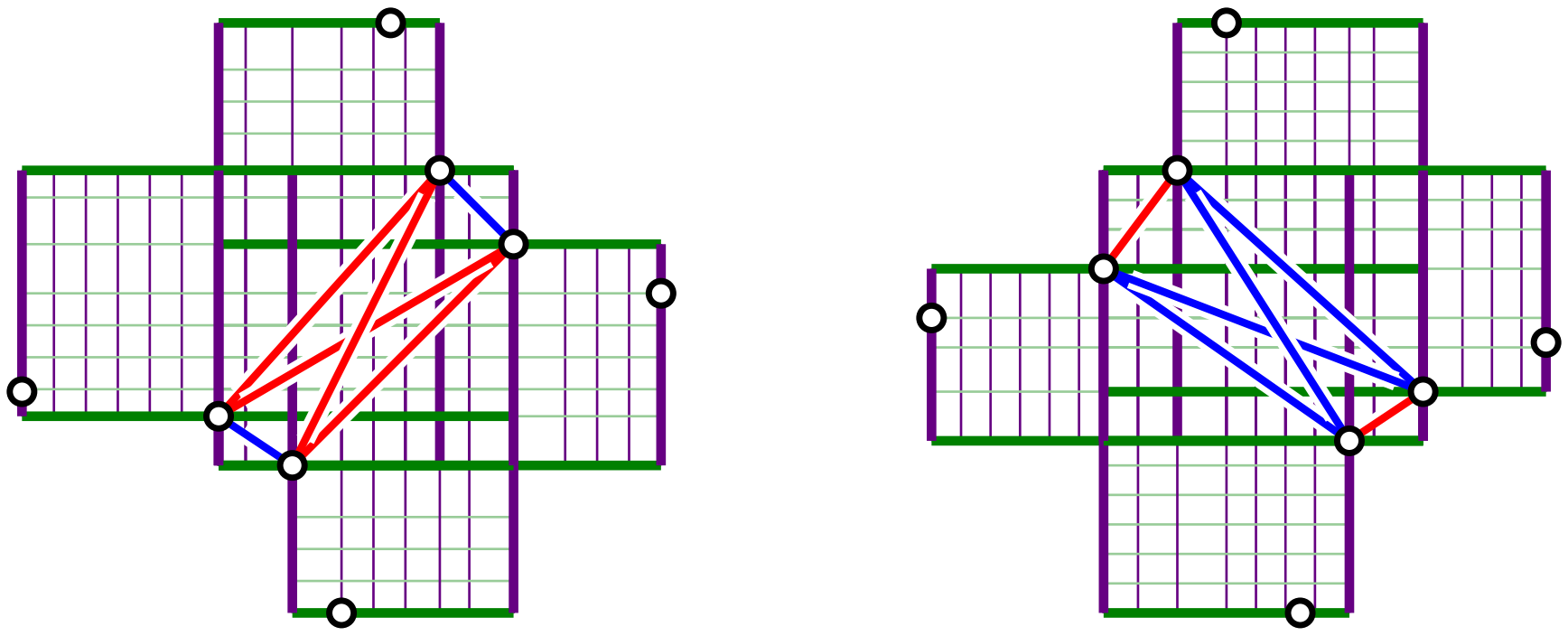
\begin{figure}
        \centering
        
        \begin{tikzpicture}[scale=\PicScale]
          \renewcommand{\GridStep}{1.3}
          \GridG{15}{24}{17}{18}{11}{6}{8}{8}     
          \GridG{17}{18}{20}{15}{8}{8}{0}{9}      
          \GridG{20}{15}{26}{13}{11}{6}{8}{8}     
          \GridG{17}{18}{20}{15}{13}{0}{11}{6}    
          \GridG{17}{18}{20}{15}{11}{6}{8}{8}     
          \DrawGrids
          \TetG{17}{18}{20}{15}{11}{6}{8}{8}
          \Puncture{15}{24} \Puncture{0}{9} \Puncture{26}{13} \Puncture{13}{0}
        \end{tikzpicture}
        \hspace{1.5cm}
        \begin{tikzpicture}[scale=\PicScale]
          \renewcommand{\GridStep}{1.2}
          \GridG{12}{24}{20}{9}{17}{7}{10}{18}    
          \GridG{7}{14}{20}{9}{17}{7}{0}{12}      
          \GridG{10}{18}{25}{11}{20}{9}{7}{14}    
          \GridG{10}{18}{17}{7}{15}{0}{7}{14}     
          \GridG{10}{18}{20}{9}{17}{7}{7}{14}     
          \DrawGrids
          \TetG{10}{18}{20}{9}{17}{7}{7}{14}
          \Puncture{12}{24} \Puncture{0}{12} \Puncture{25}{11} \Puncture{15}{0}
        \end{tikzpicture}
        \caption{The maximal rectangles corresponding to tetrahedra above and below $\Delta$ in the dual graph when $\Delta$ is fan.}
        \label{fig:fan-tets-faces}
    \end{figure}
\end{proof}

We can make a similar convention for the flow graph. Every vertex of $\tilde{\Phi}$ has three directed outgoing edges. By assigning directions to a fixed rectangle $\Delta$, we can label the terminal endpoints of these outgoing edges by $L_{\Phi}(\Delta), M_{\Phi}(\Delta), R_{\Phi}(\Delta)$ for the left, middle, and right rectangles above $\Delta$. In the same way as above, any edge in $\tilde{\Phi}$ with endpoints comparable to $\Delta$ can be labeled with a letter $L, M, $ or $R$ in the forward direction. We will not need backward labeling for the edges of the flow graph.

\subsubsection*{Avoiding singular orbits}
We will now use local directions on a fixed tetrahedron to choose closed directed cycles of $\Gamma$ and $\Phi$ which are not homotopic to unstable prong curves.

\begin{lem}\label{lem:flow-graph-turns}
    Let $\dots \Delta_{-1} \rightarrow \Delta_0 \rightarrow \Delta_1 \rightarrow \dots$ be a bi-infinite directed path of $\tilde{\Phi}$ such that there is some $k$ with $\Delta_{k+1} = M_\Phi(\Delta_k)$. Then $\bigcap \Delta_i$ contains no singular orbit of $\Orb$.
\end{lem}

\begin{proof}
    There are three possibilities for a turn with $\Delta_k$ as a middle vertex. They are $R \rightsquigarrow M$, $L \rightsquigarrow M$, or $M \rightsquigarrow M$. In all cases, we look at $\Delta_{k-1} \cap \Delta_k \cap \Delta_{k+1}$ and we see that the intersection contains no singular orbits. 
\end{proof}

\begin{lem}\label{lem:dual-graph-turns}
     Let $\dots \Delta_{-1} \rightarrow \Delta_0 \rightarrow \Delta_1 \rightarrow \dots$ be a bi-infinite directed path of $\tilde{\Gamma}$ such the sequence of labels $R$/$L$ and $U/D$ for the edges is periodic. Suppose that there is at least one of each $L$, $R$, $U$, and $D$ in the sequence. Then $\bigcap \Delta_i$ contains no singular orbit of $\Orb$.
\end{lem}

\begin{proof}
    Consider the rectangle $\Delta_0$. We need only to argue that none of the singular orbits on its boundary can be in the intersection $\bigcap \Delta_i$. 

    We start by considering $\Delta_{-1} \cap \Delta_0 \cap \Delta_1$. This intersection will be a rectangle with two singular orbits on the boundary. Consider the case where
    \[\Delta_{-1} = D_\Gamma(\Delta_0) \hspace{10pt} \text{and} \hspace{10pt} R_\Gamma(\Delta_0) = \Delta_1.\]
    Then $\Delta_{-1} \cap \Delta_0 \cap \Delta_1$ is a rectangle with a singular orbit $p_1$ on the right boundary and a singular orbit on the bottom boundary, $p_2$. We will give an argument which excludes both of these from the intersection $\bigcap \Delta_i$. The argument for the three other cases (choosing $D$/$U$ and $R$/$L$) follows similarly.

    Note that every tetrahedron $\Delta_i$ above $\Delta_0$ in the sequence either has $p_1$ on its right boundary or does not contain $p_1$ in $\overline{\Delta_i}$. Since the sequence of edge labelings is periodic and contains some $L$, there is a $k > 0$ such that $\Delta_{k+1} = L_\Gamma(\Delta_k)$. The right boundary of $\Delta_{k+1}$ is to the left of the right boundary of $\Delta_k$. Thus, $p_1 \notin \overline{\Delta_{k+1}}$.

    Now we address $p_2$. Every tetrahedron $\Delta_i$ below $\Delta_0$ in the sequence either has $p_2$ on its bottom boundary or does not contain $p_2$ in $\overline{\Delta_i}$. Again, the sequence of edge labelings is periodic and contains some $U$, so there is a $\ell < 0$ such that $\Delta_{\ell-1} = U_{\Gamma}(\Delta_\ell)$. The bottom boundary of $\Delta_{\ell-1}$ is strictly above the bottom boundary of $\Delta_\ell$. Thus, $p_2 \notin \overline{\Delta_{\ell-1}}$.

    This implies that $\Delta_{\ell-1} \cap \Delta_{-1} \cap \Delta_0 \cap \Delta_1 \cap \Delta_{k +1}$ contains no singular orbits. Thus, there are no singular orbits in the infinite intersection.
\end{proof}

\begin{prop}\label{prop:flow-graph-resolution}
    Let $d_1, \dots, d_m$ be the collection of directed cycles of the flow graph $\Phi$ consisting of edges $\Delta \rightarrow M_{\Phi}(\Delta)$. Then each $d_i$ is transversely homotopic to a closed orbit of the flow.
\end{prop}

\begin{proof}
    From Theorem 6.1 in \cite{LMT2023-veering}, we have that each $d_i$ is transversely homotopic to some closed orbit of the flow or some unstable prong curve. By Lemma \ref{lem:flow-graph-turns}, it cannot be an unstable prong curve.
\end{proof}

\begin{prop}\label{prop:dual-graph-resolution}
    There is a decomposition of $\Gamma$ into directed cycles $c_1, \dots, c_k$ with each $c_i$ transversely homotopic to a closed orbit of the flow $\varphi$. 
\end{prop}

\begin{proof}
    The dual graph $\Gamma$ is a finite directed graph where each vertex represents either a toggle or a fan tetrahedron. Note that any directed cycle consisting of only toggle tetrahedra must have an even number of vertices. This follows because when two toggle tetrahedra share a face, they must have opposite veers for their top edges.

    Now we assign a branching (B) or anti-branching (AB) resolution to the vertices of $\Gamma$. If a vertex represents a fan tetrahedron, give it an anti-branching resolution. Consider the induced subgraph of $\Gamma$ on the vertices representing toggle tetrahedra. Then assign B or AB to these vertices so that no two vertices sharing an edge have the same assignment. We can do this because this induced subgraph has only even cycles. Then give the tetrahedra the corresponding resolutions.

    We have now resolved all vertices of $\Gamma$; let $c_1, \dots, c_k$ be the resulting directed cycles. By construction, each of these either (i) passes through at least one fan tetrahedron or (ii) passes through two toggle tetrahedra, one of each resolution. Thus, by Lemma \ref{lem:branching-resolution}, each $c_i$ will have at least one of $R$, $L$, $U$, and $D$ in its edge labeling sequence. We apply Lemma \ref{lem:dual-graph-turns} to their lifts $\tilde{c}_i$ to conclude that none of $c_i$ are homotopic to unstable prong curves. Additionally, we notice that no $c_i$ is homotopic a branch curve of $\Gamma$, and so the homotopy can be made transverse to $\tau^{(2)}$. Hence, applying the results from \cite{LMT2023-veering} summarized in Theorem \ref{lem:closed-cycles}, we have that each $c_i$ is transversely homotopic to a closed orbit of $\varphi$.
\end{proof}

\section{Branched Coverings}\label{sec:branched-coverings}
The goal of this section is to construct maps which will serve as building blocks for the main construction in Section \ref{sec:construction-of-psi}. These are defined in Section \ref{subsec:homotopies-through-branched} and Section \ref{sec:belyi-maps}. In Sections \ref{subsec:homotopies-through-branched} and \ref{subsect:singular set}, we introduce homotopies through branched coverings and branched submersions which offer a new perspective on leafwise branched coverings. Section \ref{sec:belyi-maps} defines Belyi maps which are a key tool for Section \ref{sec:construction-of-psi}. Much of the language and proof techniques for this section are from ``On the Construction of Branched Coverings of Low-dimensional Manifolds'' by Berstein and Edmonds \cite{Berstein1979}.

A \textbf{branched map} between topological manifolds $\psi : M^n \to N^n$ is a map such that every $p \in M$ has a neighborhood $U$ such that $\psi|_U$ is either 
\begin{enumerate}
    \item[(i)] a homeomorphism onto its image,
    \item[(ii)] or a quotient by a finite group of homeomorphisms. 
\end{enumerate}
The set satisfying (ii) is called the \textbf{singular set} $X(\psi)$ and we require it to be a codimension 2 subcomplex. If $M$, $N$, and $\psi$ are smooth, then we refer to $\psi$ as a \textbf{branched immersion}. In this paper, we will commonly assume the smooth structure, especially when $M$ and $N$ are both surfaces, following Remark \ref{rem:regularity}. If $\psi(X(\psi)) =: B$ is also a codimension 2 subcomplex, and 
\[\psi : M \setminus \psi^{-1}(B) \to N \setminus B\]
is a covering map, then we call $\psi$ a \textbf{branched covering map}. For example, this happens in the case that $M$ and $N$ are compact, $N$ is connected, and $\psi$ is proper. If $\psi$ is a finite-to-one branched covering map, we define the \textbf{degree of $\psi$} to be $\max\{\psi^{-1}(y) \: | \: y \in N\}$.

For a branched covering between surfaces $\psi : S \to T$, the singular set is a discrete set of \textbf{critical points} $p_1, \dots, p_n$ such that the restricted map $\psi : S \setminus \{\psi^{-1}(\psi(p_i))\} \to T \setminus \{\psi(p_i)\}$ is a covering map. Around each point $x$ in $S$, $\psi$ can be locally modeled in complex coordinates by $z \mapsto z^k$ for $k \geq 1$ (with $z(x) = 0$ in the coordinate system). The \textbf{degree at $x$} is $k$ in the above definition; this is denoted $\deg(\psi; x)$. A critical point of $\psi$ has degree $\geq 2$ and the \textbf{order} of the critical point is $k - 1$. The image of a critical point is a \textbf{critical value}.

We will commonly consider branched maps $\psi : S \to T$ between surfaces with boundary. If $\psi$ is a proper map, we can still call it a branched covering. The definitions for degree, order, and critical values are still the same. If $\psi$ is not proper, there may not be a well-defined global degree. We again refer to such a map as a branched map or branched immersion.

\subsection{Homotopies through branched coverings}\label{subsec:homotopies-through-branched}

Two branched coverings $\psi_0, \psi_1 : M^n \to N^n$ are \textbf{b-homotopic} if there is a homotopy $\Psi_t$, $t \in [0,1]$ between $\psi_0$ and $\psi_1$ with each $\Psi_t$ a branched covering. The map $\Psi : M \times [0,1] \to N$ is called a \textbf{b-homotopy}. The degree of a b-homotopy is the degree of $\Psi_t$ for any $t$ (note that the degree is constant). 

For branched coverings of surfaces with boundary, we require a b-homotopy to be constant on the boundary. We can make an analogous definition for b-homotopies of branched immersions. Most of the time, these will also be homotopies relative to the boundary. In this last situation, the degree is not defined.

Let $\Psi : S \times [0,1] \to T$ be a b-homotopy for surfaces $S$ and  $T$. Then define $X(\Psi) := \bigcup_{t \in [0,1]} X(\Psi_t)$ to be the \textbf{singular set}. We notice that
\begin{enumerate}
    \item[(i)] $\Psi$ is a submersion outside of $X(\Psi)$. This follows because it is given locally by a continuous family of immersions.
    \item[(ii)] In a neighborhood of the singular set, $\Psi$ is locally a continuous family of branched immersions. This is by construction.
\end{enumerate}

A map from a 3-manifold to a surface with a 1-dimensional singular set and satisfying conditions (i) and (ii) will be called a \textbf{branched submersion}. Leafwise branched coverings are examples of branched submersions. 

Also, we notice that $\Psi$ factors as a composition of a 3-manifold branched covering and a projection. Let $\hat{\Psi} : S \times [0,1] \to T \times [0,1]$ be given by $\hat{\Psi}(x, t) = \left(\Psi_t(x), t\right)$ and $\pi : T \times [0,1] \to T$ be projection onto the first factor. Then $\Psi = \pi \circ \hat{\Psi}$ and $X(\Psi)$ is also the singular set of $\hat{\Psi}$. Locally, all branched submersions take on this form.

\begin{example}[b-homotopies on a disk]\label{ex:homotopies-through-maps-on-disk}
    Any continuous family of degree $d$ rational maps $\psi_t : \hat{\C} \to \hat{\C}$ is an example of a b-homotopy. In fact, these locally parameterize all b-homotopies in the same way that rational maps locally parameterize branched coverings. In particular, consider the following specific examples.

    \begin{enumerate}
        \item \textbf{Splitting off a critical point:} $f_t(z) = z^{k-1}(z - t)$ for $t \in [0,1]$. At $t = 0$, $f_0$ has one critical point of order $k-1$. At every non-zero $t$, $f_t$ has one critical point of order $k-2$ and one of order $1$.
        \item \textbf{Do-si-do of critical points:} $g_t(z) = z^3 + e^{2\pi i t}z$ for $t \in [0,1]$. Note that $g_0 = g_1$ and $g_t$ has two critical points of order 1 for all $t$. Throughout the homotopy, they change places.
        \item \textbf{Do-si-do around an extra point: } $h_t = z^2(z^2 - e^{2\pi i t})$ for $t \in [0,1]$. For every $t$, $h_t$ has one critical point of order $1$ at $z = 0$ and two other critical points of order 1 which perform a half twist during the homotopy.
    \end{enumerate}

    We modify each of these examples to build three b-homotopies $D^2 \times [0,1] \to D^2$ with specified critical locus. Consider $f_t$ as defined above. Let $\gamma \subset \hat{\C}$ be the circle of radius 2 centered at 0. Note that $f_t^{-1}(\gamma)$ is a Jordan curve for all $t$ and the map

    \[f_t : f_t^{-1}(\gamma) \to \gamma\]
    is a $k$-fold covering map on the circle. Both $\gamma$ and $f_t^{-1}(\gamma)$ bound a disk in $\C$, let them be called $D$ and $D_t$ respectively. Then identify $\bigcup D_t$ with $D \times [0,1]$ with a fiberwise homeomorphism.

    Then, up to a homeomorphism, $f$ restricts to a branched submersion $f : D \times [0,1] \to D$ such that $f|_{\partial D \times \{t\}}$ is a $k$-fold covering map and constant in $t$.

    We can repeat this same construction for $g$ and $h$ as defined above. We obtain three b-homotopies $D \times [0,1] \to D$ which we will call $\sigma$, $\delta$, and $\delta^+$, coming from $f$, $g$, and $h$, respectively, shown in Figure \ref{fig:b-homotopies}.  

    \begin{figure}
        \centering
        \includegraphics[width=0.5\linewidth]{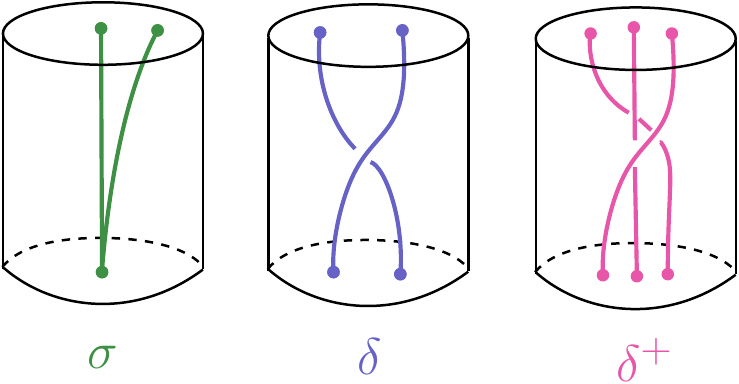}
        \caption{Three b-homotopies $D^2 \times [0,1] \to D^2$}
        \label{fig:b-homotopies}
    \end{figure}
\end{example}

\begin{rem}[Local model for critical points]
    For a branched immersion $\psi : S \to T$, we defined the local model around a critical point to be $z \mapsto z^k$. However, for our purposes involving branched submersions, it will be more convenient to locally model by just multiplying the angle by $k$ (i.e. $(r, \theta) \mapsto (r, k\theta)$ in polar coordinates). We then no longer have a smooth map if the surfaces are smooth. To fix this, put an orbifold structure on $S$ with angle $2 \pi k$ around each critical point $p$ (where $k = \deg(\psi; p)$). This makes the local model $(r, \theta) \mapsto (r, k\theta)$ a smooth orbifold map.
    
    This modification ensures that if $\Psi : M \to T$ is a branched submersion and $S \subset M$ is a smoothly embedded surface transverse to $X(\Psi)$ and all pre-image fibers $\Psi^{-1}(b)$, then the restriction $\Psi|_S$ is a branched immersion. 
\end{rem}

\subsection{Operations on b-homotopies}\label{subsec:operations-b-homotopies}

\begin{itemize}
    \item If $\psi : S \to T$ is a branched immersion, then we can \textbf{suspend} $\psi$ to make a constant b-homotopy. This map is defined as 
    \[\hat{\psi} : S \times [0,1] \to T, \hspace{20pt} \hat{\psi}(x, t) = \psi(x).\]

    \item We define the \textbf{reflection} of a b-homotopy $\Psi : S \times [0,1] \to T$ to be the map 
    \[\overline{\Psi} : S \times [0,1] \to T, \hspace{20pt} \overline{\Psi}(x, t) := \Psi(x, 1-t).\]

    \item Given two b-homotopies $\Psi, \Psi' : S \times [0,1] \to T$ between the same surfaces, if $\Psi_1 = \Psi'_0$, we can combine them to make a single b-homotopy. The \textbf{stack} of $\Psi$ and $\Psi'$ is defined as

\[\Psi \cdot \Psi' : S \times [0, 1] \to T, \hspace{20pt} \Psi \cdot \Psi' (x, t) = \begin{cases}
    \Psi(x, 2t) & 0 \leq t \leq \frac{1}{2} \\
    \Psi'(x, 2t-1) & \frac{1}{2} \leq t \leq 1
\end{cases}.\]
\end{itemize}

\begin{constructex}[Inserting a b-homotopy in a disk]\label{const:inserting-in-a-disk}
    Suppose that $\Psi : S \times [0,1] \to T$ is a b-homotopy for general surfaces and there is a continuous family of disks $D_t \subset S$ for which $\Psi|_{D_t \times \{t\}}$ is a branched covering onto an image disk in $T$. Then $\Psi|_{\partial D_t \times \{t\}}$ is a $k$-fold covering map on the circle for some $k$. 

    Let $H : D^2 \times [0,1] \to D^2$ be any degree $k$ b-homotopy. Then choose a homeomorphism identifying $\partial D^2 \times \{t\}$ with $\partial D_t$ so that $H$ and $\Psi$ are equal on $\partial D_t$ for all $t$.

    Then we define a new map $\Psi \:\natural \: H$ by replacing $\Psi|_{\bigcup D_t}$ with $H$ and gluing with this boundary homeomorphism. We call this an \textbf{insertion of $H$}.
\end{constructex}

\subsection{Homotoping the singular set}\label{subsect:singular set}
We now describe ways to modify the singular set of a branched covering and a b-homotopy locally in order to achieve some desired arrangement.

In \cite{Berstein1979}, Berstein--Edmonds show that every branched covering $\psi : D^2 \to D^2$ is b-homotopic rel $\partial D$ boundary to a simple branched covering (Lemma 3.2). In their proof, they actually show that every degree $d$ branched covering $D^2 \to D^2$ is b-homotopic to the map $z \mapsto z^d$ on $\D$ in complex coordinates. This implies that every degree $d$ branched covering from the disk to itself is b-homotopic. We can apply this proof technique to obtain an analogous result for b-homotopies.

\begin{lem}\label{lem:homotopic-b-homotopies}
    Let $\Psi, \Psi' : D^2 \times [0,1] \to D^2$ both be degree $d$ b-homotopies. Then they are homotopic through b-homotopies rel $\partial D^2 \times [0,1]$.
\end{lem}

\begin{proof}
    Since $\Psi$ is degree $d$ then $\Psi|_{\partial D^2 \times \{t\}}$ is a d-fold covering map on the circle. By definition, $\Psi|_{\partial D^2 \times \{t\}}$ is constant in $t$. Up to homeomorphism, we may assume $\Psi|_{\partial D^2 \times [0,1]} = \Psi'_{\partial D^2 \times [0,1]}$.

    Let $f_d : D^2 \to D^2$ be the branched covering which is the cone on $\Psi|_{\partial D^2 \times \{0\}}$. In other words, $f_d$ is equivalent to the map $z \mapsto z^d$ on the unit disk $\D$. Let $F_d : D^2 \times [0,1] \to D^2$ be the suspension of b-homotopy $f_d$. Then both $\Psi$ and $\Psi'$ are homotopic through b-homotopies to $F_d$ by an Alexander trick applied simultaneously to each $D^2 \times \{t\}$.
\end{proof}

\begin{lem}\label{lem:homotopic-rel-full-boundary}
    Let $\Psi, \Psi' : D^2 \times [0,1] \to D^2$ be b-homotopies such that $\Psi_0 = \Psi'_0$ and $\Psi_1 = \Psi_1'$. Then $\Psi$ and $\Psi'$ are homotopic through b-homotopies rel $\partial(D^2 \times [0,1])$.
\end{lem}

\begin{proof}
    Note that $\Psi$ and $\Psi'$ must have the same degree because of the condition on their boundary maps. We apply Lemma \ref{lem:homotopic-b-homotopies} to build a homotopy through b-homotopies between $\Psi|_{D^2 \times [\varepsilon, 1- \varepsilon]}$ and $\Psi'_{D^2 \times [\varepsilon, 1- \varepsilon]}$. Let $G_t : D^2 \times [\varepsilon, 1- \varepsilon] \to D^2$ be this homotopy. 

    For each $t$, branched coverings $\Psi_0$ and $G_t |_{D^2 \times \{\varepsilon\}}$ are b-homotopic and the same for $\Psi_1$ and $G_t |_{D^2 \times \{1- \varepsilon\}}$. Let 
    \[K_t : D^2 \times [0, \varepsilon] \to D^2 \hspace{10pt} \text{and} \hspace{10pt} L_t : D^2 \times [1- \varepsilon, 1] \to D^2\]
    be these respective b-homotopies and note that we can change them continuously with respect to $t$. 

    Then, stack $L_t \cdot G_t \cdot K_t =: H_t$ to get 1-parameter family of b-homotopies with $H_t|_{D^2 \times \{i\}} = \Psi_i$ for $i = 0,1$. Then $H_0 = \Psi$ and $H_1$ is $\Psi'$ with a possible slight perturbation.
\end{proof}

\begin{cor}[of Lemma \ref{lem:homotopic-b-homotopies}]
    If two b-homotopies $\Psi, \Psi' : S \times  [0,1] \to T$ differ by an insertion in a disk according to Construction \ref{const:inserting-in-a-disk}, then they are homotopic through b-homotopies.
\end{cor}

Two branched coverings $\psi_0, \psi_1 : M^n \to N^n$ are \textbf{equivalent} if there are homeomorphisms $f : M \to M$ and $g : N \to N$ such that $g \circ \psi_0 = \psi_1 \circ f$. If both $g$ and $f$ are isotopic to the identity, this equivalence gives a b-homotopy between $\psi_0$ and $\psi_1$ where the singular set is a 1-manifold. In the case that both $M$ and $N$ are either the disk or $S^2$, all homeomorphisms are isotopic to the identity, forgetting marked points. We apply this observation for the following results.

One way to check for equivalence of branched coverings is to use \textbf{Hurwitz systems} (or monodromy representations). Let $\psi : S \to T$ be a branched cover of degree $d$. Let $B_\psi \subset T$ be its critical values and choose a basepoint $* \in T$. Then, upon choosing a labeling of $\psi^{-1}(*)$ with $d$ letters $\{1, \dots d\}$, we have a representation of the fundamental group of $T - B_\psi$ to the symmetric group.
\[\rho(\psi) : \pi_1(T - B_\psi, *) \to S_d\]
For each based loop in $T - B_\psi$, lift it to a sequence of arcs under the covering map to determine a permutation of $\psi^{-1}(*)$. This representation $\rho(\psi)$ is determined up to inner automorphism of $S_n$.

In \cite{Berstein1979} (2.1), Berstein--Edmonds state the Hurwitz Classification Theorem which says that two branched coverings $\psi, \psi' : S \to T$ are equivalent if and only if there is a homeomorphism $h : (T, B_\psi, *) \to (T, B_{\psi'}, *)$ such that $\rho(\psi') = \rho(\psi) h_*$.

\begin{lem} \label{lem:equivalence-two-crit-points}
    Any two branched coverings $\psi_0, \psi_1 : D^2 \to D^2$ with one critical point of degree $n$ and one critical point of degree $k$ and distinct critical values are equivalent.
\end{lem}

\begin{proof}
    First, we note that the Riemann-Hurwitz formula implies that $\psi_0$ and $\psi_1$ have the same degree. Indeed, for a branched cover $\psi : S \to T$, we have 
    \[\chi(S) = \deg(\psi) \cdot \chi(T) - \sum \left(\deg(\psi;x) -1\right).\]
    Since $\psi_0$ and $\psi_1$ have the same numbers and degrees of critical points, they have the same total degree $d = n + k -1$.

    Next, we consider the possible Hurwitz systems for $\psi_0$ and $\psi_1$. Note that $B_{\psi_0}$ consists of two points $b_1$ and $b_2$ which are images of critical points with degree $n$ and $k$, respectively. Pick a basepoint $* \in D^2 - B_{\psi_0}$ and a labeling of $\psi_0^{-1}(*)$. Let $\alpha_1$ and $\alpha_2$ be based loops encircling $b_1$ and $b_2$, respectively. Then $\sigma_1 := \rho(\psi_0)(\alpha_1)$ is an $n$-cycle and $\sigma_2 := \rho(\psi_0)(\alpha_2)$ is a $k$-cycle, and (up to a possible relabeling)
    \[\sigma_1 \cdot \sigma_2 = (1 \: 2 \: 3 \: \dots \: d).\]
    We claim that all such factorizations $\sigma_1 \cdot \sigma_2$ differ by an inner automorphism of $S_d$.

    Note that $\sigma_1$ fixes $k-1$ letters and $\sigma_2$ is of length $k$. Thus, since $\sigma_1 \cdot \sigma_2$ fixes no letters, there is only one letter appearing in both $\sigma_1$ and $\sigma_2$. The action of $\sigma_1$ on the other $n-1$ letters is prescribed, as well as the action of $\sigma_2$ on the $k-1$ letters fixed by $\sigma_1$. Thus, we must have
    \[\sigma_1 = (\delta_1 \: \delta_2 \: \dots \: \delta_n) \hspace{20pt} \sigma_2 = (\delta_1 \: \delta_{n+1} \: \dots \: \delta_{n + k-1})\]
    where $\delta_i + 1 = \delta_{i+1}$ with indices taken modulo $n + k -1$. We then see that up to relabeling, all choices are equivalent. We can then apply the Hurwitz Classification Theorem to conclude that $\psi_0$ and $\psi_1$ are equivalent.
\end{proof}

\begin{cor}\label{cor:two-crit-points-b-homotopy}
    Let $\Psi : D^2 \times [0,1] \to D^2$ be a b-homotopy such that $\Psi_0, \Psi_1 : D^2 \to D^2$ each have one critical point of degree $n$ and one of degree $k$. Then $\Psi$ is homotopic through b-homotopies rel $\partial (D^2 \times [0,1])$ to a b-homotopy with singular set a 1-manifold.
\end{cor}

\begin{proof}
    If $\Psi_0$ and $\Psi_1$ only have one critical value, then perturb them slightly to branched coverings $\Psi_0'$ and $\Psi_1'$ which have two critical values. The b-homotopy from $\Psi_i$ to $\Psi_i'$ has critical locus a 1-manifold. Then, apply Lemma \ref{lem:equivalence-two-crit-points} to conclude that $\Psi_0'$ and $\Psi_1'$ are equivalent by homeomorphisms $f, g : D^2 \to D^2$ such that 
    \[g \circ \Psi_0' = \Psi_1' \circ f \hspace{10pt} \Rightarrow \hspace{10pt} \Psi_0' = g^{-1} \circ \Psi_1' \circ f.\]
    Both $f$ and $g$ are isotopic to the identity by isotopies $f_t$ and $g_s$. Throughout that isotopy, the map $g_s \circ \Psi_1' \circ f_t$ is a branched covering with one critical point of degree $n$, one critical point of degree $k$, and two distinct critical values for all $s$ and $t$. Thus, there is a b-homotopy from $\Psi_0$ to $\Psi_1'$ with singular set a 1-manifold.

    Let $H : D^2 \times [0,1] \to D^2$ be the stack of the perturbations and this b-homotopy. Then $H|_{D^2 \times \{0\}} = \Psi_0$ and $H|_{D^2 \times \{1\}} = \Psi_1$ and the singular set of $H$ is a 1-manifold. Finally, we apply Lemma \ref{lem:homotopic-rel-full-boundary} to conclude that $\Psi$ and $H$ are homotopic through b-homotopies rel $\partial(D^2 \times [0,1])$.
\end{proof}

\subsection{Belyi barycentric branched coverings}\label{sec:belyi-maps}

We now turn to a specific kind of branched covering which are easily constructed from a triangulation. This will be a key tool in Section \ref{sec:construction-of-psi}.

\begin{defn}
    A \textbf{Belyi map} is a branched covering $\psi : S \to S^2$ which has exactly 3 critical values.
\end{defn}

\begin{rem}
    This is a topological version of a Belyi function---a holomorphic map from a compact Riemann surface to $\PP^1$ ramified over $\{0, 1, \infty\}$. In 1980, Belyi showed that a Riemann surface admits a Belyi function if and only if it is a non-singular algebraic curve with algebraic number coefficients \cite{Bely1980}. Belyi functions are expressed in a combinatorial way using dessins d'enfants which dates at least to the work of Klein. We use the same checkerboard coloring scheme in this paper.
\end{rem}

\begin{construct}\label{const:-belyi-map}
    Suppose that $S$ is a surface with a triangulation $\tau$. Then there is a Belyi map $\psi : S \to S^2$ naturally associated to $\tau$.
\end{construct}

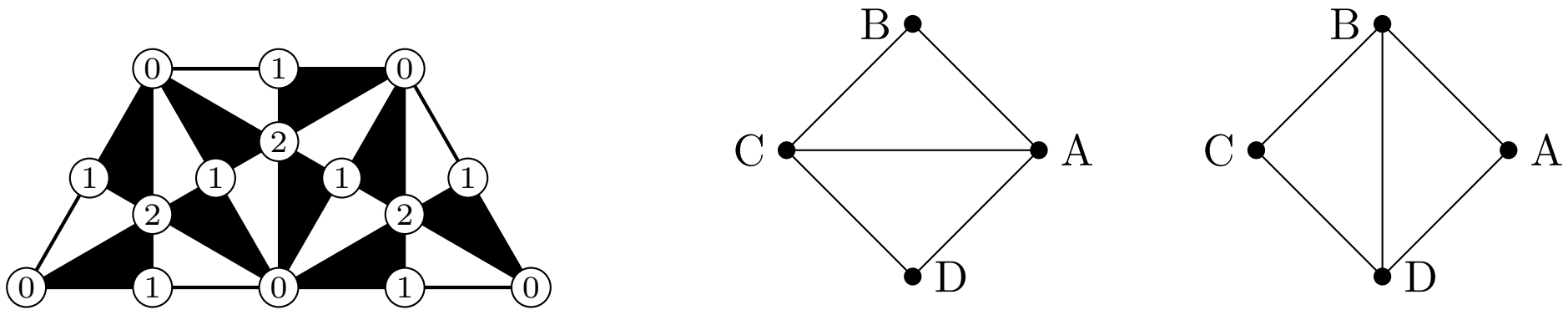
\begin{figure}[htbp]
    \centering
    \begin{tikzpicture}[scale=2, vertex/.style={circle, draw, fill=white, inner sep=1pt, font=\tiny}]

    \coordinate (V0a) at (0,0);
    \coordinate (V0b) at (1,0);
    \coordinate (V0c) at (0.5, 0.866);
    \coordinate (V0d) at (1.5, 0.866);
    \coordinate (V0e) at (2, 0);

    \coordinate (E1_ab) at (0.5, 0);
    \coordinate (E1_bc) at (0.75, 0.433);
    \coordinate (E1_ca) at (0.25, 0.433);
    \coordinate (E1_bd) at (1.25, 0.433);
    \coordinate (E1_cd) at (1, 0.866);
    \coordinate (E1_be) at (1.5, 0);
    \coordinate (E1_de) at (1.75, 0.433);

    \coordinate (F2_1) at (0.5, 0.289); 
    \coordinate (F2_2) at (1, 0.577);   
    \coordinate (F2_3) at (1.5, 0.289);   

    
    \fill[black] (V0a) -- (E1_ab) -- (F2_1) -- cycle;
    \fill[black] (V0b) -- (E1_bc) -- (F2_1) -- cycle;
    \fill[black] (V0c) -- (E1_ca) -- (F2_1) -- cycle;

    \fill[black] (V0b) -- (E1_bd) -- (F2_2) -- cycle;
    \fill[black] (V0d) -- (E1_cd) -- (F2_2) -- cycle;
    \fill[black] (V0c) -- (E1_bc) -- (F2_2) -- cycle;

    \fill[black] (V0d) -- (E1_bd) -- (F2_3) -- cycle;
    \fill[black] (V0e) -- (E1_de) -- (F2_3) -- cycle;
    \fill[black] (V0b) -- (E1_be) -- (F2_3) -- cycle;

    \draw[thick] (V0a) -- (V0b) -- (V0e) -- (V0d) -- (V0c) -- cycle;
    \draw[thick] (V0b) -- (V0c) -- (V0d);
    
    \foreach \f/\a/\b/\c/\ab/\bc/\ca in {F2_1/V0a/V0b/V0c/E1_ab/E1_bc/E1_ca, 
                                          F2_2/V0b/V0d/V0c/E1_bd/E1_cd/E1_bc, 
                                          F2_3/V0b/V0d/V0e/E1_bd/E1_de/E1_be} {
        \draw (\f) -- (\a); \draw (\f) -- (\b); \draw (\f) -- (\c);
        \draw (\f) -- (\ab); \draw (\f) -- (\bc); \draw (\f) -- (\ca);
    }

    \foreach \p in {V0a, V0b, V0c, V0d, V0e} \node[vertex] at (\p) {0};
    \foreach \p in {E1_ab, E1_bc, E1_ca, E1_bd, E1_cd, E1_be, E1_de} \node[vertex] at (\p) {1};
    \foreach \p in {F2_1, F2_2, F2_3} \node[vertex] at (\p) {2};

\end{tikzpicture}
    \hspace{30pt}
    \begin{tikzpicture}
    \tikzstyle{vertex}=[circle, minimum size=4pt, fill, inner sep=0pt]
    \tikzstyle{label}=[font=\small]

    \node[vertex] at (0,1) {};
    \node[label, left=1pt] at (0,1) {B};
    \node[vertex] at (-1,0) {};
    \node[label, left=1pt] at (-1,0) {C};
    \node[vertex] at (1,0) {};
    \node[label, right=1pt] at (1,0) {A};
    \node[vertex] at (0,-1) {};
    \node[label, right=1pt] at (0,-1) {D};

    \draw (1,0) -- (0,1);
    \draw (-1,0) -- (0,1);
    \draw (-1,0) -- (0,-1);
    \draw (1,0) -- (0,-1);
    \draw (-1,0) -- (1,0);
\end{tikzpicture}
\hspace{10pt}
    \begin{tikzpicture}
    \tikzstyle{vertex}=[circle, minimum size=4pt, fill, inner sep=0pt]
    \tikzstyle{label}=[font=\small]

    \node[vertex] at (0,1) {};
    \node[label, left=1pt] at (0,1) {B};
    \node[vertex] at (-1,0) {};
    \node[label, left=1pt] at (-1,0) {C};
    \node[vertex] at (1,0) {};
    \node[label, right=1pt] at (1,0) {A};
    \node[vertex] at (0,-1) {};
    \node[label, right=1pt] at (0,-1) {D};

    \draw (1,0) -- (0,1);
    \draw (-1,0) -- (0,1);
    \draw (-1,0) -- (0,-1);
    \draw (1,0) -- (0,-1);
    \draw (0,1) -- (0,-1);
\end{tikzpicture}

    \caption{(left) A piece of a barycentric subdivision with appropriate coloring. (right) Two triangulations which differ by a 2-2 move.}
    \label{fig:barycentric_subdivision}
\end{figure}

\begin{proof}[Construction of \ref{const:-belyi-map}] \renewcommand{\qedsymbol}{\ensuremath{\triangle}}
    Let $\tau'$ be the barycentric subdivision of $\tau$. Vertices in $\tau'$ are either at vertices of $\tau$ (0-dim), centers of edges of $\tau$ (1-dim), or centers of faces of $\tau$ (2-dim). Label each vertex of $\tau'$ with $k \in \{0,1,2\}$ for the dimension of the corresponding cell in $\tau$. Color in alternating triangles of $\tau'$ using the following procedure. For a triangle $\Delta$, if the counterclockwise cyclic order of its vertices is $(0, 1, 2)$, then color $\Delta$ black. Otherwise, color $\Delta$ white. See Figure \ref{fig:barycentric_subdivision} for an example.

    Next we put a corresponding triangulation on the sphere. Label three marked points on the sphere with $p_0$, $p_1$, $p_2$. Then add an edge between $p_i$ and $p_j$ for each pair $i \neq j$. These edges divide the sphere into two triangles. Let $\Delta_B$ be the triangle with vertices in counterclockwise cyclic order $(p_0, p_1, p_2)$; color it black. The other triangle $\Delta_W$ is colored white. Finally, define a map $\psi: S \to S^2$ piecewise on each triangle of $\tau'$. For a triangle $\Delta \in \tau$, map $\Delta$ via a diffeomorphism to $\Delta_{B/W}$ depending on the color of $\Delta$. Match up each vertex labeled $k$ with $p_k$. Then define $\psi$ on the edges so it is a smooth map. Then $\psi$ is a Belyi branched covering.
\end{proof}

\begin{defn}
    Suppose that $\tau_0$ and $\tau_1$ are two triangulations of a surface $S$. We say that they \emph{differ by a 2-2 move} if there is a single edge deletion and replacement which turns $\tau_0$ into $\tau_1$ according to the local model in Figure \ref{fig:barycentric_subdivision} (right). We may also say that their corresponding Belyi maps differ by a 2-2 move.
\end{defn}

\begin{prop}[2-2 move]\label{prop:2-2-move}
    Suppose that $\tau_0, \tau_1$ are two triangulations which differ by a 2-2 move and let $\psi_0, \psi_1 : S \to S^2$ be their corresponding Belyi maps according to Construction \ref{const:-belyi-map}. Then $\psi_0$ and $\psi_1$ are b-homotopic.
\end{prop}

\begin{proof}
    Let $R \subset S$ be the rectangle composed of two triangles from $\tau_0$ and two triangles from $\tau_1$ in which the 2-2 move happens.  Label the vertices of $R$ by $g_1, g_2, g_3, g_4$ so that there is an edge between $g_1$ and $g_3$ in $\tau_0$ and an edge between $g_2$ and $g_4$ in $\tau_1$. Note that each $g_j$ is a critical point of the maps $\psi_0$ and $\psi_1$. The other critical points are labeled by $b_j$ and $r_j$ in Figure $\ref{fig:split-homotopy}$.

    Let $p_0 := \psi_i(g_j)$ be the critical value for all $g_j$ and let $\alpha \subset S^2$ be a small circle centered at $p_0$. Then $\psi^{-1}_i(\alpha)$ has a connected component encircling $g_j$ for each $j = 1, \dots, 4$. Let $\alpha_{i,j}$ be this component and let $D_{i,j}$ be the disk it bounds containing $g_j$. Note that $\psi_i|_{\alpha_{i,j}}$ is a $k$-fold covering map onto $\alpha$; $k \geq 2$ is the valence of $g_j$ in the triangulation $\tau_i$.

    Suspend $\psi_0$ to a b-homotopy $\widehat{\psi_0}$ and insert the splitting homotopy $\sigma$ in $D_{0,1} \times [0,1]$ and $D_{0,3} \times [0,1]$ according to Construction \ref{const:inserting-in-a-disk}, splitting critical points $g_1$ and $g_3$. Let $G$ be the resulting b-homotopy. Do this so that $G_0|_R$ and $G_1|_R$ are the corresponding labeled maps defined by Figure \ref{fig:split-homotopy}. Repeat the analogous construction to split critical points $g_2$ and $g_4$ for $\psi_1$ and obtain a b-homotopy $H$ so that $H_1|_R$ and $H_0|_R$ are the maps labeled in Figure \ref{fig:split-homotopy}.

    Now we build a b-homotopy between $G_1$ and $H_0$ to complete the proof. Consider the two b-homotopies $\rho, \lambda : \overline{R} \times [0,1] \to S^2$ shown in Figure \ref{fig:rho-lambda}. They are constructed by a sequence of isotopies rel $\partial$, splitting critical points, combining critical points, and retriangulation. These two maps differ by how they connect the critical points at the centers of faces on $R \times \{0\}$ and $R \times \{1\}$. Also, notice that $\rho_0 = \lambda_0 = G_1|_R$ and $\rho_1 = \lambda_1 = H_0|_R$ so they can be inserted between $G_1|_R$ and $H_0|_R$ to obtain a b-homotopy from $\psi_0$ to $\psi_1$.
    \begin{figure}
    \centering
    \begin{tikzpicture}[ scale=0.7,
    dot/.style={circle,draw,minimum size=4pt,inner sep=0pt},
    blue/.style={dot,fill=blue},
    red/.style={dot,fill=red},
    green/.style={dot,fill=green!60!black},
    boxed/.append style={draw, rectangle, inner sep=2pt},
    ]
        
        \def\xL{-3}
        \def\xl{-1.5}
        \def\xc{0}
        \def\xr{1.5}
        \def\xR{3}

        \coordinate (gtt) at (\xc,2);
        \coordinate (gtl) at (\xL,0);
        \coordinate (gtb) at (\xc,-2);
        \coordinate (gtr) at (\xR,0);
    
        \coordinate (btc) at (\xc,0);
        \coordinate (btlu) at (\xl,1);
        \coordinate (btld) at (\xl,-1);
        \coordinate (btru) at (\xr,1);
        \coordinate (btrd) at (\xr,-1);
    
        \coordinate (rtt) at (\xc,1);
        \coordinate (rtb) at (\xc,-1);

        \coordinate (gbt) at (\xc,8);
        \coordinate (gbl) at (\xL,6);
        \coordinate (gbb) at (\xc,4);
        \coordinate (gbr) at (\xR,6);
    
        \coordinate (bbc) at (\xc,6);
        \coordinate (bblu) at (\xl,7);
        \coordinate (bbld) at (\xl,5);
        \coordinate (bbru) at (\xr,7);
        \coordinate (bbrd) at (\xr,5);
    
        \coordinate (rbl) at (-1.125,6);
        \coordinate (rbr) at (1.125,6);
    
        \draw[thick] (gtl) -- (gtt) -- (gtr) -- (gtb) -- cycle;
        \draw[thick] (gtl) -- (btc) -- (gtr);

        \draw[thick] (gbl) -- (gbt) -- (gbr) -- (gbb) -- cycle;
        \draw[thick] (gbb) -- (bbc) -- (gbt);

        \draw[fill=gray] (gtt) -- (btlu) -- (rtt) -- cycle;
        \draw[fill=gray] (rtt) -- (gtl) -- (btc) -- cycle;
        \draw[fill=gray] (rtt) -- (gtr) -- (btru) -- cycle;
        \draw[fill=gray] (gtb) -- (btrd) -- (rtb) -- cycle;
        \draw[fill=gray] (rtb) -- (gtr) -- (btc) -- cycle;
        \draw[fill=gray] (rtb) -- (gtl) -- (btld) -- cycle;

        \draw[fill=gray] (gbt) -- (bblu) -- (rbl) -- cycle;
        \draw[fill=gray] (rbl) -- (gbl) -- (bbld) -- cycle;
        \draw[fill=gray] (rbl) -- (gbb) -- (bbc) -- cycle;
        \draw[fill=gray] (gbb) -- (bbrd) -- (rbr) -- cycle;
        \draw[fill=gray] (rbr) -- (gbr) -- (bbru) -- cycle;
        \draw[fill=gray] (rbr) -- (gbt) -- (bbc) -- cycle;

        \foreach \p in {gtt, gtb, gtl, gtr, gbt, gbb, gbl, gbr} \node[green] at (\p) {};
    
        \node[below left] at (gbl) {$g_1$};
        \node[below] at (gbb) {$g_2$};
        \node[below right] at (gbr) {$g_3$};
        \node[above] at (gbt) {$g_4$};
        \node[below left] at (gtl) {$g_1$};
        \node[below] at (gtb) {$g_2$};
        \node[below right] at (gtr) {$g_3$};
        \node[above] at (gtt) {$g_4$};

        \foreach \p in {btc, btlu, btld, btru, btrd, bbc, bblu, bbld, bbru, bbrd} \node[blue] at (\p) {};
    
         \node[below left] at (bbld) {$b_1$};
         \node[below right] at (bbrd) {$b_2$};
         \node[above right] at (bbru) {$b_3$};
         \node[above left] at (bblu) {$b_4$};
         \node[below right] at (bbc) {$b_6$};
    
        \node[below left] at (btld) {$b_1$};
         \node[below right] at (btrd) {$b_2$};
         \node[above right] at (btru) {$b_3$};
         \node[above left] at (btlu) {$b_4$};
         \node[below left] at (btc) {$b_5$};
    
        \foreach \p in {rtt, rtb, rbl, rbr} \node[red] at (\p) {};
    
          \node[above left] at (rbl) {$r_3$};
         \node[below right] at (rbr) {$r_4$};
         \node[below left] at (rtb) {$r_1$};
         \node[below right] at (rtt) {$r_2$};

         \node[boxed] at (\xL, 8.2) {\textbf{\large$\mathbf{\psi_1|_R = H_1|_R}$}};
         \node[boxed] at (\xL, -2.2) {\textbf{\large$\mathbf{\psi_0|_R = G_0|_R}$}};
    \end{tikzpicture}
    \hspace{40pt}
        \begin{tikzpicture}[ scale=0.7,
    dot/.style={circle,draw,minimum size=4pt,inner sep=0pt},
    blue/.style={dot,fill=blue},
    red/.style={dot,fill=red},
    green/.style={dot,fill=green!60!black},
    orange/.style={dot,fill=orange},
    boxed/.append style={draw, rectangle, inner sep=2pt},
    ]
        
        \def\xL{-3}
        \def\xl{-1.5}
        \def\xc{0}
        \def\xr{1.5}
        \def\xR{3}

    \coordinate (gtt) at (\xc,2);
    \coordinate (gtl) at (\xL,0);
    \coordinate (gtb) at (\xc,-2);
    \coordinate (gtr) at (\xR,0);

    \coordinate (btc) at (\xc,0);
    \coordinate (btlu) at (\xl,1);
    \coordinate (btld) at (\xl,-1);
    \coordinate (btru) at (\xr,1);
    \coordinate (btrd) at (\xr,-1);

    \coordinate (rtt) at (\xc,1);
    \coordinate (rtb) at (\xc,-1);

    \coordinate (gbt) at (\xc,8);
    \coordinate (gbl) at (\xL,6);
    \coordinate (gbb) at (\xc,4);
    \coordinate (gbr) at (\xR,6);

    \coordinate (bbc) at (\xc,6);
    \coordinate (bblu) at (\xl,7);
    \coordinate (bbld) at (\xl,5);
    \coordinate (bbru) at (\xr,7);
    \coordinate (bbrd) at (\xr,5);

    \coordinate (rbl) at (-1.125,6);
    \coordinate (rbr) at (1.125,6);

    \coordinate (qtl) at (\xl, 0);
    \coordinate (qtr) at (\xr, 0);

    \coordinate (qbt) at (\xc, 7);
    \coordinate (qbb) at (\xc, 5);
    
    
        \draw[thick] (gtl) -- (gtt) -- (gtr) -- (gtb) -- cycle;
        \draw[thick] (gtl) -- (btc) -- (gtr);

        \draw[thick] (gbl) -- (gbt) -- (gbr) -- (gbb) -- cycle;
        \draw[thick] (gbb) -- (bbc) -- (gbt);

        \draw[fill=gray] (gtt) -- (btlu) -- (rtt) -- cycle;
        \draw[fill=gray] (rtt) -- (qtl) -- (btc) -- cycle;
        \draw[fill=gray] (rtt) -- (qtr) -- (gtr) -- (btru) -- cycle;
        \draw[fill=gray] (gtb) -- (btrd) -- (rtb) -- cycle;
        \draw[fill=gray] (rtb) -- (qtr) -- (btc) -- cycle;
        \draw[fill=gray] (rtb) -- (qtl) -- (gtl) -- (btld) -- cycle;

        \draw[fill=gray] (gbt) -- (bblu) -- (rbl) -- (qbt) -- cycle;
        \draw[fill=gray] (rbl) -- (gbl) -- (bbld) -- cycle;
        \draw[fill=gray] (rbl) -- (qbb) -- (bbc) -- cycle;
        \draw[fill=gray] (gbb) -- (bbrd) -- (rbr) -- (qbb) -- cycle;
        \draw[fill=gray] (rbr) -- (gbr) -- (bbru) -- cycle;
        \draw[fill=gray] (rbr) -- (qbt) -- (bbc) -- cycle;
        
        \foreach \p in {gtt, gtb, gtl, gtr, gbt, gbb, gbl, gbr} \node[green] at (\p) {};
    
        \node[below left] at (gbl) {$g_1$};
        \node[below] at (gbb) {$g_2$};
        \node[below right] at (gbr) {$g_3$};
        \node[above] at (gbt) {$g_4$};
        \node[below left] at (gtl) {$g_1$};
        \node[below] at (gtb) {$g_2$};
        \node[below right] at (gtr) {$g_3$};
        \node[above] at (gtt) {$g_4$};
        
        \foreach \p in {btc, btlu, btld, btru, btrd, bbc, bblu, bbld, bbru, bbrd} \node[blue] at (\p) {};
    
         \node[below left] at (bbld) {$b_1$};
         \node[below right] at (bbrd) {$b_2$};
         \node[above right] at (bbru) {$b_3$};
         \node[above left] at (bblu) {$b_4$};
         \node[below right] at (bbc) {$b_6$};
    
        \node[below left] at (btld) {$b_1$};
         \node[below right] at (btrd) {$b_2$};
         \node[above right] at (btru) {$b_3$};
         \node[above left] at (btlu) {$b_4$};
         \node[below left] at (btc) {$b_5$};
    
        \foreach \p in {rtt, rtb, rbl, rbr} \node[red] at (\p) {};
    
          \node[above left] at (rbl) {$r_3$};
         \node[below right] at (rbr) {$r_4$};
         \node[below left] at (rtb) {$r_1$};
         \node[below right] at (rtt) {$r_2$};

        \foreach \p in {qbt, qbb, qtl, qtr} \node[orange] at (\p) {};

        \node[right] at (qbt) {$q_3$};
        \node[left] at (qbb) {$q_4$};
        \node[above] at (qtl) {$q_1$};
        \node[below] at (qtr) {$q_2$};

        \node[boxed] at (\xL, 8) {\textbf{\large$\mathbf{H_0|_R}$}};
         \node[boxed] at (\xL, -2) {\textbf{\large$\mathbf{G_1|_R}$}};
         
    \end{tikzpicture}
        \caption{(left) A picture of two Belyi branched maps $\psi_0|_R$ and $\psi_1|_R$ which differ a 2-2 move in a rectangle. (right) The two maps on the left after performing a splitting b-homotopy. These are $G_1|_R$ and $H_0|_R$.}
        \label{fig:split-homotopy}
    \end{figure}
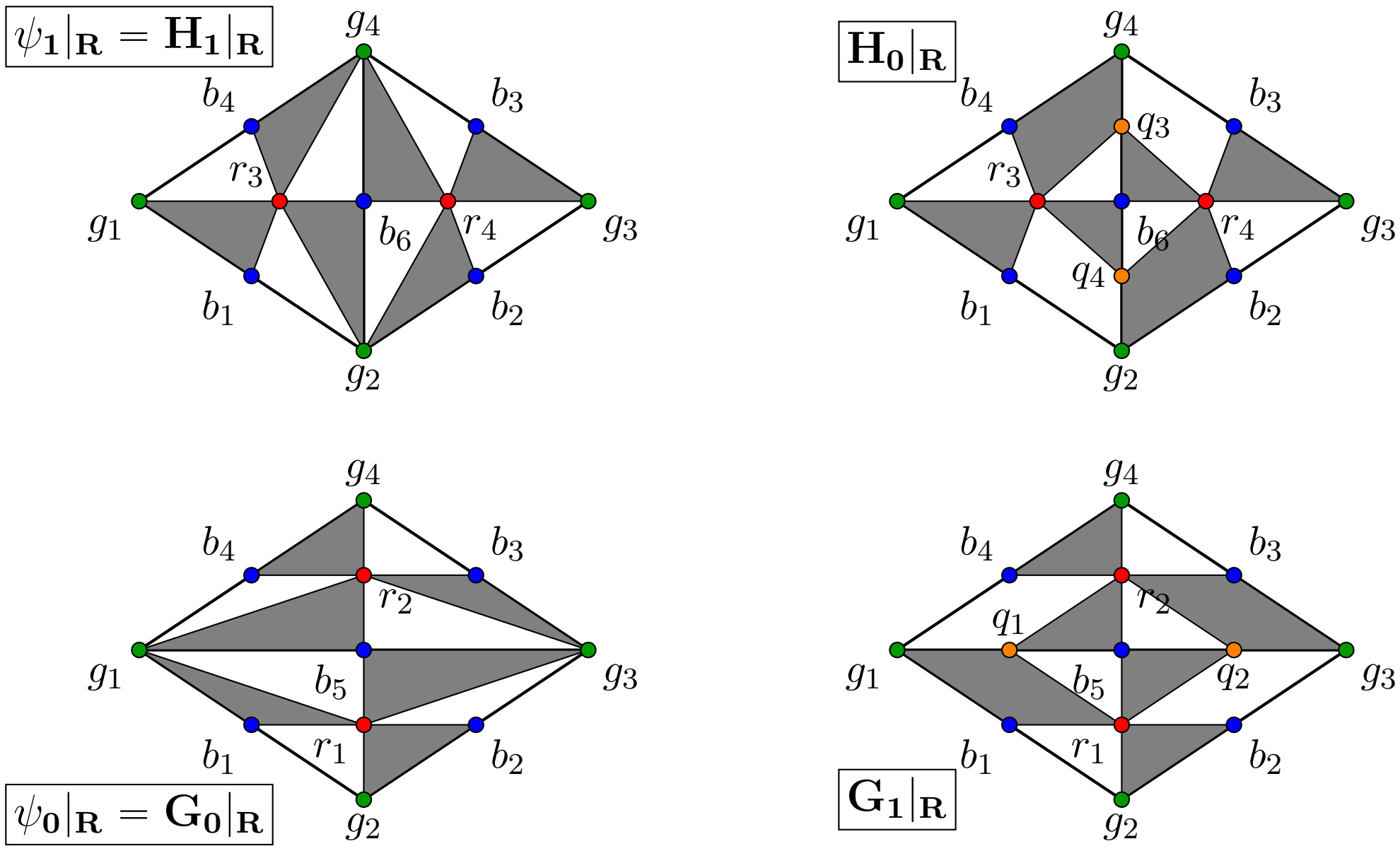

\end{proof}

\begin{figure}
    \centering
    \includegraphics[width=0.4\linewidth]{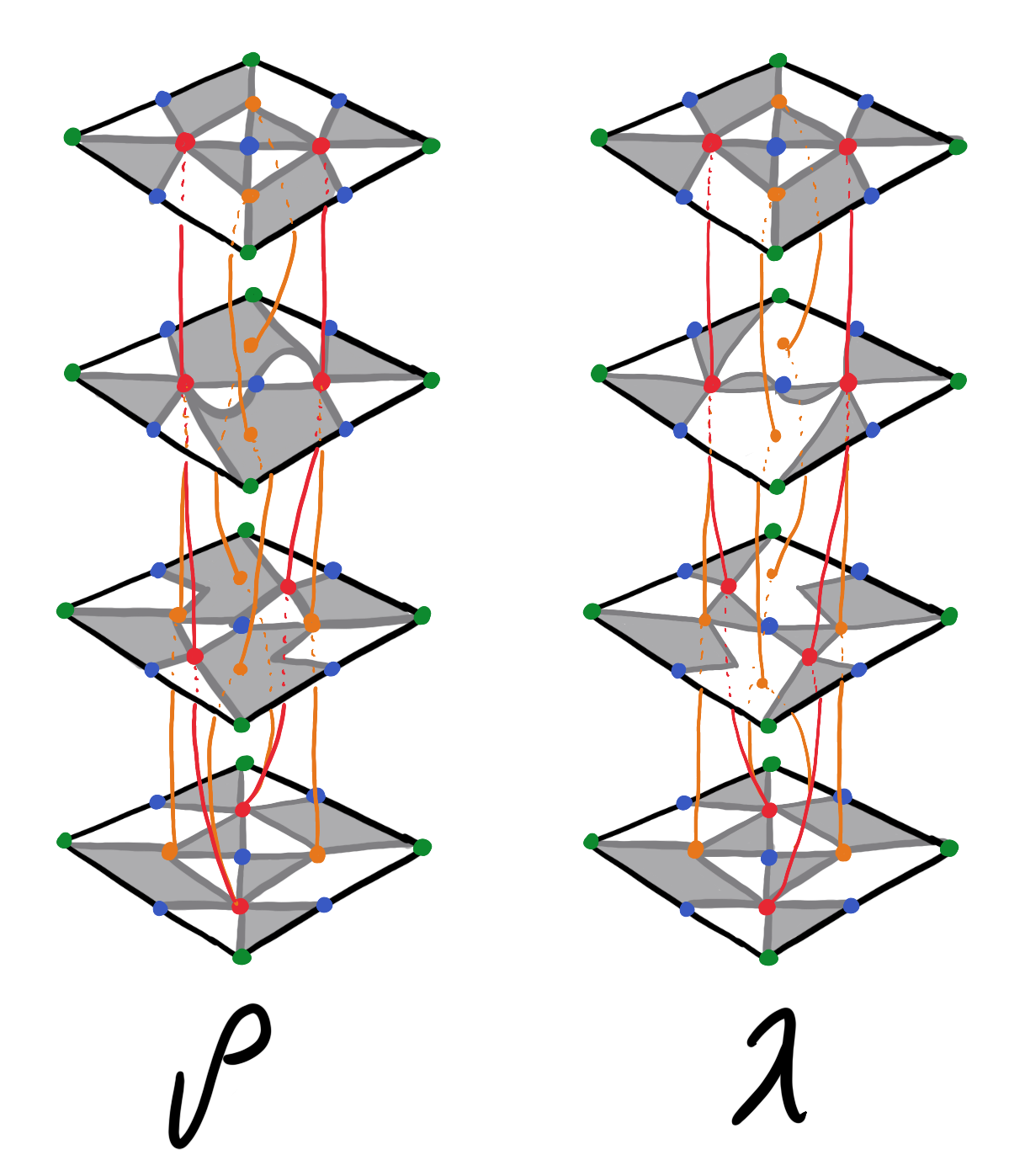}
    \caption{Two options for an explicit homotopy between $\psi_0|_R$ and $\psi_1|_R$ which differ by a 2-2 move. $\rho$ moves the red critical points clockwise from bottom to top and $\lambda$ moves them counterclockwise.}
    \label{fig:rho-lambda}
\end{figure}

\section{Constructing the map}\label{sec:construction-of-psi}

We are now ready to construct the map referenced in Theorem \ref{thm:pA-leafwise-foliation}. In fact, we will start by constructing a branched submersion $\psi : M \to S^2$ depending only the pseudo-Anosov flow and not the foliation. Then we will see that this map is a leafwise branched map for every taut foliation transverse to the flow.

We defined branched submersions in Section \ref{subsec:homotopies-through-branched}. Such a map $\psi$ has a singular set $X(\psi)$. Away from $X(\psi)$, the map $\psi$ is a submersion; around the singular set, $\psi$ is a b-homotopy of branched immersions.

Let $M$ be a compact 3-manifold, possibly with toral boundary, with a transitive pseudo-Anosov flow $\varphi$. Let $\kappa$ be a finite set of closed orbits of $\varphi$ which kill its perfect fits and let $\kappa_S$ be the union of this set with the singular orbits, as in Section \ref{sec:veering-triangulation-for-pA-flow}. Then define $\mathring{M} = M \setminus \kappa_S$ and let $\tau$ be the veering triangulation of $\mathring{M}$ given by the construction in Section \ref{sec:veering}. The 2-skeleton of $\tau$ is a branched surface denoted $\tau^{(2)}$. 

\begin{thm}\label{thm:pA-taut-map}
    For $M$, $\varphi$, and $\tau$ as above, there is a branched submersion $\psi : M \to S^2$ such that $\psi|_{\tau^{(2)}}$ is a branched immersion on every sector and $X(\psi)$ is a union of closed orbits of $\varphi$ containing all the singular orbits.
\end{thm}

\begin{proof}
    We start by constructing the map $\psi$ and then we will see that it satisfies the stated properties. Note that the 2-skeleton $\tau^{(2)}$ is a branched surface with a natural division into triangles by the 2-faces of $\tau$. The ideal vertices lie at drilled orbits of $M$. We then define $\psi^{(2)} : \tau^{(2)} \to S^2\setminus \{p_0\}$ to be the Belyi map associated to this triangulation. The ideal vertices of triangles are sent to a puncture at $p_0 \in S^2$. We will then extend $\psi^{(2)}$ to be defined on all of $M$. Recall that in Section \ref{subsec:resolving-graphs}, we picked out closed cycles of the dual graph $\Gamma$ and the flow graph $\Phi$ which we called $c_1, \dots, c_n$ and $d_1, \dots, d_k$, respectively. For $\Gamma$, this was done by making a choice of resolution at each vertex.

\begin{claim}
There is a branched submersion $\psi' : M \to S^2$ which extends $\psi^{(2)}$ such that $\psi'$ is homotopic to a branched submersion $\psi''$ satisfying
\begin{enumerate}
\item $\psi''|_{\tau^{(2)}}$ is a branched immersion on every sector
\item and the singular set $X(\psi'')$ is 1-manifold with each component homotopic to either some $c_i$ or some $d_i$.
\end{enumerate}
\end{claim}

\noindent \textbf{Step 1: Constructing $\psi'$} \

To construct this extension, within each tetrahedron $\Delta$ of $\tau$ we will insert a branched submersion $\INT(\Delta) \to S^2$ whose singular set is combinatorially coded in the same way as the segments of $c_i$ and $d_i$ inside of $\Delta$. That is, the segments of the singular set will enter and exit $\Delta$ through the same faces or edges of $\Delta$ as some segment of $c_i$ or $d_i$.

Let $R$ be a closed rectangle with vertices labeled $g_1, \dots, g_4$ as in Figure \ref{fig:split-homotopy}. We identify $\INT(\Delta)$ with $\INT(R \times [0,1])$ such that the two bottom faces of $\Delta$ share vertices $g_1, g_3$ and the two top faces of $\Delta$ share vertices $g_2, g_4$. In the proof of Proposition \ref{prop:2-2-move}, we defined two Belyi maps $\psi_i|_R : R \to S^2$ differing by a 2-2 move. Notice that

\[
\psi^{(2)}|_{R \times \{0\}} = \psi_0|_R \hspace{10pt} \text{and} \hspace{10pt} \psi^{(2)}|_{R \times \{1\}} = \psi_1|_R.
\]

From Proposition \ref{prop:2-2-move}, we know these two maps are b-homotopic relative to $\partial R$. Here, we will construct a specific b-homotopy $F : R \times [0,1] \to S^2$ with $F_i = \psi_i|_R$ ($i = 0,1$) depending on the resolution within tetrahedron $\Delta$.

Let $c_1, c_2, d$ be the components of $(\bigcup c_i \cup \bigcup d_i) \cap \Delta$ such that $(c_1 \cup c_2) \subset \bigcup c_i$ and $d \subset \bigcup d_i$. The singular set of $F$ will be a directed graph (directed by the orientation of the flow) with endpoints at the critical points of $\psi_0|_R$ and $\psi_1|_R$. We will define $F$ so that all directed paths in the singular set are homotopic rel endpoints to one of $c_1, c_2,$ or $d$. We start with b-homotopies $G|_{R \times [0,1]}$ and $H|_{R \times [0,1]}$ defined in the proof of Proposition \ref{prop:2-2-move}; the maps $G_1|_R$ and $H_0|_R$ are shown in Figure \ref{fig:split-homotopy}. Recall that $G$ splits critical points $g_1$ and $g_3$ of $\psi_0$ and $H$ splits critical points $g_2$ and $g_4$ of $\psi_1$. Up to isotopy, we can assume that $G_t$ and $H_t$ are constant on $\partial R$. The next step is to fill in with a b-homotopy between $G_1|_R$ and $H_0|_R$ which has a singular set matching the resolution of $\Gamma$ in $\Delta$.

\begin{figure}
    \centering
    \begin{tikzpicture}[scale=0.6,
    line width=1pt,
    every node/.style={font=\large}
]
    
    \coordinate (A) at (0,3);
    \coordinate (B) at (3,4);
    \coordinate (C) at (6,3);
    \coordinate (D) at (3,2);
    
    \draw (A) -- (B) -- (C) -- (D) -- cycle;
    
    \draw (B) -- (D);
    
    \node at (2.25,3.15) {3};
    \node at (3.9,3.15) {4};

    \coordinate (E) at (0,0);
    \coordinate (F) at (3,1);
    \coordinate (G) at (6,0);
    \coordinate (H) at (3,-1);
    
    \draw (E) -- (F) -- (G) -- (H) -- cycle;
    
    \draw (E) -- (G);
    
    \node at (3,0.45) {2};
    \node at (3,-0.45) {1};
    
    \end{tikzpicture}
    
    \caption{Labeling of the 2-faces of $\Delta$. Coorientation is from the bottom to top of the picture.}
    \label{fig:labeling}
\end{figure}
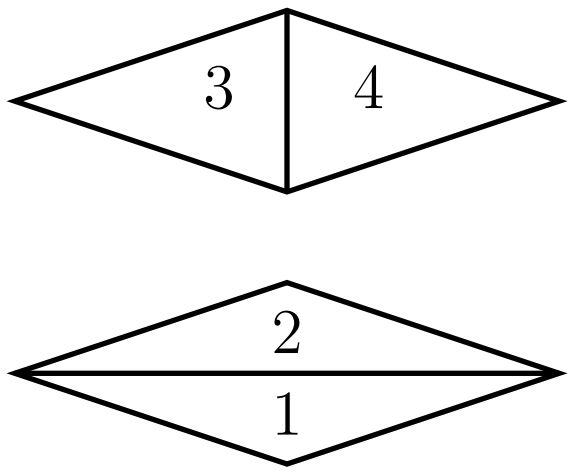

The resolution of $\Gamma$ in $\Delta$ determines a pairing of the bottom faces of $\Delta$ with the top faces. Label the faces according to Figure \ref{fig:labeling}. The way that these faces are paired depends on whether the resolution is branching/anti-branching and the veer of the top edge. We summarize this pairing in the table below. The segments $c_1$ and $c_2$ inside $\Delta$ will intersect the faces of $\Delta$ in these face pairings.

\begin{table}[h]
    \centering
    \begin{tabular}{c|c|c}
        & \multicolumn{2}{c}{veer of top edge} \\ \hline
         Resolution of $\Delta$ & Red & bLue \\ \hline
         branching (B) & $1 \leftrightarrow 3$, $2 \leftrightarrow 4$ & $1 \leftrightarrow 4$, $2 \leftrightarrow 3$ \\ \hline
        antibranching (AB) & $1 \leftrightarrow 4$, $2 \leftrightarrow 3$ & $1 \leftrightarrow 3$, $2 \leftrightarrow 4$    
    \end{tabular}
    \caption{}
    \label{tab:resolution}
\end{table}

\begin{center}
\end{center}

Consider now the b-homotopies $\rho$ and $\lambda$ defined at the end of Section \ref{sec:belyi-maps} and shown in Figure \ref{fig:rho-lambda}. The singular set of these maps pair up the critical points of $G_1|_R$ and $H_0|_R$, labeled in Figure \ref{fig:split-homotopy} by $\{r_1, r_2, q_1, q_2, b_5\}$ and $\{r_3, r_4, q_3, q_4, b_6\}$, respectively. 
\begin{itemize}
    \item $\mathbf{b_i}$ \textbf{endpoints}: In both $\rho$ and $\lambda$, there is a segment of the singular set connecting $b_5$ to $b_6$. This is homotopic rel endpoints to $d$ by construction.
    \item $\mathbf{r_i}$ \textbf{endpoints}:  Note that $\rho$ pairs $r_1 \leftrightarrow r_3$ and $r_2 \leftrightarrow r_4$ while $\lambda$ pairs $r_1 \leftrightarrow r_4$ and $r_2 \leftrightarrow r_3$ with segments of the singular set. Depending on the face pairing determined by Table \ref{tab:resolution}, we will choose either $\rho$ or $\lambda$.
    
    \item $\mathbf{q_i}$ \textbf{endpoints}: Both $\rho$ and $\lambda$ have the same segments of the singular set with the $q_i$'s as endpoints. They pair
    \[q_1 \leftrightarrow r_3, \hspace{10pt} q_2 \leftrightarrow r_4, \hspace{10pt} r_2 \leftrightarrow q_3, \hspace{10pt} r_1 \leftrightarrow q_4.\]
    It is not clear how these segments are encoded by paths in $\Gamma$ since they have endpoints on edges of $\tau^{(2)}$. We then need to perturb $G_1|_R$ and $H_0|_R$ so that $q_1, \dots, q_4$ all lie in the interior of faces of $\tau^{(2)}$.

    To do this, consider a tetrahedron $\Delta'$ glued along a top face of $\Delta$. It will be attached in one of two ways, depending on the veer of the top edge of $\Delta$ as shown in Figure \ref{fig:homotope-into-faces}. Within these two tetrahedra, we look at the segment in the singular set passing through $q_4$ (yellow curve in Figure \ref{fig:homotope-into-faces}). Notice that this segment is homotopic to a curve which intersects no edge of $\tau$ and is then encoded by a path in $\Gamma$ (orange curve in Figure \ref{fig:homotope-into-faces}). From this observation, we perturb the maps $G_1|_R$ and $H_0|_R$ depending on the veer of the middle edge to assign $q_1, \dots, q_4$ to faces of $\tau^{(2)}$. If the middle edge is red, we perform a counterclockwise `twist''; if the middle edge is blue, we perform a clockwise `twist''. These perturbations are shown Figure \ref{fig:do-si-do-redblue}. Abusing notation, we will still call these maps $G_1|_R$ and $H_0|_R$. The assignment to faces is summarized in the following table.

    \begin{center}
        \begin{tabular}{c|c|c}
            &Red & bLue \\ \hline
            top edge &$q_3 \mapsto 3$ & $q_3 \mapsto 4$ \\
            &$q_4 \mapsto 4$ & $q_4 \mapsto 3$ \\ \hline
            bottom edge &$q_1 \mapsto 1$ & $q_1 \mapsto 2$ \\
            &$q_2 \mapsto 2$ & $q_2 \mapsto 1$             
        \end{tabular}
    \end{center}

    To ensure that the segments of the singular set with $q_i$ as endpoints match $c_1$ or $c_2$, we may need to insert a do-si-do$^+$ b-homotopy $\delta^+$ once or twice. Inserting before $\rho/\lambda$ will switch the places of $q_1$ and $q_2$; inserting after $\rho/\lambda$ will switch the places of $q_3$ and $q_4$. In Figure \ref{fig:do-si-do-redblue}, the support of $\delta^+$ is the blue disk.
\end{itemize}
\begin{figure}
\centering
\includegraphics[width=0.4\linewidth]{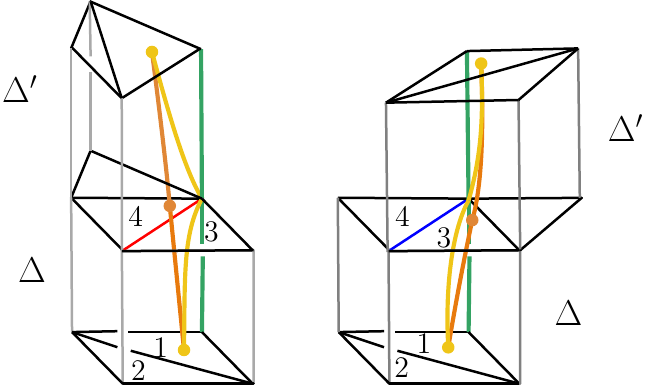}
\caption{The segment of the singular set passing through $q_4$ (yellow segment) is homotopic to one which intersects no edge of $\tau$ (orange segment). This homotopy differs based on the veer of the top edge of $\Delta$.}
\label{fig:homotope-into-faces}
\end{figure}

We summarize the choice of b-homotopy from $G_1|_R$ to $H_0|_R$, for four kinds of tetrahedra depending on the veer of the top edge (red/blue) and the type (toggle/fan). Recall that in the resolution chosen by Proposition \ref{prop:dual-graph-resolution}, fan tetrahedra will always be resolved anti-branching and toggle tetrahedra may be resolved either branching or anti-branching. The b-homotopy $F$ will then be $G|_{R \times [0,1]} \cdot \nu \cdot H|_{R \times [0,1]}$ where $\nu$ is chosen appropriately from the table below.

\begin{table}[h]
    \centering
    \begin{tabular}{c|c|c|c|c}
         & toggle, red & toggle, blue & fan, red & fan, blue \\ \hline
         branching (B) & $\delta^+ \cdot \rho \cdot \delta^+$ & $\delta^+ \cdot \lambda \cdot \delta^+$ & & \\ \hline
         anti-branching (AB) & $\lambda$ & $\rho$ & $\delta^+ \cdot \lambda$ & $\delta^+ \cdot \rho$ 
    \end{tabular}
    \caption{}
    \label{tab:b-homotopy-insert}
\end{table}

\begin{center}
\end{center}

\begin{figure}
\centering
\includegraphics[width=0.4\linewidth]{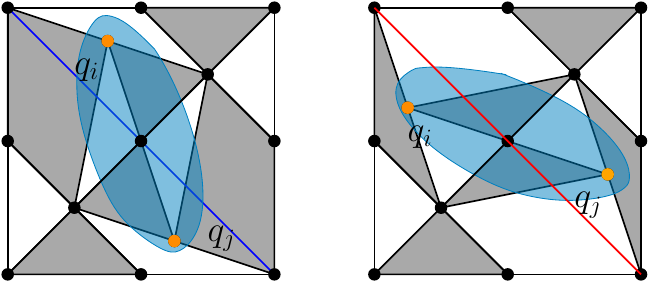}
\caption{The maps $G_1|_R$ and $H_0|_R$ will be perturbed depending on the veer of the middle edge. A do-si-do$^+$ b-homotopy may then need to be inserted. The support of this homotopy is the blue disk.}
\label{fig:do-si-do-redblue}
\end{figure}

We now define $\psi' : M \to S^2$ on all of $M$. On $\tau^{(2)}$, we set $\psi' = \psi^{(2)}$. Then, for a given tetrahedron $\Delta$, choose $F : \INT(\Delta) \to S^2$ according to the instructions above. Since $F$ is a b-homotopy rel $\partial R$, it extends continuously to $\partial \Delta$. On the locus of drilled orbits $\kappa_S$, $\psi'$ is the constant map to $p_0$. \\ \\

 \noindent \textbf{Step 2: Homotope $\psi'$ to $\psi''$} \\
    
    Next we perform a homotopy of $\psi'$ through branched submersions to $\psi'' : M \to S^2$ with singular set a 1-manifold such that each component of $X(\psi'')$ is homotopic to some $c_i$ or $d_i$. We will perform this homotopy locally. Consider two tetrahedra $\Delta$ and $\Delta'$ glued along a face. The singular set $X(\psi')$ has two non 1-manifold pieces which combine and split within $\Delta \cup \Delta'$. Figure \ref{fig:splitting} shows this in the case where the top edge of $\Delta$ is red. Both of these pieces have a neighborhood homeomorphic to $D^2 \times [0,1]$ on which $\psi'$ is modeled by a b-homotopy $\mu : D^2 \times[0,1] \to D^2$ of branched coverings of the disk where $\mu_0$ and $\mu_1$ are branched coverings with two critical points with the same degree set. These neighborhoods are also shown in Figure \ref{fig:splitting}. We then apply Corollary \ref{cor:two-crit-points-b-homotopy} to perform a homotopy of $\mu$ rel $\partial(D^2 \times [0,1])$ through b-homotopies which splits the singular set into a 1-manifold. We will repeat this procedure finitely many times for each pair of tetrahedra in $\tau$ glued along a face. Let $\psi''$ be the resulting map after these homotopies. 

    For a small enough choice of neighborhoods, the components of $X(\psi'')$ will intersect the same sequence of faces as the corresponding segments of $X(\psi')$. Thus, each component will be homotopic to some $c_i$ or $d_i$ by the construction of $\psi'$. Also, this local homotopy ensures that $\tau^{(2)}$ will still be transverse to fibers of $\psi''$ and $X(\psi'')$, so $\psi''|_{\tau^{(2)}}$ is a branched immersion on every sector. \\ \\
    \begin{figure}
    \centering
        \includegraphics[width=0.2\linewidth]{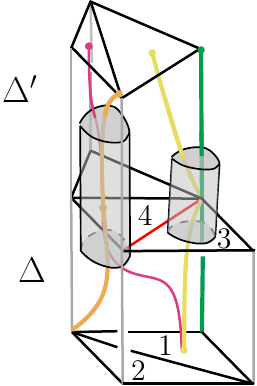}
        \caption{Two tetrahedra $\Delta$ and $\Delta'$ which share a face and the relevant part of $X(\psi')$ which will be split apart. Within the gray cylindrical neighborhoods, we apply a homotopy through b-homotopies.}
        \label{fig:splitting}
    \end{figure}
    \noindent \textbf{Step 3: Homotope $\psi''$ to $\psi$} \\

        We now perform a homotopy of $\psi''$ through branched submersions to $\psi$ so that $X(\psi)$ is exactly a union of closed orbits of $\varphi$. We address each component $\alpha$ of $X(\psi'')$ sequentially.

        Take an annulus $S^1 \times [0,1]$ bounding $\alpha$ and a closed orbit $\gamma$. Let $U = D^2 \times S^1$ be a tubular neighborhood of $\alpha$. Split $U$ into finitely many copies of $D^2 \times [0,1]$. Within each of these, apply Lemma \ref{lem:homotopic-b-homotopies} to homotope $\alpha$ to $S^1 \times \{\varepsilon\}$ rel $\partial D^2 \times [0,1]$. We can do this in a consistent way on the boundary disks $D^2 \times \{0\}$ and $D^2 \times \{1\}$. Then repeat the process with a new tubular neighborhood and build a homotopy through branched submersions which homotopes $\alpha$ to $\gamma$.

        If some other singular set component $\alpha'$ intersects the annulus, the degree of the map within some $D^2 \times [0,1]$ may change. Up to an isotopy, we may assume $\alpha'$ intersects the foliation on $D^2 \times S^1$ transversely. We can then continue the homotopy through this intersection. Note that for a moment, two singular set components may necessarily intersect.

        Since there are finitely many components of $X(\psi'')$, we perform each of these homotopies in sequence to obtain $\psi$. Note that multiple components of $X(\psi'')$ may be homotoped into the same closed orbit. This will only increase the degree of branching around that curve.

        By Landry--Minsky--Taylor \cite{LMT2023-veering}, we can execute these homotopies while keeping the singular set transverse to $\tau^{(2)}$ at all times. This guarantees that $\psi|_{\tau^{(2)}}$ is a branched immersion on every sector. In the end, $\psi$ has $X(\psi)$ exactly a union of closed orbits containing all the singular orbits of $\varphi$.
\end{proof}

\begin{cor}\label{cor:foliation-branched-submersion}
    If $\F$ is a foliation transverse to a pseudo-Anosov flow $\varphi$ and $\psi : M \to S^2$ is the branched submersion constructed in the proof of Theorem \ref{thm:pA-taut-map}, then, up to isotopy, $\psi$ is a leafwise branched map for $\F$.
\end{cor}

\begin{proof}
    Let $\tau$ be the veering triangulation from which $\psi$ was constructed. In ``Veering triangulations and transverse foliations'' \cite{Zung24}, Zung shows\footnote{In \cite{Zung24}, this is shown when $M$ is closed. A proof for the general case when $M$ may have torus boundary will appear in a work in progress by Zung.} that $\F$ splits open into a lamination $\mathcal{L}$ fully carried by $\tau^{(2)}$. By construction, $\tau^{(2)}$ is transverse to the fibers $\psi^{-1}(p)$ and to the singular set $X(\psi)$. Then, up to isotopy, we can assume $\mathcal{L}$ is transverse to these as well. Within each tetrahedron, blow down $\mathcal{L}$ to $\F$ while maintaining transversality. This implies that, up to isotopy, $\F$ is transverse to both these structures and $\psi|_\lambda$ is a branched immersion for every $\lambda \in \F$.
\end{proof}

\section{Lorentzian manifolds and cone fields}\label{sec:taut-cones}
The goal of this section is to use language from Lorentzian causality theory to reinterpret branched submersions, their related flows, and transverse surfaces with the aim to define taut cone fields. We see these as an analogue for taut foliations and an additional low-dimensional structure for a three-manifold. For more information on Lorentzian manifolds and the following definitions, see Minguzzi's review article on Lorentzian causality theory \cite{Minguzzi2019}. The following definitions and propositions are stated in this source.

Let $(M, g)$ be a closed connected $3$-manifold with a Lorentzian metric (i.e. $g$ is a symmetric bilinear form with signature $(-, +, +)$). A vector $v \in T_pM$ is
\begin{itemize}
    \item \textbf{timelike} if $g_p(v, v) < 0$,
    \item \textbf{lightlike} if $g_p(v, v) = 0$ and $v \neq 0$,
    \item \textbf{spacelike} if $g_p(v,v) > 0$ or $v = 0$.
\end{itemize}

We can extend this definition to submanifolds of $M$ as well. A submanifold $N \subset M$ is timelike/lightlike/spacelike if $T_pN$ is timelike/lightlike/spacelike for every $p \in N$. Since $M$ is 3-dimensional, it will have timelike curves and spacelike surfaces. We call a flow on $M$ timelike if the flow lines are all timelike.

A \textbf{causal} vector is either lightlike or timelike. The set of all causal vectors at a point $p \in M$ form a cone $C_p$. The assignment of this cone to each $p \in M$ defines a \textbf{cone field} $\cone$ on $M$. This is then a low-dimensional \emph{topological} structure on $M$ which comes from a choice of Lorentzian metric.

Assume that there is a global \textbf{time-orientation} on $M$. This is a consistent choice of component of $C_p$ to be the \textbf{future direction}. This definition is analogous to a co-orientation on a foliated manifold. Define the \textbf{recurrence set} (called the \textbf{chronology violating set} in \cite{Minguzzi2019}) to be 
\[\rec = \{p \in M \: | \: \text{ there is a closed timelike curve through } p\}.\] 

\begin{defn}
    A Lorentzian manifold $(M, g)$ is \textbf{totally vicious} if $M = \rec$.
\end{defn}

In Proposition 4.20 of \cite{Minguzzi2019}, Minguzzi proves that $(M, g)$ is totally vicious if and only if there is a future-directed timelike curve from any $p \in M$ to any $q \in M$.

\begin{rem}
    In \cite{Sullivan1976}, Sullivan studies cone fields on manifolds without a Lorentzian metric. The future-directed components of our cone fields are examples of those which he studies. He also considers the Poincar\'e recurrence set for a foliation, $\mathcal{P}(\F)$, and calls the manifold \emph{totally recurrent} if $\mathcal{P}(\F)$ is the whole manifold. When there is a spacelike foliation supporting the cone field coming from a Lorentzian metric, then totally recurrent is equivalent to totally vicious.
\end{rem}

\begin{prop}
    If $(M, g)$ is a Lorentzian manifold with a timelike transitive flow $\varphi$, then $(M, g)$ is totally vicious.
\end{prop}

\begin{proof}
    Since $\varphi$ is transitive, it has a dense set of closed orbits which are all timelike. For $p \in M$, find a timelike closed orbit passing arbitrarily close to $p$. Take a parallel copy which passes through $p$ and this will also be timelike by continuity of $g$ and openness of the timelike condition.
\end{proof}

Also, we observe that if a foliation is spacelike for a totally vicious Lorentzian manifold, then the closed timelike curves through every point certify tautness for the foliation.

\begin{prop}
    If $\F$ is a spacelike foliation for a totally vicious Lorentzian manifold $(M, g)$, then $\F$ is taut.
\end{prop}

Both of the results above are in the same spirit as the fact that a foliation transverse to a transitive flow is taut. We begin to see that transitivity of a flow, tautness of a foliation, and totally vicious Lorentzian metrics are all related concepts.

A \textbf{Lorentzian submersion}, as defined by Flaherty in \cite{Flaherty1977}, is a submersion $\Psi : (M, g) \to (S, h)$ where $(M, g)$ is a Lorentzian 3-manifold, $(S, h)$ is a Riemannian 2-manifold, and the fibers $\Psi^{-1}(b)$ for $b \in S$ are timelike. We extend this definition to allow for branching along timelike curves.

\begin{defn}\label{defn:branched-Lorentzian-submersion}
    A \textbf{Lorentzian branched submersion} is a branched submersion $\Psi : (M, g) \to (S, h)$ such that the fibers $\Psi^{-1}(b)$, $b \in S$ and the singular set $X(\Psi)$ are timelike curves.
\end{defn}

Immediately, we see that if $(M,g)$ admits a Lorentzian branched submersion $\Psi$, then any spacelike surface $\Sigma$ will be transverse to both the fibers and the singular set of $\Psi$. Thus, $\Psi|_\Sigma$ is a branched immersion. This means that $\Psi$ is a leafwise branched covering for every spacelike foliation. Thus, every spacelike foliation is taut. 

\subsection{Taut cone fields}
The goal of this section is to make a definition for taut cone fields by proving the following equivalence of totally vicious Lorentzian manifolds and those admitting a Lorentzian branched submersion.

\begin{prop}\label{prop:totally-vicious-branched-submersion-equivalence}
    A Lorentzian 3-manifold $(M,g)$ admits a Lorentzian branched submersion to $S^2$ if and only if $(M,g)$ is totally vicious.
\end{prop}

\begin{proof}
(Lorentzian branched submersion $\Rightarrow$ totally vicious) Suppose we have a Lorentzian branched submersion $\Psi: M \to S^2$. Let $x \in M$ and $b = \Psi(x)$. If $b \notin \Psi(X(\Psi))$, then $\Psi^{-1}(b)$ is a closed timelike 1-manifold since $\Psi$ is a Lorentzian submersion outside of $X(\Psi)$. We conclude that $\Psi^{-1}(b)$ is a union of timelike circles, so there is a closed timelike curve through $x$. If $b \in \Psi(X(\Psi))$, then $\Psi^{-1}(b)$ may be a wedge of circles, but it will still contain a closed timelike curve through $x$. Thus, $(M, g)$ is totally vicious.
\end{proof}

For the backward direction, the proof will follow Section 3.1 of \cite{Calegari2021}. First, we put a triangulation on $M$ by tetrahedra with timelike edges and then we construct the Lorentzian branched submersion on each skeleton of the triangulation. To aid in this second step, we give the following definition and lemmas.

\begin{figure}
    \centering
    \includegraphics[width=0.5\linewidth]{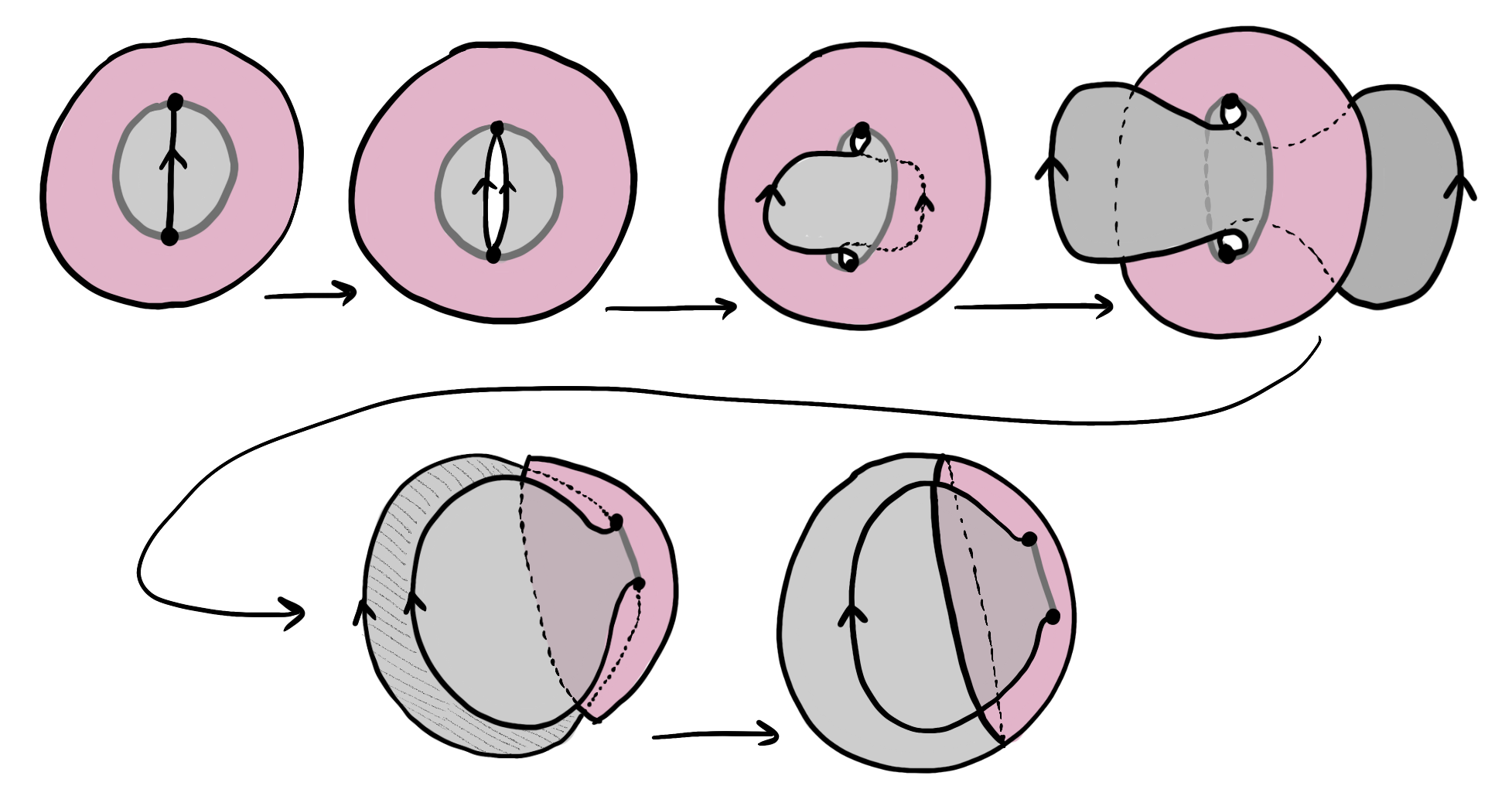}
    \caption{Let $f : D^2 \to S^2$ be an embedding of the disk. Here we show the map $\st(f)$. Stabilization can be performed on any branched immersion $f : S \to S^2$ within a subdisk mapped via a homeomorphism.}
    \label{fig:stab}
\end{figure}

\begin{defn}\label{defn:stabilization}
    Given a branched immersion of a surface $f : S \to S^2$, the \emph{stabilization of $f$}, denoted $\st(f)$, is a branched immersion, unique up to b-homotopy, which differs from $f$ only in a small subdisk $D$. The new map $\st(f)$ wraps $D$ around $S^2$ one extra time, has degree $\deg(f) + 1$ and has two more critical points. Figure \ref{fig:stab} shows $f$ and $\st(f)$ within $D$.
\end{defn}

\begin{lem}\label{lem:bounding-branched-disk}
    Every closed immersed curve in $S^2$ bounds a branched immersed disk.
\end{lem}

\begin{proof}
    Whitney showed that two immersed closed curves in the plane, $\gamma$ and $\eta$, are homotopic through immersions if and only if they have the same winding number, $w(\gamma) = w(\eta)$ \cite{Whitney1937}. Thus, every closed immersed curve in $\R^2$ is homotopic through immersions to one of the curves in Figure \ref{fig:whitney-curves}.

    \begin{figure}[H]
        \centering
        \includegraphics[width=0.5\linewidth]{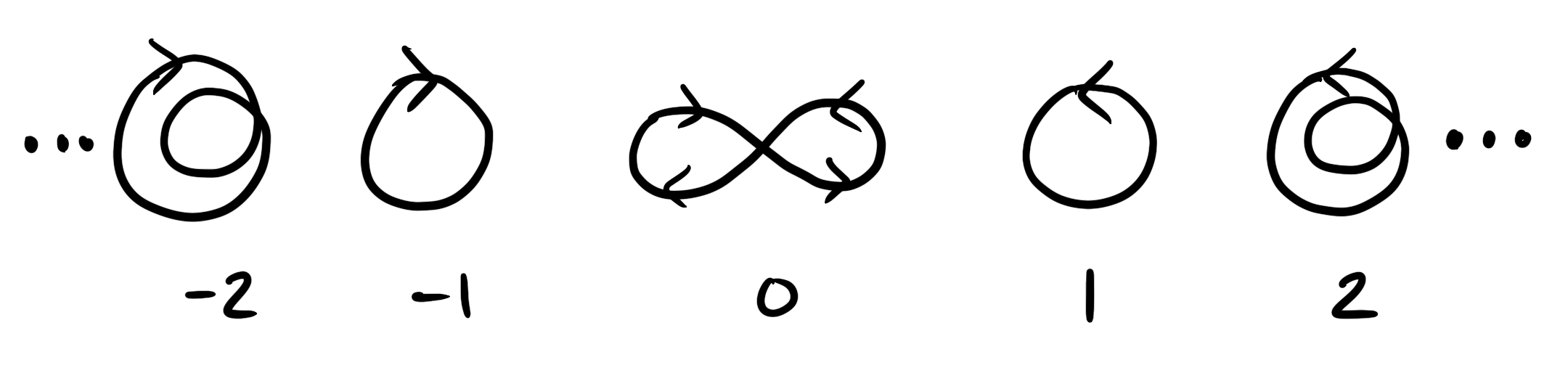}
        \caption{Every immersed closed curve in the plane is homotopic through immersions to one of these, determined by its winding number (labels below).}
        \label{fig:whitney-curves}
    \end{figure}

    After compactifying $\R^2$ to make $S^2$, we note that all of the curves in Figure \ref{fig:whitney-curves} are homotopic through immersions to either the curve with winding number $1$ (called $\gamma_1$) or winding number 2 (called $\gamma_0$). This is  determined by the parity of the winding number. The homotopy is accomplished by bringing strands around the back of the sphere.
    
    Define a \emph{normal immersion} $\gamma : S^1 \to S^2$ to be an immersion where all self-intersections are transverse double points. We make the following observation:

    \begin{observation}
        Let $C_0$ and $C_1$ be normally immersed closed curves that are homotopic through normal immersions. If $C_0$ bounds a branched immersed disk, then the homotopy between $C_0$ and $C_1$ can be extended to a b-homotopy of branched immersed disks, and $C_1$ also bounds a branched immersed disk.
    \end{observation}

    We now consider moments where a 1-parameter family passes through a non-normal immersion. There are two situations to consider: triple points and tangencies. For a triple point, consider a local model and notice that any way the pieces of the curve bound sheets of the surface, the homotopy through immersions can be locally extended to a b-homotopy of a bounding disk around the triple point.

    For a moment of tangency, consider all the possibilities for how sheets of the disk attach to the curve. In every case except one, we can extend an homotopy through immersions of the boundary to a b-homotopy of an attached disk. The \emph{non-extendable tangency} occurs when the boundary performs a Reidemeister II move and the disk is attached as in Figure \ref{fig:tangency}. However, if we stabilize the branched disk immersion, we can extend the homotopy. See Figure \ref{fig:tangency}.

    \begin{figure}
        \centering
        \includegraphics[width=0.38\linewidth]{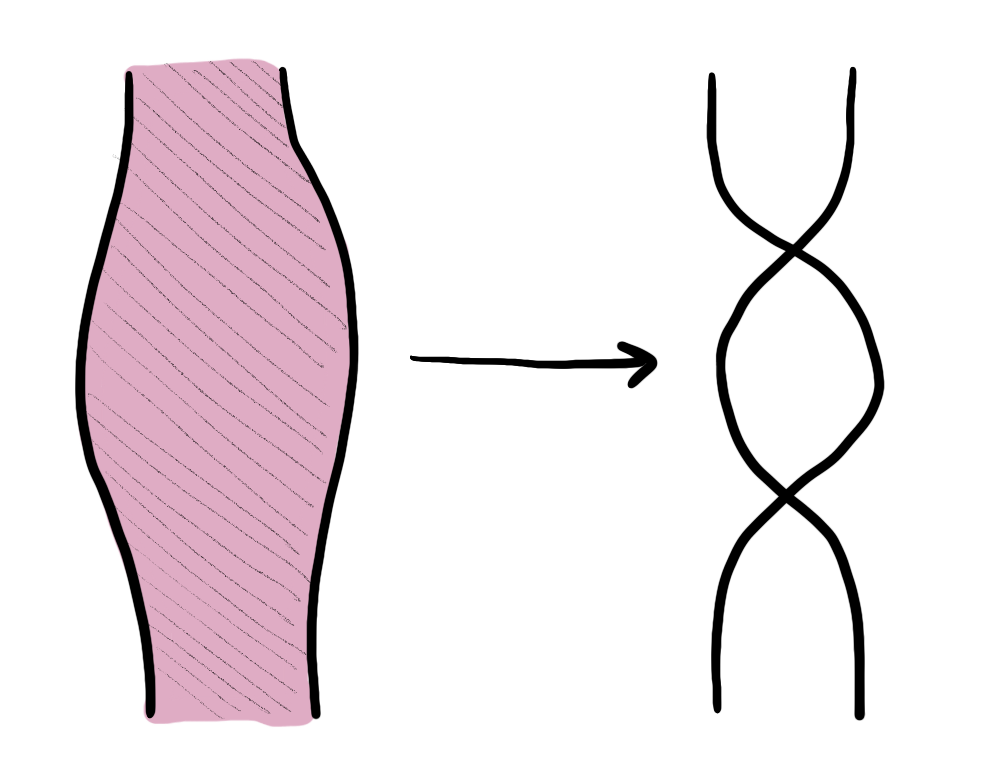}
        \hspace{20pt}\includegraphics[width=0.45\linewidth]{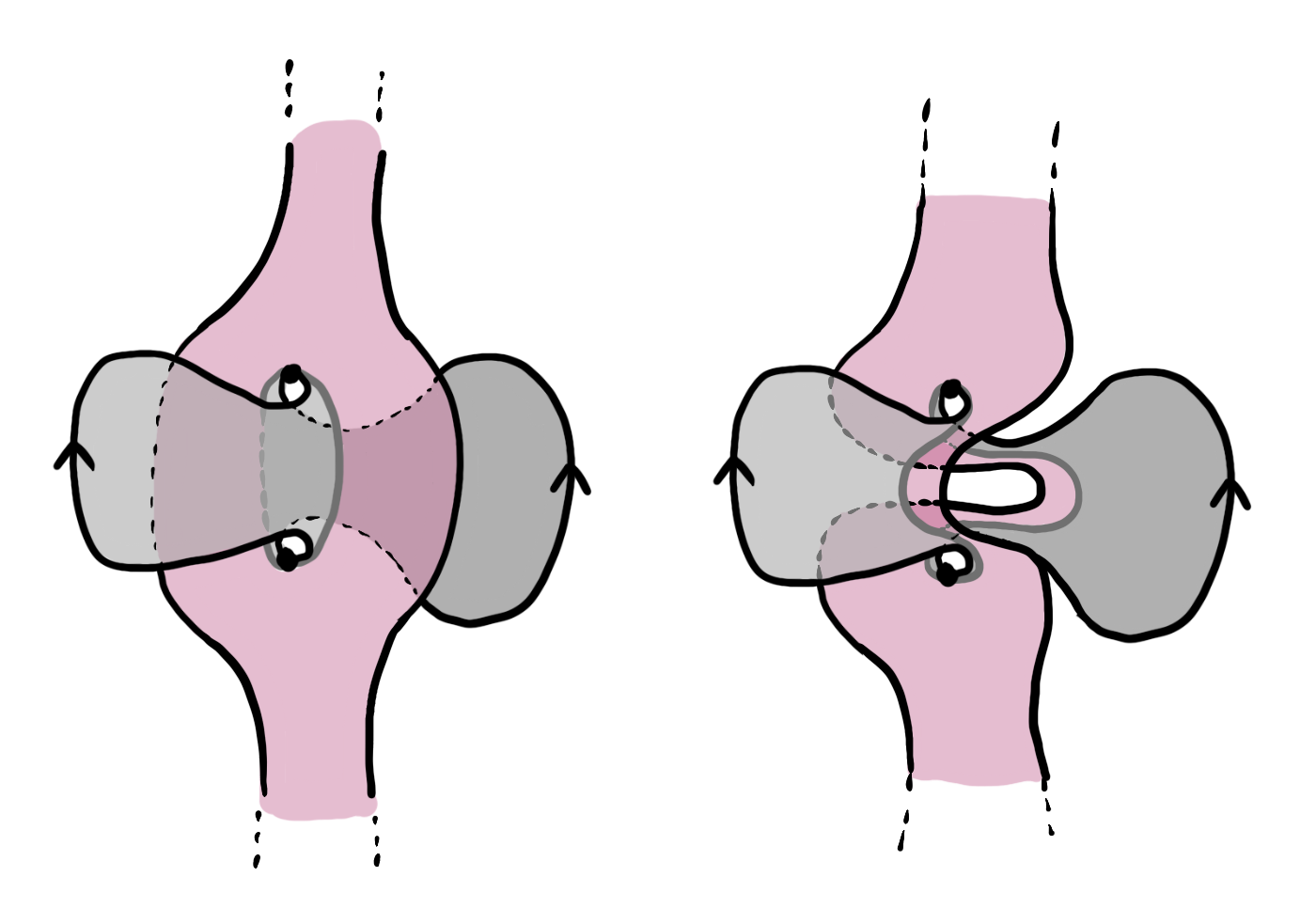}
        \hspace{20pt}
        \caption{(Left) The only situation in which a homotopy through immersions of the boundary does not extend to a b-homotopy of the disk is when the boundary performs a Reidemeister II move and the disk is attached as shown here. (Right) After stabilizing, the Reidemeister II move of the boundary can be extended to a b-homotopy of branched immersed disks.}
        \label{fig:tangency}
    \end{figure}
    
    Now, the final step of the proof is to notice that the two curves $\gamma_1, \gamma_0$ in Figure \ref{fig:gamma-bounding} bound a branched immersed disk. Then, for any closed immersed curve $\gamma : S^1 \to S^2$, let $\gamma_t$ be a homotopy through immersions from $\gamma_i$ ($i \in \{0,1\}$) to $\gamma$ and let $D$ be the branched immersed disk with $\partial D  = \gamma_i$. Since $\gamma_t$ is through smooth maps, there are only finitely many moments of non-extendable tangencies. We perform a stabilization of $D$ for each of the $n$ non-extendable tangencies and then $\st^n(D)$ can be extended to a b-homotopy of branched immersed disks. This gives a branched immersed disk bounding $\gamma$.
    \begin{figure}
        \centering
        \includegraphics[width=0.25\linewidth]{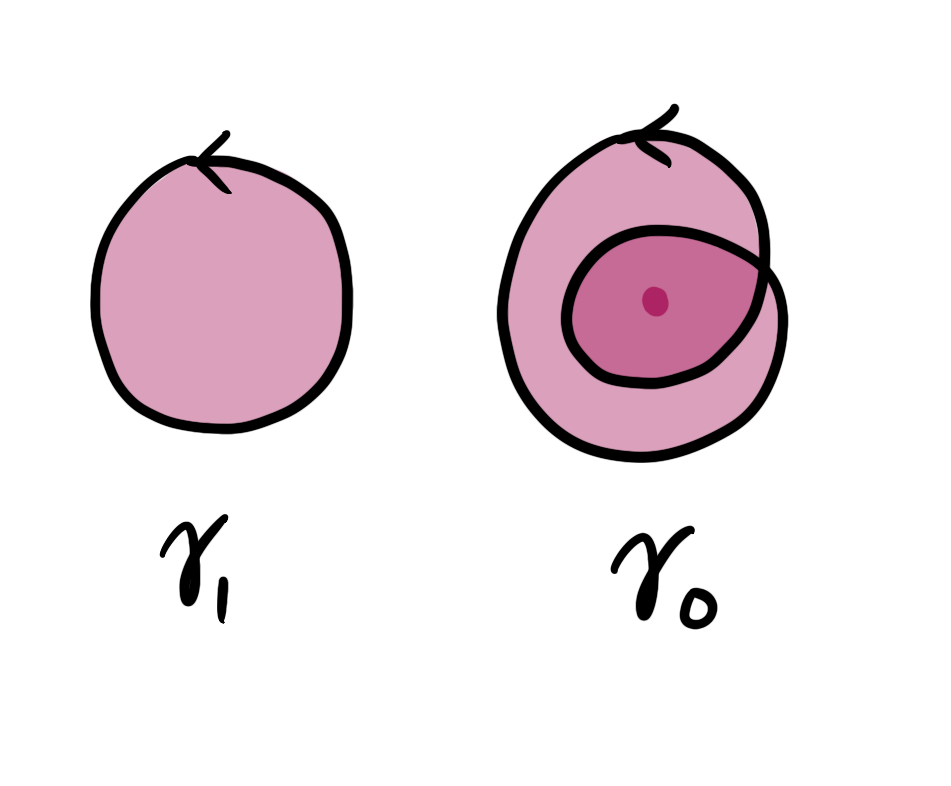}
        \caption{$\gamma_1$ and $\gamma_0$ both bound a branched immersed disk.}
        \label{fig:gamma-bounding}
    \end{figure}
\end{proof}

Lemma \ref{lem:boundary-conditions} below makes use of the same argument as the proof of Lemma \ref{lem:bounding-branched-disk} but applies it to a 1-parameter family of closed curves.

\begin{lem}\label{lem:boundary-conditions}
    Let $\gamma_t$ be a 1-parameter family of closed immersed curves in $S^2$, and suppose that branched immersion $f : D^2 \to S^2$ extends $\gamma_0$ so $f|_{\partial D^2} = \gamma_0$. Then there is an $n$ and an extension of $\gamma_t$ to a 1-parameter family of branched immersions $f_t : D^2 \to S^2$ such that $f_0 = \st^n(f)$ up to b-homotopy.
\end{lem}

\begin{lem}\label{lem:extension-uniqueness}
    Let $\gamma : S^1 \to S^2$ be an immersed closed curve with two extensions to a branched immersion of the disk $f_1, f_2 : D^2 \to S^2$, $\partial f_i = \gamma$ such that $f_1$ and $f_2$ have the same degree over each connected component of $S^2 \setminus \gamma$. Then there is some $n$ such that $\st^n(f_1)$ is b-homotopic to $\st^n(f_2)$ rel $\gamma$.
\end{lem}

The proof of Lemma \ref{lem:extension-uniqueness} follows from standard arguments of Eliashberg--Mishachev \cite{Eliashberg2011Topology}. We defer the details of the proof to a separate note \cite{Herr}.

\begin{proof}
(totally vicious $\Rightarrow$ Lorentzian branched submersion) Given that $(M, g)$ is a totally vicious Lorentzian manifold, we construct a Lorentzian branched submersion on $M$.

\vspace{10pt}
\noindent \textbf{Step 1: Triangulate $M$}

    To start, we put a Riemannian metric $h$ on $(M, g)$ so that the cones $C_x$ appear very flat. First, choose a smooth timelike future-pointing vector field $w_x$ and a smooth spacelike plane field $P_x$ on $M$. We set $h_x(w_x, v) = 0$ for every $x \in M$ and $v \in P_x$. Then choose some small $\delta > 0$ and set $h_x(w_x, w_x) = \delta$ for all $x$. As we take $\delta \to 0$, the cone of lightlike vectors (those with $g(v, v) = 0)$ flattens onto the spacelike plane $P_x$. Indeed, take a lightlike vector $v_0 \in T_xM$ with $v_0 = aw_x + bv_1$ for $v_1 \in P_x$. Then the inner product of the normalized vectors $\frac{w_x}{||w_x||}$ and $\frac{v_0}{||v_0||}$ is given by
    \[\frac{h_x(v_0, w_x)}{||w_x|| \: ||v_0||} = \frac{a\sqrt{\delta}}{\sqrt{a^2\delta + b^2}}.\]
    As $\delta \to 0$, this inner product approaches $0$ and $v_0$ becomes approximately orthogonal to $w_x$. 

    Given this, for any small angle $\theta > 0$, we can choose $\delta$ so that the angle between the light cone and $P_x$ is at most $\theta$. For this chosen $\delta$, if $\angle(v, P_x) > \theta$, then $v$ is timelike. We will always take the angle between a vector and a plane or between two planes to be the acute angle.

    Now we look at sufficiently small charts on $M$ so that the plane field $P_x$ is approximately integrable. That is, we choose chart $U$ of diameter $\varepsilon$ so that there is an integrable plane field $\xi$ on $U$ with $\angle (\xi_x, P_x) < \theta$ for all $x$. Cover $M$ in finitely many such charts, which we can do by compactness of $M$. We then choose a triangulation of $M$ by tetrahedra, each with diameter at most $\varepsilon$. After maybe adding finitely many new charts, we may assume each tetrahedron is contained in some local chart $U$.

    Let $\Delta$ be a tetrahedron in local chart $U$ with integrable plane field $\xi$. If $\theta$ was chosen small enough, we may now perform a slight perturbation of the vertices of $\Delta$ to guarantee that all edges with these vertices as endpoints intersect $\xi$ transversely with angle at least $2\theta$. This implies that all edges of the triangulation are timelike for the Lorentzian metric. Indeed, let $v_x$ be the tangent vector to an edge at $x \in M$. Then we have
    \[\angle(v_x, P_x) \geq \angle(v_x, \xi_x) - \angle(P_x, \xi_x) > \theta.\]
    See Figure \ref{fig:timelike-vector}. This completes the construction of a triangulation with timelike edges.

    \begin{figure}
        \centering
        \includegraphics[width=0.25\linewidth]{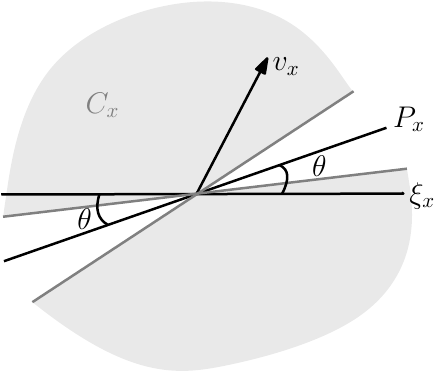}
        \caption{If a vector $v_x$ has angle at least $2\theta$ with $\xi_x$, then it has angle at least $\theta$ with $P_x$.}
        \label{fig:timelike-vector}
    \end{figure}

\vspace{10pt}
    
\noindent\textbf{Step 2: build the branched submersion}

    Let $\tau$ be the triangulation. We now build a Lorentzian branched submersion $\Psi : M \to S^2$. We start by defining this map in a neighborhood of the 2-skeleton of $\tau$. First, map vertices of $\tau$ to $S^2$ in any chosen way. Between any two points on $S^2$, there is a parameterized immersed path, so extend the map to the 1-skeleton $\tau^{(1)}$. Then extend to a neighborhood of $\tau^{(1)}$ by finding a continuous family of embedded disks centered around each point on the parameterized path. 
    
    To continue extending $\Psi$ to the other skeletons, we define the general extension problem. Let $I = [0,1]$ be the unit interval. Each $i$-simplex is homeomorphic to $D^{i-1} \times I$. Suppose we have a map $\Psi : \partial(D^{i-1} \times I ) \to S^2$ such that $\Psi|_{D^{i-1} \times \{0\}}$ and $\Psi|_{D^{i-1} \times \{1\}}$ are immersions and $\Psi|_{\partial D^{i-1} \times \{t\}}$ is a 1-parameter family of immersions. Can we extend $\Psi$ to a 1-parameter family of immersions of $(D^{i-1} \times \{t\}) \to S^2$? 
    
    When $i = 2$, the answer is yes. This follows because on $S^2$ there is always a 1-parameter family of immersed paths interpolating between any two immersed paths with specified boundary values. We do this extension on all 2-cells of $\tau$. When parameterizing a 2-cell $\sigma$ as $D^1 \times I$, do this in such a way that $D^1 \times \{t\}$ are spacelike curves. One way is to foliate a neighborhood of $\sigma$ by spacelike surfaces and intersect $\sigma$ with the foliation. Then we can extend the map $\Psi$ to a neighborhood of $\sigma$ by thickening $D^1 \times \{t\}$ along the leaves of the foliation and mapping them onto immersed band neighborhoods of the image curves.
    
    Now extend $\Psi$ to the interior of tetrahedra. When $i = 3$, the extension problem above has no solution in general. This is where we use the assumption that the cone field is totally vicious; we increase the degree along timelike closed curves. Let $\Delta$ be a tetrahedron with past-most vertex $v_B$ and future-most vertex $v_T$. Let $\alpha$ be a timelike curve from $v_B$ to $v_T$ inside $\Delta$ and $\beta$ be a timelike curve from $v_T$ to $v_B$ outside $\Delta$. Both $\alpha$ and $\beta$ exist because the cone field is totally vicious.

    Then we isotope $\beta$ into $N(\tau^{(2)})$ while keeping it timelike. This can be done within each tetrahedron that $\beta$ passes through along a spacelike foliation. We still call the isotoped curve $\beta$. Note that $\beta$ has a thin tubular neighborhood foliated by spacelike disks, and $\Psi$ is defined in neighborhood of $\beta$. In a neighborhood of $\alpha$, we have the extension problem for $i = 3$. Let $\Delta \cong D^2 \times I$ such that $D^2 \times \{t\}$ are all spacelike surfaces and $D^2 \times \{0\}$ is a disk near $v_B$ and $D^2 \times \{1\}$ is a disk near $v_T$. 
    
    We apply Lemmas \ref{lem:boundary-conditions} and \ref{lem:extension-uniqueness} to extend $\Psi$ over the interior of $\Delta$ up to stabilizing the maps $\Psi|_{D^2 \times \{0\}}$ and $\Psi|_{D^2 \times \{1\}}$ $n$ times. Then, for each disk $D_t$ in the foliated neighborhood of $\beta$, we stabilize $\Psi|_{D_t}$ $n$ times. We repeat this process for each tetrahedron of $\tau$ to extend $\Psi$ over all of $M$.
\end{proof}

From Proposition \ref{prop:totally-vicious-branched-submersion-equivalence}, we are motivated to make the following definition. For a general cone field $\cone$ on $M$, possibly not associated with a Lorentzian metric, we define a timelike curve $\gamma$ to have $T_p\gamma \subset \INT(C_p)$ for each $p \in \gamma$. 

\begin{defn}
    A cone field $\cone$ on $M$ is \textbf{taut} if there is a closed timelike curve through every point. If $\cone$ comes from a Lorentzian metric $g$ on $M$, then $\cone$ is taut if $(M, g)$ is totally vicious.
\end{defn}

For a general cone field, we can also define a Lorentzian branched submersion in the same way as Definition \ref{defn:branched-Lorentzian-submersion}.

\begin{rem}
    There is an immediate example of a non-taut cone field. Take a foliation $\F$ which is not taut (for example, a Reeb foliation) and then choose a cone field $\cone$ for which $\F$ is spacelike. There can be no leafwise branched covering to $S^2$ for $\F$ since it is not taut. But any Lorentzian branched submersion for $\cone$ would be a leafwise branched covering for $\F$. So $\cone$ cannot be taut.
\end{rem}

 Now we will use this framework to rephrase Theorem \ref{thm:pA-taut-map}.

\begin{thm}
     If $\varphi$ is a transitive pseudo-Anosov flow on compact 3-manifold $M$, then there is a taut cone field $\cone$ on $M$ for which $\varphi$ is timelike and there is a Lorentzian branched submersion $\Psi : M \to S^2$ with $X(\Psi)$ a union of closed orbits of $\varphi$, containing all the singular orbits. Any foliation transverse to $\varphi$ can be isotoped to be spacelike with respect to this cone field.
\end{thm}

In the proof of Theorem \ref{thm:pA-taut-map}, we constructed the desired branched submersion. Then we can choose the cone field so that $\varphi$, $X(\Psi)$, and the fibers of $\Psi$ are all timelike, and the branched surface $\tau^{(2)}$ is spacelike.

The point of introducing this structure is to bundle together the three one dimensional structures--- flow lines, fibers of $\Psi$, and $X(\Psi)$--- to which a surface can be transverse. By insisting that these are all timelike for some cone field, we ensure that any spacelike surface $\Sigma$ is transverse to them all and that $\Psi|_\Sigma$ is a branched immersion.

\section{Example: the figure eight knot complement}\label{sec:examples}

We will now apply the construction in the proof of Theorem \ref{thm:pA-taut-map} to produce a branched submersion on the figure eight knot complement catered to the suspension flow of the fibration.

Let $K$ be the figure eight knot ($4_1$ in Rolfsen notation) and let $M = S^3 \setminus K$ be its complement. It is well-known that $M$ fibers over $S^1$ with a punctured torus fiber. Parameterize the torus $T$ by $(\R^2 / \Z^2) \setminus \{(0,0)\}$ and then the monodromy $f$ of the fibration is given by the following matrix, acting by linear transformation on $\R^2 / \Z^2$.
\[\begin{pmatrix}
    2 & 1 \\ 1 & 1
\end{pmatrix} = \begin{pmatrix}
    1 & 1 \\ 0 & 1
\end{pmatrix}\begin{pmatrix}
    1 & 0 \\ 1 & 1
\end{pmatrix}.\]

The foliation $\F$ will be this fibration and the pseudo-Anosov flow will be the corresponding suspension flow. We can reconstruct the veering triangulation of $M$ consisting of two tetrahedra in the following way. 

\begin{figure}
    \centering
    \includegraphics[width=0.5\linewidth]{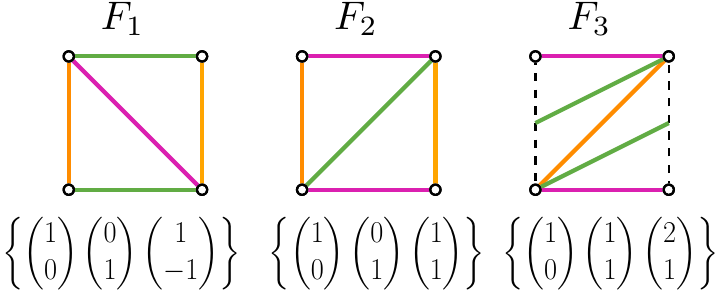}
    \caption{Three triangulations of a punctured torus and the corresponding vectors for the slopes of the edges.}
    \label{fig:triangulations-punctured-torus}
\end{figure}

Consider the three triangulations of $T$ shown in Figure \ref{fig:triangulations-punctured-torus}. Observe that applying the matrix $\big(\begin{smallmatrix}
    1 & 0 \\
    1 & 1
\end{smallmatrix}\big)$ to $F_1$ returns $F_2$ and applying $\big(\begin{smallmatrix}
    1& 1 \\ 0 & 1
\end{smallmatrix}\big)$ to $F_2$ returns $F_3$. So the triangulations $F_1$ and $F_3$ differ by the monodromy map $f$. 

Now consider $T \times [0,1]$ and note that $M$ is homeomorphic to $\left(T \times [0,1]\right) / (x, 1) \sim (f(x), 0)$. Triangulate $T \times \{1\}$ by $F_1$ and $T \times \{0\}$ by $F_3$. Under the identification in $M$, the orange, green, and pink edges in $F_1$ on $T \times \{1\}$ are identified with their corresponding color in $F_3$ on $T \times \{0\}$. We will now (re)color the edges of $F_1, F_2, F_3$ to identify them. We will follow the following two rules. 
\begin{enumerate}
    \item Between $F_i$ and $F_{i+1}$ ($i = 1, 2$), there are two edges the same and one different. Identify the ones which are the same.
    \item Identify $e$ in $F_1$ with $f(e)$ in $F_3$.  
\end{enumerate}

\begin{figure}
    \centering
    \includegraphics[width=0.5\linewidth]{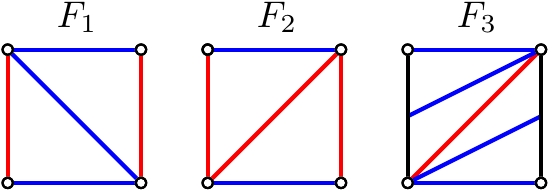}
    \caption{Color the edges of the triangulations $F_1, F_2, F_3$ according to two rules and obtain two equivalence classes of edges.}
    \label{fig:edge-coloring-identifications}
\end{figure}

\begin{figure}
    \centering
    \includegraphics[width=0.42\linewidth]{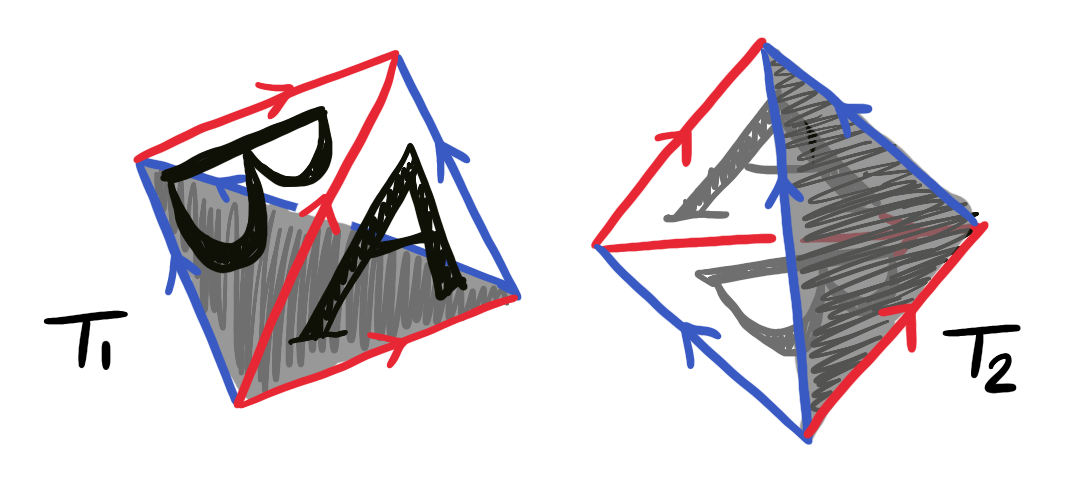}
    \includegraphics[width=0.42\linewidth]{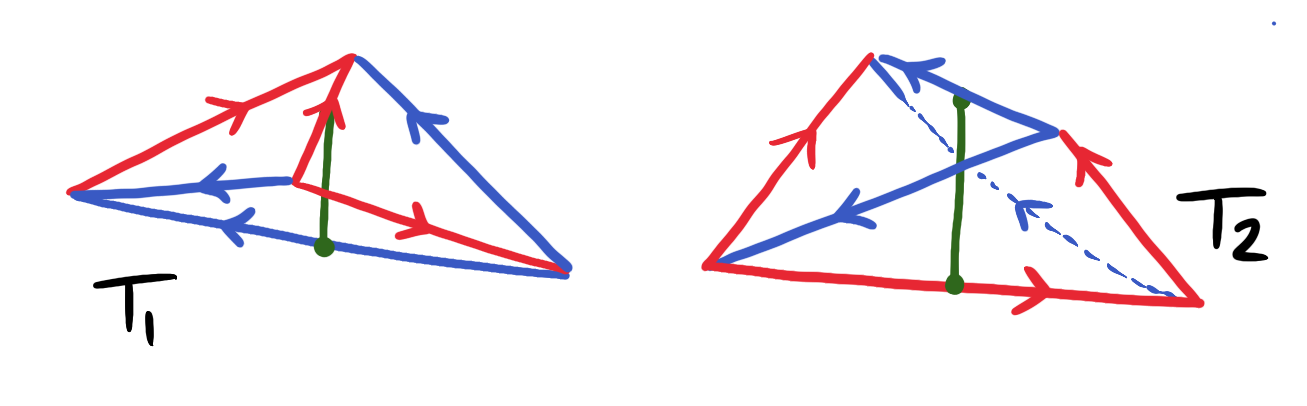}
    \caption{(left) The veering triangulation for the figure eight knot complement. $T_1$ is on the left and $T_2$ is on the right. (right) The directed flow cycle is shown in green.}
    \label{fig:triangulation-figure8}
\end{figure}

This results in two equivalence classes of edges, shown with red and blue in Figure \ref{fig:edge-coloring-identifications}. Now consider two ideal tetrahedra $T_1$ and $T_2$ pictured in Figure \ref{fig:triangulation-figure8}. The 2-faces of these tetrahedra are labeled $A$, $B$, $\bullet$ (black), and $\circ$ (white) to indicate how they are glued. We identify the two bottom faces of $T_1$ with $T \times \{0\}$ along the triangulation $F_3$. Then we glue the bottom faces of $T_2$ to the top faces of $T_1$ according to the identifications indicated in Figure \ref{fig:triangulation-figure8}. Then the two top faces of $T_2$ are identified with $T \times \{1\}$ along triangulation $F_1$. This decomposes $M$ as the gluing of two ideal tetrahedra. This is the veering triangulation of $M$.

We apply the procedure outlined in Propositions \ref{prop:flow-graph-resolution} and \ref{prop:dual-graph-resolution} to pick out closed cycles $c_i$ and $d_i$. Starting with the flow graph, let $d$ be the directed cycle composed of two $bot \to top$ edges, one in each of $T_1$ and $T_2$. This cycle is shown in green in Figure \ref{fig:triangulation-figure8}. We know that $d$ is homotopic to an orbit of the suspension flow; consider the following period 3 orbit in $T$ under the monodromy $f$.

\[
\begin{pmatrix}
    \frac{1}{2} \\[1ex] \frac{1}{2}
\end{pmatrix} \mapsto \begin{pmatrix}
    \frac{1}{2} \\[1ex] 0 
\end{pmatrix} \mapsto \begin{pmatrix}
    0 \\[1ex] \frac{1}{2}
\end{pmatrix} \mapsto \begin{pmatrix}
    \frac{1}{2} \\[1ex] \frac{1}{2}
\end{pmatrix}\]

All of the points in this orbit lie at the centers of edges in the triangulation $F_1$. The suspension of this discrete orbit is a closed orbit of the suspension flow which is combinatorially coded by $d$. Call this orbit $\delta$.

\begin{figure}
    \centering
    \includegraphics[width=0.2\linewidth]{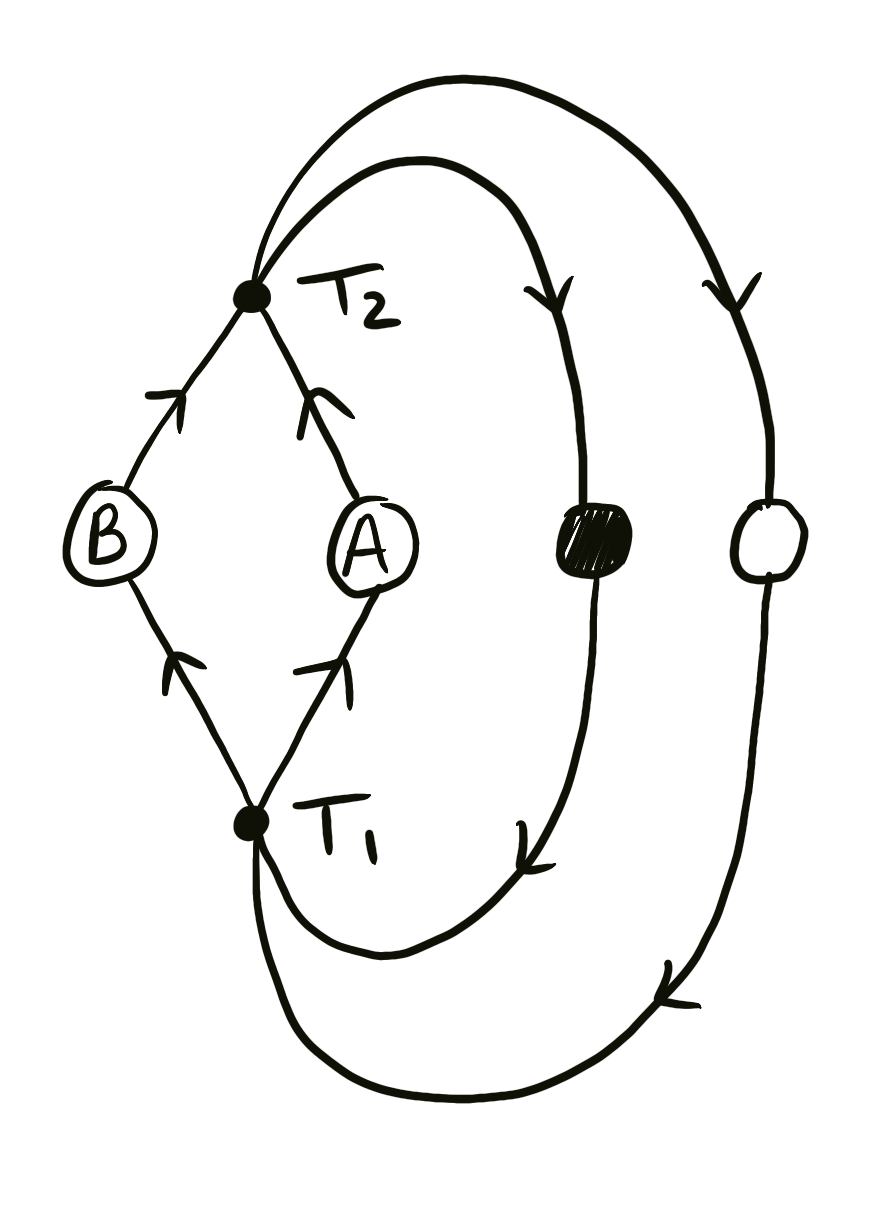}
    \caption{The dual graph for the veering triangulation of $S^3 \setminus K_{4_1}$.}
    \label{fig:figure8-graphs}
\end{figure}

\begin{figure}
    \centering
    \begin{tikzpicture}[
        scale=1.2,
        every node/.style={font=\large},
        vertex/.style={circle,fill=black,inner sep=2.5pt},
        elabel/.style={circle,draw,inner sep=1pt,font=\small},
        bolded/.style={color=orange, line width=2pt},
        midarrow/.style={
            thick,
            postaction={
                decorate,
                decoration={
                    markings,
                    mark=at position 0.5 with {\arrow{>}}
                }
            }
        }
    ]

        \node[vertex,label=below:$T_1$] (v1) at (0,0) {};
        \node[vertex,label=below:$T_2$] (v2) at (2.5,0) {};
        \node[vertex,label=below:$T_1$] (v3) at (5,0) {};
        \node[vertex,label=below:$T_2$] (v4) at (7.5,0) {};
        \node[vertex,label=below:$T_1$] (v5) at (10,0) {};
        
        \draw[midarrow] (v1) -- (v2);
        \draw[midarrow, bolded] (v2) -- (v3);
        \draw[midarrow] (v3) -- (v4);
        \draw[midarrow, bolded] (v4) -- (v5);
        
        \node[elabel] at (1.25,0.53) {$A$};
        
        \node[circle,fill=black,inner sep=4pt] at (3.75,0.53) {};
        
        \node[elabel] at (6.25,0.53) {$B$};
        
        \node[circle,draw,inner sep=4pt] at (8.75,0.53) {};
    \end{tikzpicture}
    \caption{The resolution of $\Gamma$ which is branching for $T_1$ and antibranching for $T_2$ produces one directed cycle $c$ given by the above path.}
    \label{fig:dual-graph-cycle}
\end{figure}
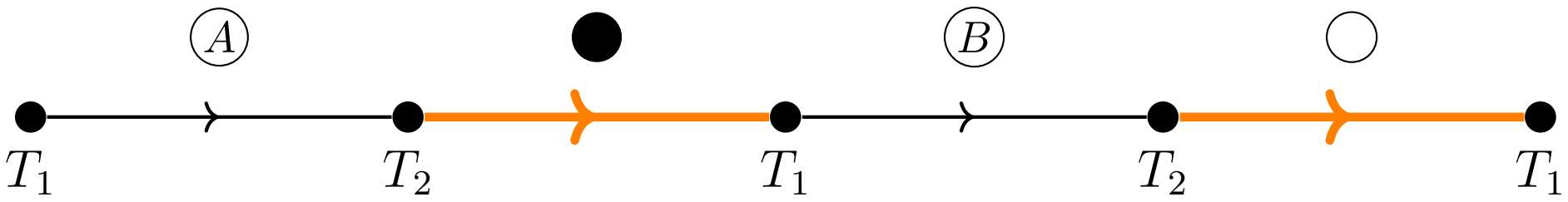

We now turn to the dual graph shown in Figure \ref{fig:figure8-graphs}. The vertices are labeled by the two tetrahedra and the edges are labeled by the four 2-faces. Both of the tetrahedra are toggle, and so we choose a resolution which is branching for $T_1$ and anti-branching for $T_2$. This choice results in one directed cycle $c$ of $\Gamma$. Starting in tetrahedron $T_1$, $c$ intersects the 2-faces of $\tau$ in the order $A$, $\bullet$, $B$, $\circ$. This cycle is depicted in Figure \ref{fig:dual-graph-cycle}.

Now we would like to find a periodic point under $f$ whose orbit intersects the 2-faces in this same order. When $c$ passes from $T_1$ to $T_2$, it is via suspension in $T \times [0,1]$, but when it passes from $T_2$ to $T_1$, it is via the monodromy action. These segments of $c$ where $f$ applies are colored orange and bolded in Figure \ref{fig:dual-graph-cycle}. We then see that $c$ wraps twice in the circle fibration direction of $M$. To find a genuine orbit encoded by $c$, we look for a period 2 point under the action of $f$ on $T$. One such orbit is below.
\[
\begin{pmatrix}
    \frac{2}{5} \\[1ex] \frac{4}{5}
\end{pmatrix} \mapsto
\begin{pmatrix}
    \frac{3}{5} \\[1ex] \frac{1}{5}
\end{pmatrix}
\mapsto
\begin{pmatrix}
    \frac{2}{5} \\[1ex] \frac{4}{5}
\end{pmatrix}
\]

\begin{figure}
    \centering
    \includegraphics[width=0.8\linewidth]{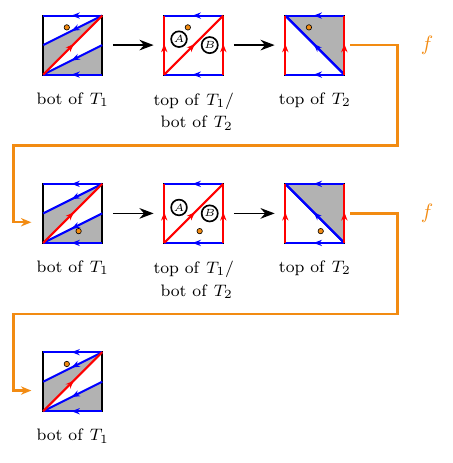}
    \caption{The orbit of $(2/5, 4/5)$ under $f$ intersects the 2-faces of $\tau$ in the order $\circ$, $A$, $\bullet$, $B$, $\circ$.}
    \label{fig:period-2-cycle}
\end{figure}

Then we need to confirm that the suspension of $(\frac{2}{5}, \frac{4}{5})$ does indeed intersect the 2-faces of $\tau$ in the same order as $c$. We can work this out explicitly as in Figure \ref{fig:period-2-cycle} and from this computation, we see that this closed orbit is homotopic to $c$; call it $\gamma$.

\begin{figure}
    \centering
    \includegraphics[width=0.5\linewidth]{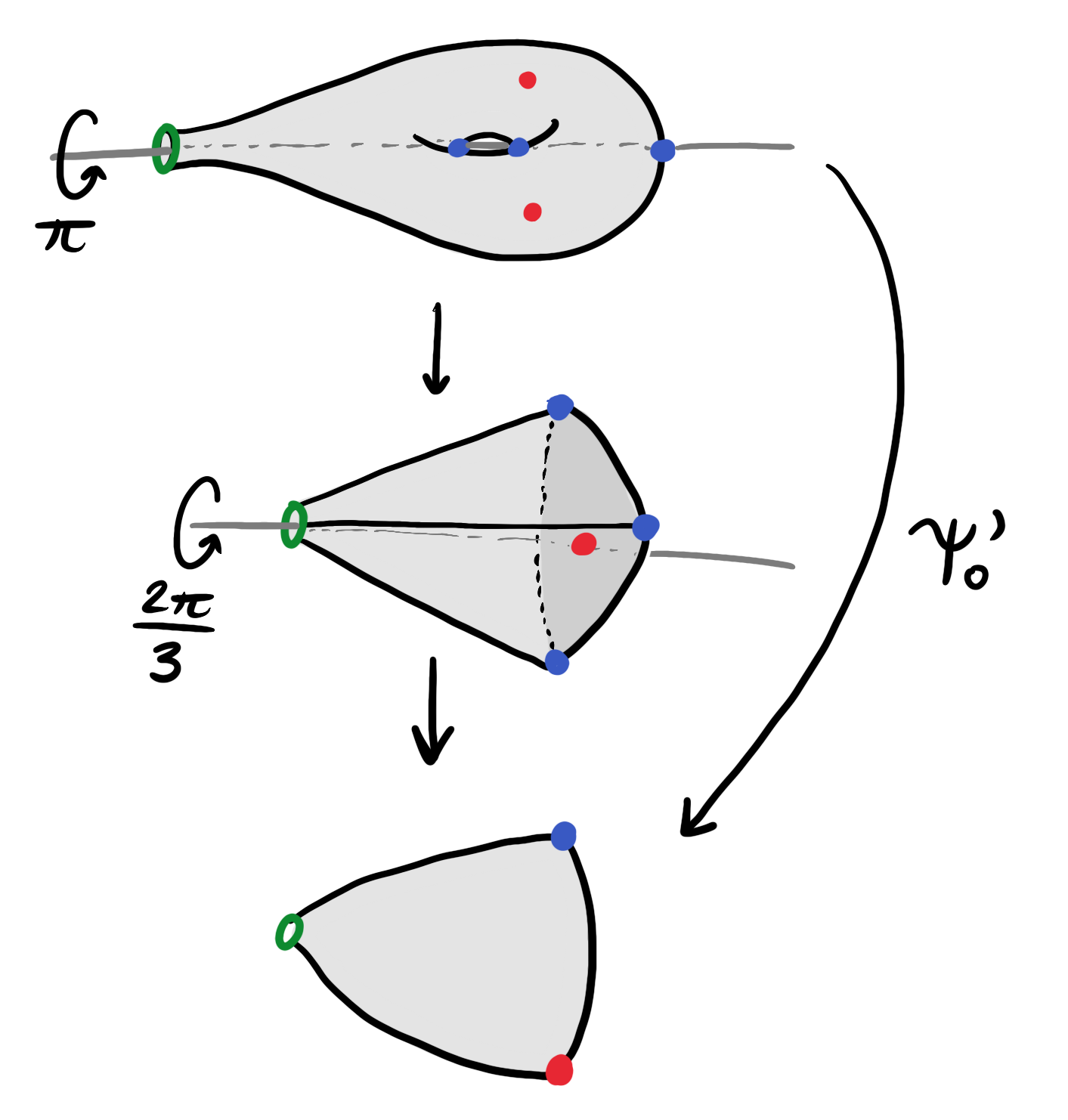}
    \caption{The branched covering $\psi_0' : T \to S^2 \setminus\{\ast\}$ is a composition of two quotients by finite order rotations. The first has order 2 (the hyperelliptic rotation) and the second has order 3. $\psi_0'$ has three critical points of degree $2$ (red points), two critical points of degree $3$ (blue points), and degree $6$ around the puncture (in green).}
    \label{fig:psi_0-defn}
\end{figure}

We can now apply the construction in Section \ref{sec:construction-of-psi} to build a branched submersion $\psi : M \to S^2$. Let $\psi'_0 : T \to S^2$ be the Belyi map defined from triangulation $F_1$ of $T$. This is a degree 6 branched covering over a once-punctured sphere. It has three critical points of degree $2$, two critical points of degree $3$, and degree $6$ around the puncture. Figure \ref{fig:psi_0-defn} shows $\psi_0'$ as composition of two quotients by finite-order rotations.

Remember that $M$ is a quotient of $T \times [0,1]$ so we define a branched submersion $\tilde{\psi'} : T \times [0,1] \to S^2$ which passes to the quotient. On $T \times \{0\}$, put the map $\psi'_0$, and on $T \times \{1\}$, put the map $\psi'_1 : = \psi'_0 \circ f$. Now, following the proof of Theorem \ref{thm:pA-taut-map}, we build a b-homotopy between these two maps. 

First, we look inside tetrahedron $T_1$. This is a toggle tetrahedron with top edge red, and we have given it the branching resolution. So according to Table \ref{tab:b-homotopy-insert}, we fill $T_1$ with b-homotopy $G \cdot \delta^+ \cdot \rho \cdot \delta^+ \cdot H$. Then follow the same procedure for $T_2$. This is a toggle tetrahedron with top edge blue, and we have given it the anti-branching resolution. Table \ref{tab:b-homotopy-insert} indicates that we fill $T_2$ with $G \cdot \rho \cdot H$. Then we glue these together along the fiber $T \times \{\frac{1}{2}\}$ with the map identifying top faces of $T_1$ with bottom faces of $T_2$. This results in a branched submersion $\tilde{\psi'} : T \times [0,1] \to S^2$. Since $\tilde{\psi'}(x, 1) = \tilde{\psi'}(f(x), 0)$, it passes to the quotient and we have a branched submersion $\psi': M \to S^2$. This is the map constructed in Step 1 of the proof of Theorem \ref{thm:pA-taut-map}. 

\begin{figure}
    \centering
    \includegraphics[width=0.6\linewidth]{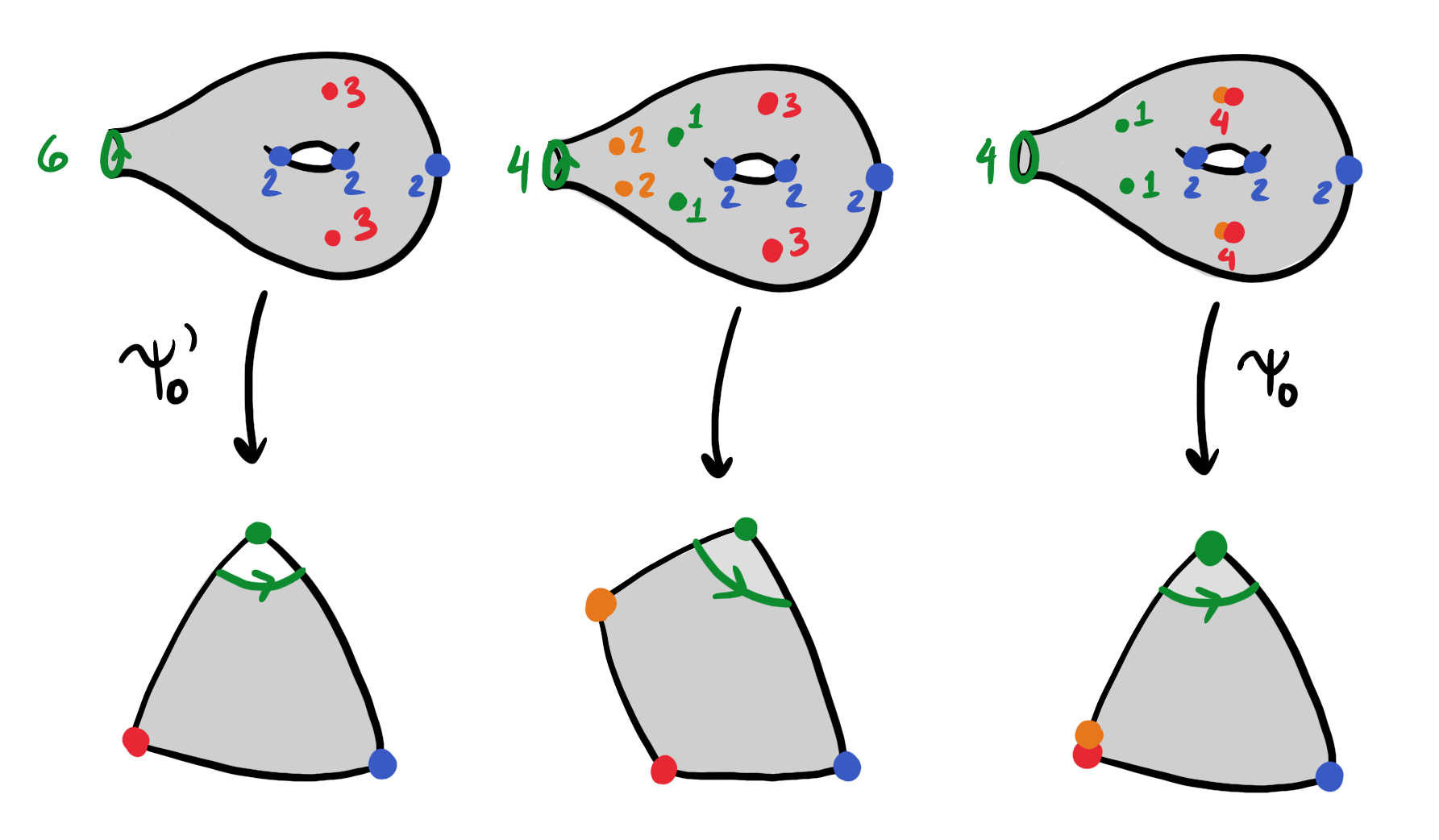}
    \caption{In steps 2 and 3, we homotope branched covering $\psi_0' : T \to S^2 \setminus \{\ast\}$ to a branched map $\psi_0 : T \to S^2$.}
    \label{fig:homotopy-of-tous-map}
\end{figure}

In Steps 2 and 3 of the proof of Theorem \ref{thm:pA-taut-map}, we homotope $\psi'$ to $\psi$ where the singular set is a collection of closed orbits of the flow $\varphi$. This homotopes the branched covering $\psi'_0 : T \to S^2 \setminus \{\ast\}$ to a branched map $\psi_0 : T \to S^2$; the two maps are shown in Figure \ref{fig:homotopy-of-tous-map}. The new map $\psi_0$ has degree $4$ around the puncture, two critical points of degree $4$, and three critical points of degree $2$.

\newpage

\bibliographystyle{amsalpha}
\bibliography{bib}

\end{document}